\documentclass[11pt]{article}

\usepackage[margin=1in]{geometry}

\usepackage[T1]{fontenc}
\usepackage{mathpazo}
\usepackage{microtype}

\usepackage{amsmath,amssymb,amsthm,mathtools,bm}
\usepackage{thmtools}

\usepackage[scaled=0.95]{helvet}
\usepackage{sectsty}
\sectionfont{\sffamily\bfseries}
\subsectionfont{\sffamily\bfseries}
\subsubsectionfont{\sffamily\bfseries}

\usepackage{graphicx}
\usepackage{wrapfig}

\usepackage{algorithm}
\usepackage{algpseudocode}
\usepackage{enumitem}
\usepackage{booktabs}
\usepackage{float}
\usepackage[table]{xcolor}
\usepackage{hyperref}
\usepackage{cleveref}
\usepackage{dsfont}
\usepackage{makecell}
\usepackage{array}
\usepackage{empheq}
\usepackage{subcaption}
\usepackage[numbers,square,sort&compress]{natbib}

\definecolor{mygreen}{RGB}{55,126,34}
\hypersetup{
colorlinks=true,
linkcolor=latexcomment3,
citecolor=mygreen,
urlcolor=blue
}
\definecolor{latexcomment}{RGB}{34, 139, 34}      
\definecolor{latexcomment2}{RGB}{60, 140, 100}   %
\definecolor{latexcomment3}{RGB}{95, 120, 140}   
\definecolor{latexcomment4}{RGB}{140, 90, 80}    

\newcommand{\R}{\mathbb R}
\newcommand{\cX}{\mathcal X}
\newcommand{\cY}{\mathcal Y}

\newcommand{\cV}{\mathcal V}
\newcommand{\cE}{\mathcal E}

\newcommand{\eps}{\varepsilon}
\newcommand{\Wass}{\mathds W}
\newcommand{\GW}{\mathds{GW}}

\newcommand{\supp}{\operatorname{supp}}

\newcommand{\dd}{\,\mathrm d}
\newcommand{\argmin}{\operatorname*{arg\,min}}

\newcommand{\DPD}{{\rm DPD}}

\newtheorem{definition}{Definition}[section]
\newtheorem{remark}[definition]{Remark}
\newtheorem{lemma}[definition]{Lemma}

\newtheorem{corollary}[definition]{Corollary}
\newtheorem{theorem}[definition]{Theorem}
\newtheorem{example}[definition]{Example}
\makeatletter
\@for\thm@env:=definition,remark,lemma,proposition,corollary,theorem,example\do{%
  \expandafter\def\csname theH\thm@env\endcsname{\thesection.\arabic{definition}}}
\makeatother

\title{Distance Profile Distance Hierarchy for Gromov--Wasserstein\thanks{Authors are listed in alphabetical order.}}
\author{YoonHaeng Hur\footnote{Department of Statistics, Columbia University}, Yuehaw Khoo\footnote{Department of Statistics, University of Chicago}, Jinxin Wang\footnote{Department of Statistics, University of Chicago (Corresponding author: \texttt{wangjinxin68@gmail.com})}
}
\date{ }

\begin{document}

\maketitle

\begin{abstract}
The distance profile distance (DPD) is a computable lower bound on the
Gromov--Wasserstein (GW) distance, but it can vanish between non-isomorphic
metric measure spaces. In this paper, we introduce a hierarchy of \emph{higher-order} DPDs, in which
the order-$k$ DPD compares the joint law of the distances from a random point
to $k$ reference points. For compact metric measure spaces, the hierarchy is
nondecreasing in $k$ and converges to the bilinear relaxation of GW; the limit equals GW whenever both
metrics are conditionally negative definite, as is the case for Euclidean
distances. The order-2 DPD is already a metric on compact metric measure spaces modulo measure-preserving isometry, and under a mass growth condition it also bounds GW from above, yielding a two-sided comparison.
These results extend to general kernel profiles, including heat kernels on
graphs. We further compare the optimization landscapes of the order-2 DPD and GW and establish conditions ensuring that stationary points and strict local minimizers of the order-2 DPD are inherited by GW. On the computational front, we propose pairwise distance profile
(PairDP) matching and tackle it via a sparsified, entropically regularized linear program relaxation. Experiments on shape correspondence,
cryo-EM alignment, and graph matching show that PairDP matching improves upon distance
profile matching and performs competitively with---and on certain instances outperforms---GW matching.
\end{abstract} 

\section{Introduction}
The Gromov--Wasserstein (GW) distance \citep{memoli2011gromov}, also referred to as the distortion distance \citep{sturm2023space}, is a fundamental tool in
geometric data analysis with applications including graph matching \citep{narayanan2009anonymizing,xu2019gromov,vayer2019optimal} and shape
correspondence \citep{memoli2011gromov,solomon2016entropic}. Related alignment problems also arise in single-cell genomics
\citep{klein2024genot,demetci2022scot,klein2025moscot,bunne2024optimal,nitzan2019gene} and multimodal learning \citep{wu2026multimodal}. Specifically, given two metric measure spaces
$(\mathcal X,d_{\mathcal X},\mu)$ and
$(\mathcal Y,d_{\mathcal Y},\nu)$, GW seeks
a coupling between probability distributions $\mu$ and $\nu$ that approximately preserves their intrinsic pairwise distances. This
construction allows one to match objects between incomparable spaces and is invariant under distance-preserving transformations, making it well
suited to geometric alignment tasks.
However, the GW objective is quadratic in the coupling and is generally
nonconvex. Its numerical solution can therefore be sensitive to initialization
and computationally challenging
\citep{rioux2024entropic,zhang2024gromov,chen2024semidefinite,houry2026gromov}.

A tractable relaxation of GW can be obtained through distance profiles (also called local distributions of distances)
\citep{memoli2011gromov,memoli2022distance}. {For a point \(x \in \mathcal{X}\), its distance
profile (DP) $\mu_x$ is the probability distribution of its distance to a point drawn according to $\mu$ from the same space $\mathcal{X}$.} {Thus, one can represent each point by its associated DP and construct a cost function (or a cost matrix in the discrete setting) using the Wasserstein distance between DPs of paired points $x\in \mathcal{X}$ and $y \in \mathcal{Y}$.} The optimal transport distance between $\mu$ and $\nu$ induced by this
DP-based cost yields a computable \emph{lower bound} on the GW distance.
Such a lower bound is called the (pointwise) distance profile distance (DPD), which motivates DP matching, a matching procedure based on this lower bound, as a natural alternative to GW. DP matching is computationally attractive and enjoys certain desirable theoretical properties \citep{hur2025robust}, but the DP representation can lack discriminative power; see \cite[Example 5.6]{memoli2011gromov} for an illustration. A DP records only the distribution of distances from a given point to the rest of the metric space, while discarding information about how the distances associated with different reference points are jointly arranged. Consequently, unlike GW, the DPD generally defines only a pseudometric rather than a metric on the collection of compact metric measure spaces up to isomorphism \citep{memoli2011gromov,memoli2022distance}.
The resulting DP-based cost may therefore fail to distinguish
between different candidate matches
\citep{memoli2022distance,widdowson2022resolving,widdowson2023recognizing}.

The above discussion motivates the need for more informative and discriminative representations than DPs, which in turn yield tighter lower bounds on GW than the DPD. To this end, we consider the following higher-order extension of DPs: For a pair of reference points \((x,x')\), we define its associated pairwise DP by
\(
\mu_{x,x'}
=
\bigl(
d_{\mathcal X}(x,\cdot),
d_{\mathcal X}(x',\cdot)
\bigr)_{\#}\mu,
\)
which records the joint distribution of the distances from a
randomly sampled point to \(x\) and \(x'\).
Its marginals recover the individual DPs of \(x\) and \(x'\),
while its joint structure retains dependence information that is absent from DPs. We compare source and target pairwise DPs using the
Wasserstein distance and minimize the resulting objective over couplings
between $\mu$ and $\nu$ to obtain the pairwise DPD (i.e., order-2 DPD). More generally, by using \(k\ge2\) reference points simultaneously, we define
order-\(k\) DPs and the corresponding order-$k$ DPD, yielding a higher-order hierarchy that extends the (pointwise) DPD.

Our first main result establishes that the order-$k$ DPDs with $k\ge 1$ form a nondecreasing hierarchy
converging to the bilinear relaxation of GW, and hence to GW when the underlying
distance metrics are conditionally negative definite, including Euclidean distances. Such a hierarchy refines the lower bound on GW given by the (pointwise) DPD. We also derive convergence rates for the hierarchy and extend the
construction to more general kernel profiles. 
Our second main result establishes that for every $k\ge2$, the order-$k$ DPD is a metric on compact metric measure spaces modulo measure-preserving isometry. Moreover, under a mass growth condition, we show that the order-$k$ DPD with $k\ge2$ furnishes an upper bound on GW (up to a H\"older-type transformation). This, together with the lower bound given by the hierarchy, yields a quantitative two-sided comparison between
the order-$k$ DPD with $k\ge2$ and GW.

Our third contribution concerns the optimization landscapes of the order-2 DPD and GW. We show that the Frank--Wolfe linearizations of the two objectives differ in how they leverage the pairwise distance profile information, and we establish conditions ensuring that first-order stationary points and strict local minimizers of the order-2 DPD are inherited by GW. This shows that the order-2 DPD is a desirable alternative metric to GW. Hence, we propose pairwise distance profile (PairDP) matching, which evaluates the compatibility of two candidate
matches through their pairwise DPs.


On the computational front, using the structure of pairwise DPs, we introduce a linear program (LP) relaxation of PairDP matching and further develop a sparsification procedure that substantially reduces the number of variables. We also derive an entropically regularized formulation and
develop efficient first- and second-order algorithms for solving the regularized sparse LP
\citep{gabriel2019computational,tang2024accelerating}. We then evaluate the proposed framework on shape correspondence,
cryo-EM alignment, and graph matching problems. The results show that PairDP matching improves upon DP matching and
performs competitively with---and on certain instances outperforms---GW matching.

Before we proceed, let us comment on two related lines of work. First, the order-2 DPD is a special
case of the \(Z\)-Gromov--Wasserstein distance proposed in \cite{bauer2025z}; see \Cref{rmk:dpd} for details. Second, higher-order DPs also appear in another line of research (e.g., the pointwise distance distribution in \cite{widdowson2022resolving} and the simplexwise distance distribution in \cite{widdowson2023recognizing}). However, these works \citep{widdowson2023recognizing,kurlin2025complete,
widdowson2026pointwise,widdowson2025higher} employ higher-order DPs to construct continuous complete isometry invariants for finite point clouds or periodic point sets in metric spaces, while our focus is on the DPD hierarchy and its application to matching.

The rest of this paper is organized as follows. In \Cref{sec:preliminaries}, we introduce the notation and review the GW distance, the DPD, and the bilinear relaxation of GW. In \Cref{sec:hodpd}, we define the higher-order DPDs and establish their limit, metric properties, and extension to kernel profiles. In \Cref{sec:landscape}, we compare the optimization landscapes of the order-2 DPD and GW. In \Cref{subsec:entropic-sparse-lifted-lp}, we present PairDP matching, its sparse LP relaxation, and the algorithms for solving it. We then report our numerical results in \Cref{sec:experiments} and conclude in \Cref{sec:conclusion}.

\section{Preliminaries}
\label{sec:preliminaries}

\paragraph{Notation.} For $n \in \mathbb{N}_+$, let $\Delta_n = \{z \in \mathbb{R}_+^n : z^\top 1_n = 1\}$ denote the $n$-dimensional probability simplex, where $1_n \in \R^n$ denotes the vector of all ones in $\R^n$; we also denote $[n] = \{1, \ldots, n\}$ and $\R_+ = [0,\infty)$. For a complete separable metric space $\mathcal S$, let $\mathcal P(\mathcal S)$ denote the set of Borel probability measures on $\mathcal S$. For $k\ge1$, let $\mathcal P_2(\R^k)$ (resp.\ $\mathcal P_2(\R_+^k)$) denote the set of Borel probability measures on $\R^k$ (resp.\ $\R_+^k$) with finite second moment, and let $\Wass_p$ denote the $p$-Wasserstein distance. For a Borel map $T:\mathcal S\to\mathcal S'$ and $\gamma\in\mathcal P(\mathcal S)$, the pushforward $T_\#\gamma\in\mathcal P(\mathcal S')$ is defined by $T_\#\gamma(B)=\gamma(T^{-1}(B))$ for Borel $B\subset\mathcal S'$. For $\gamma\in\mathcal P(\mathcal S)$ and $k\ge1$, we write $\gamma^{\otimes k}\in\mathcal P(\mathcal S^k)$ for the $k$-fold product measure of $\gamma$, i.e., the joint law of $k$ independent random elements of $\mathcal S$, each with law $\gamma$; when $\mathcal S=\mathcal X\times\mathcal Y$, we write integrals against $\gamma^{\otimes k}$ as $\int \cdots \,\mathrm d\gamma^{\otimes k}((x_1,y_1),\ldots,(x_k,y_k))$, and $\mathbb E_{\gamma^{\otimes k}}$ denotes expectation under $\gamma^{\otimes k}$. For any signed measure $\gamma$ on a space $\mathcal S$ and a function $f \colon \mathcal S \to \R$, let $\gamma f \coloneqq \int f \, \mathrm{d} \gamma.$

\begin{definition}
A triple $(\mathcal X,d_{\mathcal X},\mu)$ is called a metric measure space if
$\mu$ is a Borel probability measure on a complete and separable metric
space $(\mathcal X,d_{\mathcal X})$.
\end{definition}

\begin{definition}
Let $(\mathcal X,d_{\mathcal X},\mu)$ and
$(\mathcal Y,d_{\mathcal Y},\nu)$ be two metric measure spaces.
We call a Borel probability measure $\gamma$ on
$\mathcal X\times\mathcal Y$ a coupling if
\(
\gamma(A\times\mathcal Y)=\mu(A),
\gamma(\mathcal X\times B)=\nu(B)
\)
for every pair of Borel sets $A\subset\mathcal X$ and
$B\subset\mathcal Y$. We denote the set of all couplings by
$\Pi(\mu,\nu)$.
\end{definition}

\begin{example}[Discrete case]
\label{eg:discrete-empical}
For
$X=\{x_i\}_{i=1}^n\subset\mathcal X$,
$Y=\{y_k\}_{k=1}^m\subset\mathcal Y$, the empirical measures with weights 
\(
a\in\Delta_n,
b\in\Delta_m
\) are
\begin{equation}
    \widehat\mu
    =
    \sum_{i=1}^n a_i\delta_{x_i},
    \qquad
    \widehat\nu
    =
    \sum_{k=1}^m b_k\delta_{y_k}.
    \label{eq:empirical-measures}
\end{equation}
A typical choice is the uniform weights
$a=n^{-1} 1_n$ and $b=m^{-1} 1_m$. A coupling between $\widehat\mu$ and $\widehat\nu$ is represented by a
matrix $\Gamma\in\Pi(a,b)
:=
\left\{
\Gamma\in\mathbb R_+^{n\times m}:
\Gamma 1_m=a,
\ \Gamma^\top 1_n=b
\right\}$.
The corresponding transport measure is
\(
\widehat\gamma
=
\sum_{i=1}^n\sum_{k=1}^m
\Gamma_{ik}\delta_{(x_i,y_k)}\); see, e.g., \cite{deb2021rates,perrot2016mapping}.
\end{example}

\subsection{Gromov--Wasserstein Distance and Bilinear Relaxation}

The Gromov--Wasserstein (GW) distance of order $p\ge1$ is
\begin{equation}
\GW_p(\mu,\nu)
:=
\left(
\inf_{\gamma\in\Pi(\mu,\nu)}
\int_{\mathcal X\times\mathcal Y}
\int_{\mathcal X\times\mathcal Y}
\left|
d_{\mathcal X}(x,x')-d_{\mathcal Y}(y,y')
\right|^p
\,\mathrm d\gamma(x,y)\,\mathrm d\gamma(x',y')
\right)^{1/p}.
\label{eq:continuous-gw2}
\end{equation}
The objective in \eqref{eq:continuous-gw2} is quadratic in $\gamma$, so the
minimization problem is generally nonconvex \citep{memoli2011gromov}.

\begin{example}[Discrete case]
For the empirical measures in \eqref{eq:empirical-measures},
\begin{equation}
    \GW_p(\widehat\mu,\widehat\nu)
    =
    \left(
    \min_{\Gamma\in\Pi(a,b)}
    \sum_{i,j=1}^n\sum_{k,\ell=1}^m
    \left|
    d_{\mathcal X}(x_i,x_j)-d_{\mathcal Y}(y_k,y_\ell)
    \right|^p
    \Gamma_{ik}\Gamma_{j\ell}
    \right)^{1/p}.
    \label{eq:discrete-gw2}
\end{equation}
\end{example}

The GW framework provides probabilistic correspondences between the source and target points
through a continuous relaxation of a quadratic
assignment problem. Conditional gradient algorithms \citep{vayer2019optimal} are a widely available approach to approximately computing GW. Other methods include Sinkhorn scaling to entropy-regularized optimal transport subproblems obtained by linearizing the
GW objective \citep{solomon2016entropic,peyre2016gromov} and
semidefinite relaxations \citep{chen2024semidefinite,tran2026sum}. 

The quadratic nature of GW comes from the double integral $\mathrm d\gamma \mathrm d\gamma$ in \eqref{eq:continuous-gw2}. By introducing an extra coupling to the objective in \eqref{eq:continuous-gw2} instead, one obtains the bilinear
relaxation of GW given by
\[
{\rm Bi}\GW_p(\mu,\nu)
:=
\left(
\inf_{\gamma,\lambda\in\Pi(\mu,\nu)}
\int_{\mathcal X\times\mathcal Y}
\int_{\mathcal X\times\mathcal Y}
\left|
d_{\mathcal X}(x,x')-d_{\mathcal Y}(y,y')
\right|^p
\,\mathrm d\gamma(x,y)\,\mathrm d\lambda(x',y')
\right)^{1/p}.
\]
As the GW objective is equivalent to imposing $\lambda=\gamma$ above, it follows that ${\rm Bi}\GW_p(\mu, \nu) \le \GW_p(\mu, \nu)$. Tightness of the bilinear relaxation and the optimizer characterization for the case $p = 2$ were established in \citet[Theorem~3]{sejourne2021unbalanced} (see also \citet[Proposition~4.3]{beier2023multimarginal}) under the assumption that $d_{\mathcal X}, d_{\mathcal Y}$ are conditionally negative definite in the following sense.

\begin{definition}[Conditional negative and positive definiteness]
\label{def:conditional-definiteness}
A symmetric function $S:\mathcal Z\times\mathcal Z\to\mathbb R$ is
\emph{conditionally negative definite} (CND) if
\[
\sum_{i=1}^N c_i=0
\quad\Longrightarrow\quad
\sum_{i,j=1}^N c_ic_jS(z_i,z_j)\le0
\]
for every $N\ge2$, $z_1,\ldots,z_N\in\mathcal Z$, and
$c_1,\ldots,c_N\in\mathbb R$. It is \emph{conditionally positive definite}
(CPD) if the last inequality is nonnegative.
\end{definition}

Typical CND functions include the Euclidean metric $\| \cdot \|_2$ on $\mathbb{R}^d$ and spherical distances $d(x,y)$; see \cite[Section 4.1]{beier2023multimarginal} and \cite[Section 2]{houry2026gromov}. The ordinary distance on a real Hilbert space is CND; see
\citet[Proposition~3 and Example~15]{sejdinovic2013equivalence}.

\subsection{Distance Profile Distance and Matching}

For $x\in\mathcal X$, define the distance profile of $x$ by
\(
\mu_x
:=
\bigl(d_{\mathcal X}(x,\cdot)\bigr)_\#\mu
\in\mathcal P(\mathbb R_+).
\)
Equivalently, if $Z\sim\mu$, then $\mu_x$ is the law of
$d_{\mathcal X}(x,Z)$. In other words, the distance profile of $x$ is the distribution of distances from $x$ to $Z$. Similarly, for $y\in\mathcal Y$, define
$\nu_y=(d_{\mathcal Y}(y,\cdot))_\#\nu$.
The distance profile distance (DPD) of order $p\ge1$ compares $\mu$ and $\nu$ by aligning the distance profiles under the $p$-Wasserstein distance $\Wass_p$, which is formulated as follows:
\[
{\rm DPD}_p(\mu,\nu)
:=
\left(
\inf_{\gamma\in\Pi(\mu,\nu)}
\int_{\mathcal X\times\mathcal Y}
\Wass_p^p(\mu_x,\nu_y)
\,\mathrm d\gamma(x,y)
\right)^{1/p}.
\]
This can also be seen as an instance of a Wasserstein-over-Wasserstein construction; see
\citet[Proposition~13.24]{peyre2025optimal}. For every
$\gamma\in\Pi(\mu,\nu)$, we have
\[
\Wass_p^p(\mu_x,\nu_y)
\le
\int_{\mathcal X\times\mathcal Y}
\left|
d_{\mathcal X}(x,x')-d_{\mathcal Y}(y,y')
\right|^p
\,\mathrm d\gamma(x',y').
\]
Integrating this inequality against the same $\gamma$ and then taking
the infimum over $\gamma\in\Pi(\mu,\nu)$, we obtain
${\rm DPD}_p(\mu,\nu)\le\GW_p(\mu,\nu)$; see
\citet{memoli2011gromov} and \citet[Section~13.3]{peyre2025optimal}.

Distance profile matching refers to a broad family of methods to find correspondences between $\mu$ and $\nu$ using the distance profile above. One may use the DPD above directly and find the coupling $\gamma$; it is also possible to develop a greedy algorithm \citep{hur2025robust} by using $\Wass_1(\mu_x,\nu_y)$ as a structural dissimilarity for the candidate match $(x,y)$.

\begin{example}[Discrete case]
\label{eg:dp}
For the empirical measures in \eqref{eq:empirical-measures}, the distance
profiles are
\[
\widehat\mu_i
=
\sum_{j=1}^n a_j\delta_{d_{\mathcal X}(x_i,x_j)},
\quad i\in[n],
\qquad
\widehat\nu_k
=
\sum_{\ell=1}^m b_\ell\delta_{d_{\mathcal Y}(y_k,y_\ell)},
\quad k\in[m].
\]
Focusing on $p = 1$, let $W_{ik}=\Wass_1(\widehat\mu_i,\widehat\nu_k)$. Then,
\begin{equation}
{\rm DPD}_1(\widehat\mu,\widehat\nu) = 
\min_{\Gamma\in\Pi(a,b)}
\sum_{i = 1}^{n} \sum_{k = 1}^{m}
W_{ik}\Gamma_{ik}.
\end{equation}
Instead of the DPD above, one may implement DP matching in a greedy fashion \citep{hur2025robust} by assigning each source point
independently according to
\(
\widehat\pi(i)\in\operatorname*{argmin}_{k\in[m]}W_{ik}.
\)
When \(n=m\) and both empirical measures have uniform weights, we may instead solve
\(
\widehat\pi
\in
\operatorname*{argmin}_{\pi\in\mathcal S_n}
\sum_{i=1}^n W_{i \, \pi(i)},
\)
where $\mathcal S_n$ denotes the set of all permutations of $[n]$.
\end{example}

\section{Higher-Order Distance Profile Distance}
\label{sec:hodpd}
\subsection{Motivation and Definitions}

\begin{wrapfigure}[18]{r}{0.5\textwidth}
\vspace{-\intextsep}
\centering
\includegraphics[width=\linewidth]
{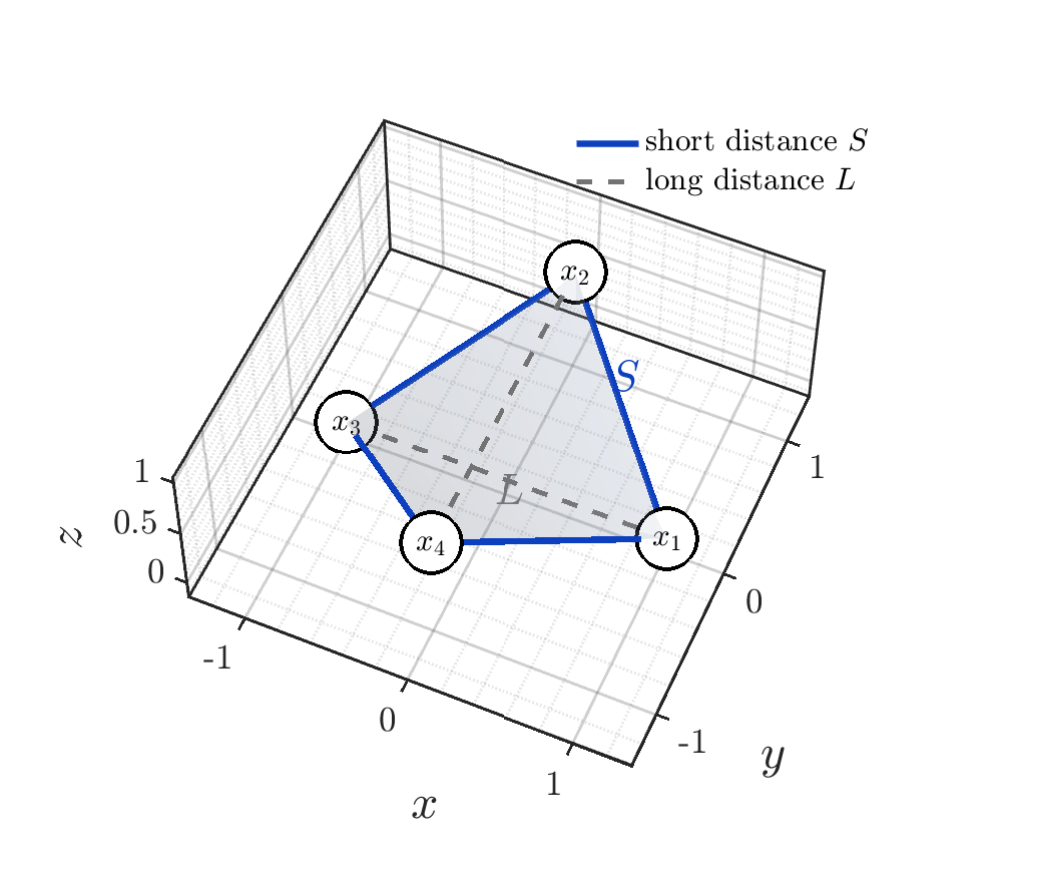}
\captionsetup{font=normal,skip=0pt}
\caption{A four-point metric space with identical distance profiles
    at all points but with different higher-order distance profiles.}
\label{fig:illustration_pdp}
\end{wrapfigure} Throughout this section, we restrict attention to metric measure spaces with
compact support. Although (pointwise) distance profiles are invariant under measure-preserving
isometries, they retain only the marginal distribution of distances from one
reference point and may therefore assign identical profiles to structurally
different points. In contrast, if we use two (or more) reference points, then the resulting pairwise (or higher-order) distance profiles retain the joint distribution of
distances to those reference points.

To illustrate the additional relational information, consider the
four-point example in \Cref{fig:illustration_pdp}, equipped with the Euclidean metric and the uniform weight:
$x_1=(1,0,0)$,
$x_2=(0,1,0.75)$,
$x_3=(-1,0,0)$, and
$x_4=(0,-1,0.75)$.
The two nonzero distances are
$S=\sqrt{2+0.75^2}\approx1.6$ and $L=2$.
Every point has the same (pointwise) distance profile.
For an ordered pair $(i,j)$, define
\(
\widehat\mu_{ij}
:=
\frac14\sum_{t=1}^4
\delta_{\left(d(x_i,x_t),d(x_j,x_t)\right)}.
\)
For short-distance pairs,
\(
\widehat\mu_{12}
=
\widehat\mu_{14}
=
\widehat\mu_{23}
=
\widehat\mu_{34}
=
\frac14\left(
\delta_{(0,S)}
+
\delta_{(S,0)}
+
\delta_{(L,S)}
+
\delta_{(S,L)}
\right).
\)
For long-distance pairs,
\(
\widehat\mu_{13}
=
\widehat\mu_{24}
=
\frac14\left(
\delta_{(0,L)}
+
2\delta_{(S,S)}
+
\delta_{(L,0)}
\right).
\)
Thus, although every point has the same (pointwise) distance profile,
the pairwise distance profiles distinguish short-distance and long-distance pairs.

Formally, higher-order distance profiles use several reference points simultaneously
and retain the joint dependence among the resulting distances. Specifically,
for $\mathbf x=(x_1,\ldots,x_k)\in\mathcal X^k$, define
\begin{equation}
\mu_{\mathbf x}^{(k)}
:=
\bigl(
d_{\mathcal X}(x_1,\cdot),\ldots,
d_{\mathcal X}(x_k,\cdot)
\bigr)_\#\mu
\in\mathcal P_2(\mathbb R_+^k).
\label{eq:def-order-k-profile}
\end{equation} We define $\nu_{\mathbf y}^{(k)}$ analogously for
$\mathbf y=(y_1,\ldots,y_k)\in\mathcal Y^k$. We then define the higher-order distance profile distance as the average discrepancy between these higher-order distance profiles under the 2-Wasserstein distance.

\begin{definition}[Higher-order distance profile distance]
\label{def:ho-dpd}
For $k\ge1$, define the order-$k$ distance profile distance as
\[
{\rm DPD}^{(k)}_2(\mu,\nu)
:=
\frac1{\sqrt{k}}
\left(
\inf_{\gamma\in\Pi(\mu,\nu)}
\int_{(\mathcal X\times\mathcal Y)^k}
\Wass_2^2
\bigl(\mu_{(x_1, \ldots, x_k)}^{(k)},\nu_{(y_1, \ldots, y_k)}^{(k)}\bigr)
\,\mathrm d\gamma^{\otimes k}((x_1, y_1), \ldots, (x_k, y_k))
\right)^{1/2}.
\]
\end{definition}

\begin{remark}
\label{rmk:dpd}
Note that ${\rm DPD}^{(1)}_2={\rm DPD}_2$, the distance profile distance. For $k=2$, we simply write
$\mu_{x,x'}:=\mu_{(x,x')}^{(2)}$ and
$\nu_{y,y'}:=\nu_{(y,y')}^{(2)}$, and we refer to ${\rm DPD}^{(2)}_2$ as the pairwise DPD. In particular, the pairwise DPD is a special case of the
$Z$-Gromov--Wasserstein distance \citep{bauer2025z} with
\(
Z=\mathcal P_2(\mathbb R_+^2),
d_Z=2^{-1/2}\Wass_2,
\)
and $Z$-valued kernels
\(
\omega_{\mathcal X}(x,x')=\mu_{x,x'},
\omega_{\mathcal Y}(y,y')=\nu_{y,y'}.
\)
\end{remark}

\begin{example}[Discrete case]
\label{eg:pairdp}
For the empirical measures in \eqref{eq:empirical-measures}, we can represent order-$k$ distance profiles as follows: for
$\mathbf i=(i_1,\ldots,i_k)\in[n]^k$ and
$\mathbf j=(j_1,\ldots,j_k)\in[m]^k$, define
\[
\widehat\mu_{\mathbf i}^{(k)}
=
\sum_{t=1}^n a_t
\delta_{\left(
    d_{\mathcal X}(x_{i_1},x_t),\ldots,
    d_{\mathcal X}(x_{i_k},x_t)
    \right)},\quad
\widehat\nu_{\mathbf j}^{(k)}
=
\sum_{s=1}^m b_s
\delta_{\left(
    d_{\mathcal Y}(y_{j_1},y_s),\ldots,
    d_{\mathcal Y}(y_{j_k},y_s)
    \right)}.
\]
Consequently, the order-$k$ distance profile distance is given by
\[
{\rm DPD}^{(k)}_2(\widehat\mu,\widehat\nu)
=
\frac1{\sqrt{k}}
\left(
\min_{\Gamma\in\Pi(a,b)}
\sum_{\mathbf i\in[n]^k}
\sum_{\mathbf j\in[m]^k}
\Wass_2^2
\left(
\widehat\mu_{\mathbf i}^{(k)},
\widehat\nu_{\mathbf j}^{(k)}
\right)
\prod_{h=1}^k\Gamma_{i_hj_h}
\right)^{1/2}.
\]
\end{example}

\subsection{DPD Hierarchy and the Bilinear GW Limit}
Recall that the motivation behind the higher-order extension of distance profiles is to obtain more informative and discriminative representations by considering more reference points. The following theorem, which is our first main result, shows that the order-$k$ DPD is nondecreasing in $k$; i.e., the hierarchy yields progressively tighter lower bounds as $k$ increases. Moreover, in the limit $k \to \infty$, the order-$k$ DPD converges to the bilinear relaxation of GW.

\begin{theorem}[Higher-order DPD hierarchy and its limit]
\label{thm:higher-order-limit}
Let $(\mathcal X,d_{\mathcal X},\mu)$ and
$(\mathcal Y,d_{\mathcal Y},\nu)$ be compact metric measure spaces. Then, for any $k \ge 1$, we have 
\[
{\rm DPD}^{(k)}_2(\mu, \nu) \le {\rm DPD}^{(k+1)}_2(\mu, \nu),
\qquad
{\rm DPD}^{(k)}_2(\mu, \nu) \le {\rm Bi}\GW_2(\mu, \nu). 
\]
Moreover, we have
\[
\lim_{k\to\infty}{\rm DPD}^{(k)}_2(\mu, \nu)
=
{\rm Bi}\GW_2(\mu, \nu).
\]
\end{theorem}

\begin{proof}
For $\lambda\in\Pi(\mu,\nu)$, define
\(
f_\lambda(x,y)
:=
\int_{\mathcal X\times\mathcal Y}
\left|
d_{\mathcal X}(x,z)-d_{\mathcal Y}(y,w)
\right|^2
\,\mathrm d\lambda(z,w).
\) By \Cref{lem:profile-coupling-lifting}, we have
\(
\Wass_2^2
\bigl(\mu_{\mathbf x}^{(k)},\nu_{\mathbf y}^{(k)}\bigr)
=
\inf_{\lambda\in\Pi(\mu,\nu)}
\sum_{a=1}^k f_\lambda(x_a,y_a)
\)  for fixed $\mathbf x=(x_1,\ldots,x_k)$ and $\mathbf y=(y_1,\ldots,y_k)$; also, let 
\[
F_k(\gamma)
:=
\frac{1}{k} \int \Wass_2^2\bigl(\mu_{(x_1, \ldots, x_k)}^{(k)},\nu_{(y_1, \ldots, y_k)}^{(k)}\bigr) \,\mathrm d\gamma^{\otimes k}((x_1, y_1), \ldots, (x_k, y_k))
\]
so that 
\begin{align}
    \bigl({\rm DPD}^{(k)}_2(\mu, \nu)\bigr)^2
    =
    \inf_{\gamma\in\Pi(\mu,\nu)}F_k(\gamma).
    \label{eq:dpd_Fk}
\end{align}
We first prove monotonicity. For fixed $\mathbf x_{k + 1} = (x_1, \ldots, x_{k + 1})$ and $\mathbf y_{k + 1} = (y_1, \ldots, y_{k + 1})$, we have
\[  
\begin{split}
    \Wass_2^2\bigl(\mu_{\mathbf x_{k + 1}}^{(k + 1)},\nu_{\mathbf y_{k + 1}}^{(k + 1)}\bigr)
    & = \inf_{\lambda\in\Pi(\mu,\nu)} \sum_{r=1}^{k+1}
    \left(
    \frac1k\sum_{a \in [k + 1] \backslash \{r\}}f_\lambda(x_a,y_a)
    \right) \\
    & \ge
    \frac{1}{k}
    \sum_{r=1}^{k+1}
    \inf_{\lambda\in\Pi(\mu,\nu)}
    \left(
    \sum_{a \in [k + 1] \backslash \{r\}}f_\lambda(x_a,y_a)
    \right) \\
    & = \frac{1}{k} \sum_{r = 1}^{k + 1} \Wass_2^2\bigl(\mu_{\mathbf x_{k + 1}^{(-r)}}^{(k)},\nu_{\mathbf y_{k + 1}^{(-r)}}^{(k)}\bigr),
\end{split}
\]
where $\mathbf x_{k + 1}^{(-r)} = (x_a)_{a \in [k + 1] \backslash \{r\}}$ and $\mathbf y_{k + 1}^{(-r)} = (y_a)_{a \in [k + 1] \backslash \{r\}}$. If $((x_1,y_1),\ldots,(x_{k+1},y_{k+1}))$ consists of $k+1$ independent samples from $\gamma$,
then $((x_a,y_a))_{a \in [k + 1] \backslash \{r\}}$ has law $\gamma^{\otimes k}$. Hence, 
\[ 
\begin{split}
    F_{k+1}(\gamma) 
    & = \frac{1}{k + 1} \int \Wass_2^2\bigl(\mu_{\mathbf x_{k + 1}}^{(k + 1)},\nu_{\mathbf y_{k + 1}}^{(k + 1)}\bigr) \,\mathrm d\gamma^{\otimes (k + 1)}(\mathbf x_{k + 1},\mathbf y_{k + 1}) \\
    & \ge
    \frac{1}{k + 1} \frac{1}{k} \sum_{r = 1}^{k + 1} \int \Wass_2^2\bigl(\mu_{\mathbf x_{k + 1}^{(-r)}}^{(k)},\nu_{\mathbf y_{k + 1}^{(-r)}}^{(k)}\bigr) \,\mathrm d\gamma^{\otimes k}(\mathbf x_{k + 1}^{(-r)},\mathbf y_{k + 1}^{(-r)}) \\
    & = F_k(\gamma).
\end{split}
\]
Taking the infimum over $\gamma$ in \eqref{eq:dpd_Fk} gives
${\rm DPD}^{(k)}_2(\mu, \nu) \le {\rm DPD}^{(k+1)}_2(\mu, \nu)$.

Next, we prove ${\rm DPD}^{(k)}_2(\mu, \nu) \le{\rm Bi} \GW_2(\mu, \nu)$. Define
\[
F_\infty(\gamma)
:=
\inf_{\lambda\in\Pi(\mu,\nu)}
\int_{\mathcal X\times\mathcal Y}
f_\lambda(x,y)\,\mathrm d\gamma(x,y) = 
\inf_{\lambda\in\Pi(\mu,\nu)} \gamma f_\lambda
\]
so that \({\rm Bi}\GW_2^2(\mu, \nu) = \inf_{\gamma \in \Pi(\mu, \nu)} F_\infty(\gamma)\). For $(X_a,Y_a)_{a=1}^k$ that are i.i.d.\ from $\gamma$, let
\(
\widehat\gamma_k
:=
\frac1k\sum_{a=1}^k\delta_{(X_a,Y_a)}
\)
be the empirical measure. Then
\[
F_k(\gamma)
=
\mathbb E_{\gamma^{\otimes k}}\left[
\inf_{\lambda\in\Pi(\mu,\nu)}
\widehat\gamma_k f_\lambda
\right]
\le
\inf_{\lambda\in\Pi(\mu,\nu)}
\mathbb E_{\gamma^{\otimes k}}\left[\widehat\gamma_k f_\lambda\right]
=
\inf_{\lambda\in\Pi(\mu,\nu)} \gamma f_\lambda
=
F_\infty(\gamma),
\]
where we use 
\[
\mathbb E_{\gamma^{\otimes k}}[\widehat\gamma_k f_\lambda]= \frac{1}{k} \sum_{a = 1}^{k} \mathbb E_{\gamma^{\otimes k}}[f_\lambda(X_a, Y_a)] = \mathbb E_{\gamma^{\otimes k}}[f_\lambda(X_1, Y_1)] = \gamma f_\lambda.
\]
It follows that ${\rm DPD}^{(k)}_2(\mu, \nu) \le {\rm Bi}\GW_2(\mu, \nu)$ for every finite
$k$.

Lastly, we prove the convergence \(\lim_{k\to\infty}{\rm DPD}^{(k)}_2(\mu, \nu) = {\rm Bi}\GW_2(\mu, \nu)\). First, observe that
\[
{\rm Bi}\GW_2^2(\mu, \nu) - ({\rm DPD}^{(k)}_2(\mu, \nu))^2
=
\inf_{\gamma\in\Pi(\mu,\nu)}F_\infty(\gamma)
-
\inf_{\gamma\in\Pi(\mu,\nu)}F_k(\gamma)
\le
\sup_{\gamma\in\Pi(\mu,\nu)}
(F_\infty(\gamma) - F_k(\gamma)).
\]
Meanwhile, recall that 
\[
F_\infty(\gamma) - F_k(\gamma) = \inf_{\lambda\in\Pi(\mu,\nu)} \gamma f_\lambda - \mathbb{E}_{\gamma^{\otimes k}}\left[\inf_{\lambda\in\Pi(\mu,\nu)} \widehat\gamma_k f_\lambda\right] 
= \mathbb{E}_{\gamma^{\otimes k}} \left[\inf_{\lambda\in\Pi(\mu,\nu)} \gamma f_\lambda - \inf_{\lambda\in\Pi(\mu,\nu)} \widehat\gamma_k f_\lambda\right],
\]
and from \(\inf_{\lambda\in\Pi(\mu,\nu)} \gamma f_\lambda - \inf_{\lambda\in\Pi(\mu,\nu)} \widehat\gamma_k f_\lambda \le \sup_{\lambda\in\Pi(\mu,\nu)} (\gamma - \widehat\gamma_k) f_\lambda\), we obtain
\[
F_\infty(\gamma) - F_k(\gamma) \le \mathbb{E}_{\gamma^{\otimes k}} \left[\sup_{\lambda\in\Pi(\mu,\nu)} (\gamma - \widehat\gamma_k) f_\lambda\right] = \mathbb{E}_{\gamma^{\otimes k}} \left[\sup_{f \in \mathcal{F}} (\gamma - \widehat\gamma_k) f\right],
\]
where $\mathcal{F} = \{f_\lambda : \lambda \in \Pi(\mu,\nu)\}$ is a class of functions defined on $\mathcal{S} := \mathcal{X} \times \mathcal{Y}$. Therefore, 
\[
{\rm Bi}\GW_2^2(\mu, \nu) - ({\rm DPD}^{(k)}_2(\mu, \nu))^2
\le
\sup_{\gamma\in\Pi(\mu,\nu)} \mathbb{E}_{\gamma^{\otimes k}} \left[\sup_{f \in \mathcal{F}} (\gamma - \widehat\gamma_k) f\right] =: \varepsilon_k.
\]
Now, it suffices to show that \(\varepsilon_k \to 0\) as \(k \to \infty\). According to classical empirical process theory \citep{vanderVaartWellner1996} (see also Appendix \ref{sec:empirical_process_detail}), this is guaranteed to hold if \(\mathcal{F}\) is totally bounded in the sup norm \(\|f-g\|_\infty := \sup_{s\in\mathcal S}|f(s)-g(s)|\), where the compact metric space \(\mathcal{S}\) is equipped with the metric
\(
\rho\bigl((x,y),(x',y')\bigr)
:=
d_{\mathcal X}(x,x')+d_{\mathcal Y}(y,y').
\)
By the Arzel\`a--Ascoli theorem, total boundedness of \(\mathcal{F}\) is equivalent to uniform equicontinuity plus uniform boundedness. To verify these two properties, let
\(D
:=
\max\{
\operatorname{diam}(\mathcal X),
\operatorname{diam}(\mathcal Y)\},
\)
which yields
\(0\le f(s)\le D^2=:M\) for
$s\in\mathcal S$ and
$f \in \mathcal{F}$. This shows uniform boundedness of \(\mathcal{F}\). Next, observe that for $s=(x,y)$ and $s'=(x',y')$, the reverse triangle inequality and the fact that $t\mapsto t^2$ is $2D$-Lipschitz on $[-D,D]$ give
\(
|f(s)-f(s')|
\le
2D\rho(s,s')
\)
uniformly over $f \in \mathcal{F}$. This shows that $\mathcal{F}$ is uniformly equicontinuous. By the Arzel\`a--Ascoli theorem, $\mathcal{F}$ is totally bounded in the sup norm, which in turn implies \(\varepsilon_k \to 0\) as \(k \to \infty\). This completes the proof.
\end{proof}

Let us provide some intuition for \Cref{thm:higher-order-limit}.
For a fixed outer coupling $\gamma$ in \Cref{def:ho-dpd}, the inner
$2$-Wasserstein problem selects a single coupling $\lambda$ to simultaneously
match distances to $k$ reference pairs sampled from $\gamma$.
Allowing $\lambda$ to adapt to the sampled references yields the lower bound
property ${\rm DPD}^{(k)}_2\le {\rm Bi}\GW_2$.
This adaptive advantage decreases with $k$ and vanishes as $k\to\infty$.
The limit is ${\rm Bi}\GW_2$, rather than necessarily $\GW_2$, because
increasing the number of reference points does not impose the additional
constraint $\lambda=\gamma$.

As mentioned earlier, \citet[Theorem~3]{sejourne2021unbalanced} and \citet[Proposition~4.3]{beier2023multimarginal} have shown ${\rm Bi}\GW_2 = \GW_2$ when $d_{\mathcal X}, d_{\mathcal Y}$ are CND. Hence, we have the following corollary, which shows that the order-$k$ DPD converges to GW in such a case.

\begin{corollary}[Convergence to GW for CND distance kernels]
\label{cor:higher-order-gw-limit}
Under the assumptions in \Cref{thm:higher-order-limit}, suppose, in addition, that
$d_{\mathcal X}$ and $d_{\mathcal Y}$, restricted to the corresponding
supports, are CND kernels in the sense of
\Cref{def:conditional-definiteness}. Then ${\rm Bi}\GW_2(\mu,\nu)=\GW_2(\mu,\nu)$ and thus
\[
{\rm DPD}^{(k)}_2(\mu,\nu)
\longrightarrow
\GW_2(\mu,\nu).
\]
In particular, the conclusion holds for compact subsets of real Hilbert
spaces equipped with their ambient norm distances, including Euclidean
spaces.
\end{corollary}

The preceding results describe the asymptotic behavior of the DPD hierarchy. The
following elementary example illustrates that a substantial part of the gap
between ${\rm DPD}_2$ and $\GW_2$ may already be closed by ${\rm DPD}^{(2)}_2$.

\begin{example}[Aligning a semicircle with a semiellipse]
Let $\rho=\operatorname{Unif}[0,\pi]$ be the uniform distribution on $[0,\pi]$, and define
\[
\phi_{\mathcal X}(t)=(\cos t,\sin t),
\qquad
\phi_{\mathcal Y}(t)=\left(\cos t,\frac12\sin t\right),
\qquad
t\in[0,\pi].
\]
Set
$\mu=(\phi_{\mathcal X})_\#\rho$ and
$\nu=(\phi_{\mathcal Y})_\#\rho$, and equip both supports with the ambient
Euclidean distance. The numerically computed values are
\[
{\rm DPD}_2(\mu,\nu)\approx0.1090,
\qquad
{\rm DPD}^{(2)}_2(\mu,\nu)\approx0.1155,
\qquad
{\rm Bi}\GW_2(\mu,\nu)=\GW_2(\mu,\nu)\approx0.1164.
\]
\end{example}
Lastly, we show that $\bigl({\rm DPD}^{(k)}_2\bigr)^2$ converges to ${\rm Bi}\GW_2^2$ as $k \to \infty$ at the rate $O(1/\sqrt{k})$.

\begin{theorem}[Convergence rate of ${\rm DPD}^{(k)}_2$]
\label{lem:higher-order-dpd-rate}
Let $(\mathcal X,d_{\mathcal X},\mu)$ and
$(\mathcal Y,d_{\mathcal Y},\nu)$ be compact metric measure spaces. Let
\(\mathcal S:=\supp(\mu)\times\supp(\nu)\) be equipped with the metric
\(
\rho\bigl((x,y),(x',y')\bigr)
:=
d_{\mathcal X}(x,x')+d_{\mathcal Y}(y,y'),
\)
and let
\[
D
:=
\max\left\{
\operatorname{diam}(\supp(\mu)),
\operatorname{diam}(\supp(\nu))
\right\}.
\]
For $r>0$, let $N(\mathcal S,\rho,r)$ denote the smallest number of
$\rho$-balls of radius $r$ centered in $\mathcal S$ that cover
$\mathcal S$, and define
\[
\mathcal J(\mathcal S,\rho)
:=
\int_0^{\operatorname{diam}_{\rho}(\mathcal S)}
\sqrt{\log N(\mathcal S,\rho,r)}\,\mathrm dr,
\qquad
\operatorname{diam}_{\rho}(\mathcal S)
:=
\sup_{s,s'\in\mathcal S}\rho(s,s').
\]
Then there exists a universal constant $C>0$ such that, for any
$k\ge1$, we have
\[
0
\le
\bigl({\rm Bi}\GW_2(\mu,\nu)\bigr)^2
-
\bigl({\rm DPD}^{(k)}_2(\mu,\nu)\bigr)^2
\le
\frac{CD\,\mathcal J(\mathcal S,\rho)}{\sqrt{k}}.
\]
Moreover, the following hold.
\begin{itemize}
    \item[(i)] If $|\supp(\mu)|=n$ and $|\supp(\nu)|=m$, then, for any
    $k\ge1$,
    \[
    0
    \le
    \bigl({\rm Bi}\GW_2(\mu,\nu)\bigr)^2
    -
    \bigl({\rm DPD}^{(k)}_2(\mu,\nu)\bigr)^2
    \le
    D^2\sqrt{\frac{\log(nm)}{2k}}.
    \]
    \item[(ii)] If $\mathcal X\subset\mathbb R^{q_{\mathcal X}}$ and
    $\mathcal Y\subset\mathbb R^{q_{\mathcal Y}}$, where
    $q_{\mathcal X},q_{\mathcal Y}\ge1$, are equipped with their ambient
    Euclidean distances, then, for any $k\ge1$,
    \[
    0
    \le
    \GW_2^2(\mu,\nu)
    -
    \bigl({\rm DPD}^{(k)}_2(\mu,\nu)\bigr)^2
    \le
    \tilde{C} D^2\sqrt{\frac{q_{\mathcal X}+q_{\mathcal Y}}{k}},
    \]
    where $\tilde{C}>0$ is a universal constant.
\end{itemize}
\end{theorem}

\begin{proof}
We use the notation introduced in the proof of
\Cref{thm:higher-order-limit}. The lower bounds follow from
\Cref{thm:higher-order-limit}, and ${\rm Bi}\GW_2(\mu,\nu)=\GW_2(\mu,\nu)$
in (ii) follows from \Cref{cor:higher-order-gw-limit}. Hence, we only need
to prove the upper bounds. Recall from the proof of
\Cref{thm:higher-order-limit} that
\[
\bigl({\rm Bi}\GW_2(\mu,\nu)\bigr)^2
-
\bigl({\rm DPD}^{(k)}_2(\mu,\nu)\bigr)^2
\le
\sup_{\gamma\in\Pi(\mu,\nu)}
\mathbb{E}_{\gamma^{\otimes k}}
\left[
\sup_{\lambda\in\Pi(\mu,\nu)}
(\gamma - \widehat\gamma_k)f_\lambda
\right],
\]
where $\widehat\gamma_k=\frac1k\sum_{a=1}^k\delta_{(X_a,Y_a)}$ is the
empirical measure of $(X_a,Y_a)_{a=1}^k$ that are i.i.d.\ from $\gamma$.

First, we reduce the supremum over $\lambda$ to a supremum over
$\mathcal S$. For $t=(z,w)\in\mathcal S$, let
\[
h_t(x,y)
:=
\left|
d_{\mathcal X}(x,z)-d_{\mathcal Y}(y,w)
\right|^2,
\qquad
Z_t
:=
(\gamma - \widehat\gamma_k)h_t
=
\frac1k\sum_{a=1}^k
\bigl(\gamma h_t - h_t(X_a,Y_a)\bigr).
\]
Since every $\lambda\in\Pi(\mu,\nu)$ is concentrated on $\mathcal S$, we
have $f_\lambda=\int_{\mathcal S}h_t\,\mathrm d\lambda(t)$, and Fubini's
theorem gives
\[
(\gamma - \widehat\gamma_k)f_\lambda
=
\int_{\mathcal S}Z_t\,\mathrm d\lambda(t)
\le
\sup_{t\in\mathcal S} Z_t.
\]
Consequently,
\begin{equation}
    \bigl({\rm Bi}\GW_2(\mu,\nu)\bigr)^2
    -
    \bigl({\rm DPD}^{(k)}_2(\mu,\nu)\bigr)^2
    \le
    \sup_{\gamma\in\Pi(\mu,\nu)}
    \mathbb{E}_{\gamma^{\otimes k}}
    \left[
    \sup_{t\in\mathcal S} Z_t
    \right].
    \label{eq:rate-reduction-revised}
\end{equation}
Since $\gamma$ is concentrated on $\mathcal S$, we may regard $h_t$ as a
function on $\mathcal S$, and it suffices to bound the right-hand side
of \eqref{eq:rate-reduction-revised} uniformly in $\gamma$.

Next, we show that $(Z_t)_{t\in\mathcal S}$ has sub-Gaussian increments.
For $s=(x,y)\in\mathcal S$ and $t=(z,w),t'=(z',w')\in\mathcal S$, write
\(
\alpha:=d_{\mathcal X}(x,z)-d_{\mathcal Y}(y,w)
\)
and
\(
\beta:=d_{\mathcal X}(x,z')-d_{\mathcal Y}(y,w'),
\)
both of which lie in $[-D,D]$. Then the reverse triangle inequality gives
\[
|h_t(s)-h_{t'}(s)|
=
|\alpha-\beta|\,|\alpha+\beta|
\le
2D\left(
d_{\mathcal X}(z,z')+d_{\mathcal Y}(w,w')
\right)
=
2D\rho(t,t').
\]
In particular, $|Z_t-Z_{t'}|\le4D\rho(t,t')$, so $t\mapsto Z_t$ is
continuous and the supremum over $\mathcal S$ coincides with the supremum
over a countable dense subset of the compact space $\mathcal S$.
Moreover, $Z_t-Z_{t'}$ is the average of $k$ i.i.d.\ centered random
variables taking values in an interval of length $4D\rho(t,t')$, so
Hoeffding's lemma gives
\[
\mathbb{E}_{\gamma^{\otimes k}}
\left[e^{\eta(Z_t-Z_{t'})}\right]
\le
\exp\left(
\frac{\eta^2}{2}\cdot\frac{4D^2\rho(t,t')^2}{k}
\right),
\qquad \eta\in\mathbb R.
\]
That is, the centered process $(Z_t)_{t\in\mathcal S}$ has sub-Gaussian
increments with respect to the metric $2D\rho/\sqrt{k}$. By Dudley's
integral inequality \citep[Section~8.1]{vershynin2018high}, there exists a
universal constant $C_1>0$ such that
\[
\mathbb{E}_{\gamma^{\otimes k}}
\left[
\sup_{t \in \mathcal{S}} Z_t
\right]
\le
\frac{2C_1D}{\sqrt{k}}
\int_0^{\operatorname{diam}_{\rho}(\mathcal S)}
\sqrt{\log N(\mathcal S,\rho,r)}\,\mathrm dr
=
\frac{2C_1D\,\mathcal J(\mathcal S,\rho)}{\sqrt{k}}.
\]
As the right-hand side is independent of $\gamma$, combining this with
\eqref{eq:rate-reduction-revised} proves the first assertion with
$C:=2C_1$.

For (i), observe that $\mathcal S$ consists of $nm$ points. For each
$t\in\mathcal S$, $Z_t$ is the average of $k$ i.i.d.\ centered random variables taking values in an interval of length $D^2$, so Hoeffding's lemma shows that $Z_t$ is sub-Gaussian with variance proxy $D^4/(4k)$. Applying the maximal inequality for sub-Gaussian random variables to the $nm$ random variables $\{Z_t\}_{t\in\mathcal S}$, we
obtain
\[
\mathbb{E}_{\gamma^{\otimes k}}
\left[
\max_{t\in\mathcal S} Z_t
\right]
\le
\sqrt{2\cdot\frac{D^4}{4k}\log(nm)}
=
D^2\sqrt{\frac{\log(nm)}{2k}},
\]
which, together with \eqref{eq:rate-reduction-revised}, proves (i).

Lastly, for (ii), let $q:=q_{\mathcal X}+q_{\mathcal Y}$. Since
$\supp(\mu)$ is contained in a Euclidean ball of radius $D$, the
volumetric argument \citep[Section~4.2]{vershynin2018high} shows that
$\supp(\mu)$ can be covered by at most
$(1+4D/r)^{q_{\mathcal X}}$ balls of radius $r/2$ centered in
$\supp(\mu)$, and similarly for $\supp(\nu)$. As the product of such
covers is an $r$-cover of $(\mathcal S,\rho)$, we have
\(
N(\mathcal S,\rho,r)
\le
(1+4D/r)^{q}
\)
for $r>0$. Using $\operatorname{diam}_{\rho}(\mathcal S)\le2D$, the
substitution $r=2Du$, the inequality $1+2/u\le3/u$ for $0<u\le1$, and
$q\ge1$, we obtain
\[
\mathcal J(\mathcal S,\rho)
\le
2D\int_0^1
\sqrt{q\log(3/u)}\,\mathrm du =: C_2 D \sqrt{q}.
\]
Substituting this into the first
assertion and using ${\rm Bi}\GW_2(\mu,\nu)=\GW_2(\mu,\nu)$ proves (ii), with $\tilde{C}:= C C_2$.
\end{proof}

\subsection{Metric Properties}
\label{sec:metric-property}
\citet[Example~5.6]{memoli2011gromov} provides two metric measure spaces with
strictly positive GW distance but zero ${\rm DPD}^{(1)}_2$, showing that the (pointwise) DPD may fail to distinguish non-isomorphic metric measure spaces. By contrast, this issue disappears for the order-2 DPD: as shown below,
${\rm DPD}^{(2)}_2(\mu,\nu)=0$ implies $\GW_2(\mu,\nu)=0$, and by monotonicity the same implication holds for every $k\ge2$. Since $\GW_2(\mu,\nu)=0$ holds if and only if the spaces are isomorphic, namely, there exists a bijective isometry $T:\supp(\mu)\to\supp(\nu)$ such that $T_\#\mu=\nu$, we see that the order-$k$ DPD characterizes isomorphism between metric measure spaces for all $k \ge 2$. This, together with the pseudometric property of ${\rm DPD}^{(k)}_2$ for any $k \ge 1$ (\Cref{thm:higher-order-dpd-pseudometric}), implies that the order-$k$ DPD with $k \ge 2$ is a metric on the space of compact metric measure spaces up to isomorphism, just like the GW distance.

\begin{theorem}
\label{thm:pair-dpd-separation}
Let $(\mathcal X,d_{\mathcal X},\mu)$ and
$(\mathcal Y,d_{\mathcal Y},\nu)$ be compact metric measure spaces. Then the following are equivalent:
\begin{itemize}
    \item[(i)] ${\rm DPD}^{(2)}_2(\mu, \nu)=0$.
    \item[(ii)] $\GW_2(\mu, \nu)=0$.
    \item[(iii)] $(\mathcal X,d_{\mathcal X},\mu)$ and $(\mathcal Y,d_{\mathcal Y},\nu)$ are isomorphic.
\end{itemize}
\end{theorem}

\begin{proof}
The equivalence of (ii) and (iii) is well known \citep{memoli2011gromov}. By the hierarchy of DPD (\Cref{thm:higher-order-limit}), (ii) implies (i). Hence, we only need to prove that (i) implies (ii). For a compactly supported probability measure
$\eta\in\mathcal P(\mathbb R_+^2)$, define
\[
\Delta(\eta)
:=
\max\left\{
|r_1-r_2|:(r_1,r_2)\in\supp(\eta)
\right\}.
\]
We first show the following:
\begin{equation}
    \Delta\left(\mu_{(x,x')}^{(2)}\right)
    =
    d_{\mathcal X}(x,x') \quad \forall x,x'\in\supp(\mu), \qquad 
    \Delta\left(\nu_{(y,y')}^{(2)}\right)
    =
    d_{\mathcal Y}(y,y') \quad \forall y,y'\in\supp(\nu).
    \label{eq:recover-distance-from-pair-profile}
\end{equation}
Since
\(
\left|
d_{\mathcal X}(x,z)-d_{\mathcal X}(x',z)
\right|
\le
d_{\mathcal X}(x,x')\,
\text{for every }z\in\mathcal X,
\)
we have
$\Delta(\mu_{(x,x')}^{(2)})\le d_{\mathcal X}(x,x')$.
Meanwhile, since the map
\(
\Phi_{x,x'}^{\mathcal X}(z)
:=
\bigl(d_{\mathcal X}(x,z),d_{\mathcal X}(x',z)\bigr)
\)
is continuous, $x\in\supp(\mu)$ implies
\[
\bigl(0,d_{\mathcal X}(x,x')\bigr)
=
\Phi_{x,x'}^{\mathcal X}(x)
\in
\supp\left(
(\Phi_{x,x'}^{\mathcal X})_\#\mu
\right)
=
\supp\left(
\mu_{(x,x')}^{(2)}
\right).
\]
Similarly, $\Delta\left(\nu_{(y,y')}^{(2)}\right) = d_{\mathcal Y}(y,y')$. Hence, we have \eqref{eq:recover-distance-from-pair-profile}. By \citet[Theorem~26]{bauer2025z} and the fact that ${\rm DPD}^{(2)}_2$ is a special case of the $Z$-GW distance, the infimum defining ${\rm DPD}^{(2)}_2$ is attained. Let $\gamma_\star$ be a minimizer. If ${\rm DPD}^{(2)}_2=0$, then
\[
0
=
2\bigl({\rm DPD}^{(2)}_2(\mu,\nu)\bigr)^2
=
\int_{(\mathcal X\times\mathcal Y)^2}
\Wass_2^2\bigl(\mu_{x,x'},\nu_{y,y'}\bigr)
\,\mathrm d\gamma_\star(x,y)\,\mathrm d\gamma_\star(x',y').
\]
Since the integrand is nonnegative,
$\mu_{x,x'}=\nu_{y,y'}$ for $\gamma_\star^{\otimes2}$-almost every
$((x,y),(x',y'))$. Moreover,
$\gamma_\star(\supp(\mu)\times\supp(\nu))=1$. Therefore,
\eqref{eq:recover-distance-from-pair-profile} implies
\(
d_{\mathcal X}(x,x')
=
\Delta(\mu_{x,x'})
=
\Delta(\nu_{y,y'})
=
d_{\mathcal Y}(y,y')
\)
for $\gamma_\star^{\otimes2}$-almost every pair. Consequently,
\[
\GW_2^2(\mu,\nu)
\le
\int_{(\mathcal X\times\mathcal Y)^2}
\left|
d_{\mathcal X}(x,x')-d_{\mathcal Y}(y,y')
\right|^2
\,\mathrm d\gamma_\star(x,y)\,\mathrm d\gamma_\star(x',y')
=
0.
\]
Thus, ${\rm DPD}^{(2)}_2(\mu,\nu)=0$ implies $\GW_2(\mu,\nu)=0$. This completes the proof.
\end{proof}

The preceding result shows that the order-$k$ DPD is a symmetric pre-metric (satisfying all metric axioms but the triangle inequality) for all $k \ge 2$. The remaining triangle inequality can be obtained for any $k \ge 1$, as shown in the next theorem. Taken together, these results reveal a sharp distinction between the order-1 and higher-order DPDs in the
hierarchy: ${\rm DPD}^{(1)}_2$ is generally only a pseudometric, whereas
${\rm DPD}^{(k)}_2$ for $k\ge2$ is a metric modulo measure-preserving isometry.

\begin{theorem}[Pseudometric property of higher-order DPD]
\label{thm:higher-order-dpd-pseudometric}
Let $\mathfrak M_c$ denote the collection of compact metric measure spaces.
For every integer $k\ge1$, ${\rm DPD}^{(k)}_2$ is a pseudometric on
$\mathfrak M_c$.
\end{theorem}

\begin{proof}
Nonnegativity and ${\rm DPD}^{(k)}_2(\mu,\mu)=0$ are immediate. Symmetry follows by
transposing a coupling and using symmetry of $\Wass_2$. It remains to prove the triangle inequality. 
Let $(\mathcal Z,d_{\mathcal Z},\xi)$ be another compact metric
measure space. Fix
\(
\gamma_{\mathcal X\mathcal Y}\in\Pi(\mu,\nu),
\gamma_{\mathcal Y\mathcal Z}\in\Pi(\nu,\xi).
\)
By the gluing lemma \citep{villani2009optimal}, there exists a probability
measure $\pi$ on $\mathcal X\times\mathcal Y\times\mathcal Z$ whose
$(\mathcal X,\mathcal Y)$- and $(\mathcal Y,\mathcal Z)$-marginals are
$\gamma_{\mathcal X\mathcal Y}$ and
$\gamma_{\mathcal Y\mathcal Z}$, respectively. Set
\(
\gamma_{\mathcal X\mathcal Z}
:=
(P_{\mathcal X},P_{\mathcal Z})_\#\pi
\in\Pi(\mu,\xi).
\)
For every $(x_1,\ldots,x_k)\in\mathcal X^k$,
$(y_1,\ldots,y_k)\in\mathcal Y^k$, and $(z_1,\ldots,z_k)\in\mathcal Z^k$, the triangle
inequality for $\Wass_2$ gives
\[
\Wass_2\bigl(\mu_{(x_1,\ldots,x_k)}^{(k)},\xi_{(z_1,\ldots,z_k)}^{(k)}\bigr)
\le
\Wass_2\bigl(\mu_{(x_1,\ldots,x_k)}^{(k)},\nu_{(y_1,\ldots,y_k)}^{(k)}\bigr)
+
\Wass_2\bigl(\nu_{(y_1,\ldots,y_k)}^{(k)},\xi_{(z_1,\ldots,z_k)}^{(k)}\bigr).
\]
Minkowski's inequality in $L_2(\pi^{\otimes k})$ therefore yields
\begin{equation*}
    \begin{split}
        &\left(
        \int_{(\mathcal X\times\mathcal Y\times\mathcal Z)^k}
        \Wass_2^2\bigl(\mu_{(x_1,\ldots,x_k)}^{(k)},\xi_{(z_1,\ldots,z_k)}^{(k)}\bigr)
        \,\mathrm d\pi^{\otimes k}((x_1,y_1,z_1),\ldots,(x_k,y_k,z_k))
        \right)^{1/2}
        \\
        &\quad\le
        \left(
        \int
        \Wass_2^2\bigl(\mu_{(x_1,\ldots,x_k)}^{(k)},\nu_{(y_1,\ldots,y_k)}^{(k)}\bigr)
        \,\mathrm d\pi^{\otimes k}
        \right)^{1/2} +
        \left(
        \int
        \Wass_2^2\bigl(\nu_{(y_1,\ldots,y_k)}^{(k)},\xi_{(z_1,\ldots,z_k)}^{(k)}\bigr)
        \,\mathrm d\pi^{\otimes k}
        \right)^{1/2},
    \end{split}
\end{equation*}
which---as the relevant marginals of $\pi^{\otimes k}$ are
$\gamma_{\mathcal X\mathcal Z}^{\otimes k}$,
$\gamma_{\mathcal X\mathcal Y}^{\otimes k}$, and
$\gamma_{\mathcal Y\mathcal Z}^{\otimes k}$---implies that 
\begin{equation*}
    \begin{split}
        &\left(
        \int_{(\mathcal X\times\mathcal Y\times\mathcal Z)^k}
        \Wass_2^2\bigl(\mu_{(x_1,\ldots,x_k)}^{(k)},\xi_{(z_1,\ldots,z_k)}^{(k)}\bigr)
        \,\mathrm d\gamma_{\mathcal X\mathcal Z}^{\otimes k}
        \right)^{1/2}
        \\
        &\quad\le
        \left(
        \int
        \Wass_2^2\bigl(\mu_{(x_1,\ldots,x_k)}^{(k)},\nu_{(y_1,\ldots,y_k)}^{(k)}\bigr)
        \,\mathrm d\gamma_{\mathcal X\mathcal Y}^{\otimes k}
        \right)^{1/2} +
        \left(
        \int
        \Wass_2^2\bigl(\nu_{(y_1,\ldots,y_k)}^{(k)},\xi_{(z_1,\ldots,z_k)}^{(k)}\bigr)
        \,\mathrm d\gamma_{\mathcal Y\mathcal Z}^{\otimes k}
        \right)^{1/2}.
    \end{split}
\end{equation*}
Taking the infimum over the two initially arbitrary couplings proves
\[
{\rm DPD}^{(k)}_2(\mu,\xi)
\le
{\rm DPD}^{(k)}_2(\mu,\nu)
+
{\rm DPD}^{(k)}_2(\nu,\xi).
\]
This completes the proof.
\end{proof}

\begin{corollary}[Metric property of ${\rm DPD}^{(k)}_2$ for $k\ge2$]
\label{cor:higher-order-dpd-metric}
For every integer $k\ge2$, ${\rm DPD}^{(k)}_2$ defines a metric on
$\mathfrak M_c/\cong$, the set of equivalence classes of $\mathfrak M_c$ under isomorphism, which we denote by $\cong$.
\end{corollary}

\begin{proof}
Fix $k\ge2$. In view of \Cref{thm:higher-order-dpd-pseudometric}, it suffices to show that two metric measure spaces $(\mathcal X,d_{\mathcal X},\mu)$ and $(\mathcal Y,d_{\mathcal Y},\nu)$ are isomorphic if and only if ${\rm DPD}^{(k)}_2(\mu,\nu)=0$. We have already shown this for $k=2$ in \Cref{thm:pair-dpd-separation}. For $k \ge 3$, the hierarchy shows that ${\rm DPD}^{(k)}_2(\mu,\nu) = 0$ implies ${\rm DPD}^{(2)}_2(\mu,\nu)=0$, and thus the two metric measure spaces are isomorphic. Conversely, if the two spaces are isomorphic, then $\GW_2(\mu,\nu)=0$, and thus ${\rm DPD}^{(k)}_2(\mu,\nu) = 0$ by the hierarchy again.
\end{proof}
This contrast with the (pointwise) DPD, which is generally only a pseudometric, highlights the importance of incorporating higher-order interactions in the DPD framework to achieve a complete characterization of metric measure spaces.

Since ${\rm DPD}^{(k)}_2 \le \GW_2$ for all $k \ge 2$, a small GW distance automatically entails a small order-$k$ DPD. A natural question that arises is whether the converse holds quantitatively---that is, whether a small order-$k$ DPD certifies a small GW distance. As it turns out, the answer is affirmative under a mild mass growth condition, as established in the following theorem. Together with the lower bound on $\GW_2$ in \Cref{thm:higher-order-limit}, this yields a two-sided comparison between $\GW_2$ and ${\rm DPD}^{(k)}_2$ for $k\ge2$.

\begin{theorem}
\label{thm:dpd-gw-quantitative-comparison}
Let $(\mathcal X,d_{\mathcal X},\mu)$ and
$(\mathcal Y,d_{\mathcal Y},\nu)$ be compact metric measure spaces.
Suppose that, for some $D>0$,
\(
\max\left\{
\operatorname{diam}(\supp(\mu)),
\operatorname{diam}(\supp(\nu))
\right\}\le D.
\)
Assume that there exist $c>0$, $s\ge0$, and $r_0>0$ such that
\begin{equation}
    \mu\bigl(\mathbb B_{\mathcal X}(x,r)\bigr)\ge cr^s,
    \qquad
    \nu\bigl(\mathbb B_{\mathcal Y}(y,r)\bigr)\ge cr^s
    \label{eq:uniform-lower-mass-bound}
\end{equation}
for all $x\in\supp(\mu)$, $y\in\supp(\nu)$, and $0<r\le r_0$,
where $\mathbb B_{\mathcal X}(x,r)$ and $\mathbb B_{\mathcal Y}(y,r)$ denote
open balls in the respective metrics.
Set
\[
c_0:=
c \cdot \min\left\{1,\left(\frac{2r_0}{D}\right)^s\right\},
\qquad
C_s:=
\left(
\frac{2^s(s+1)(s+2)}{c_0}
\right)^{1/(s+2)}.
\]
Then, for every integer $k\ge2$,
\begin{equation}
    \GW_2(\mu,\nu)
    \le
    C_s
    \bigl({\rm DPD}^{(k)}_2(\mu,\nu)\bigr)^{2/(s+2)}.
    \label{eq:dpd-gw-holder-comparison}
\end{equation}
In particular, if both supports are finite and every atom of
$\mu$ and $\nu$ has mass at least $m_*>0$, then, for every $k\ge2$,
\begin{equation}
    \GW_2(\mu,\nu)
    \le
    \sqrt{2/{m_*}}\,{\rm DPD}^{(k)}_2(\mu,\nu).
    \label{eq:dpd-gw-finite-comparison}
\end{equation}
\end{theorem}

\begin{proof}
First, \eqref{eq:uniform-lower-mass-bound} and $c_0 \le c$ imply
\begin{equation}
    \mu\bigl(\mathbb B_{\mathcal X}(x,r)\bigr)\ge c_0r^s,
    \qquad
    \nu\bigl(\mathbb B_{\mathcal Y}(y,r)\bigr)\ge c_0r^s,
    \qquad 0<r\le D/2.
    \label{eq:extended-lower-mass-bound}
\end{equation}
Indeed, the assertion follows immediately
when $r\le r_0$.
If $r_0<r\le D/2$, then
\[
\mu\bigl(\mathbb B_{\mathcal X}(x,r)\bigr)
\ge
\mu\bigl(\mathbb B_{\mathcal X}(x,r_0)\bigr)
\ge cr_0^s
\ge
c\left(\frac{2r_0}{D}\right)^s r^s
=c_0r^s.
\]
The same argument applies to $\nu$.

Fix $x,x'\in\supp(\mu)$ and $y,y'\in\supp(\nu)$, and write
\[
a:=d_{\mathcal X}(x,x'),
\qquad
b:=d_{\mathcal Y}(y,y'),
\qquad
\delta:=|a-b|\le D.
\]
We claim that
\begin{equation}
    \Wass_2^2(\mu_{x,x'},\nu_{y,y'})
    \ge
    \frac{2^{1-s}c_0}{(s+1)(s+2)}
    \delta^{s+2}.
    \label{eq:pair-profile-quantitative-separation}
\end{equation}
The claim is trivial if $\delta=0$.
By symmetry, we may assume $a>b$, so that $\delta=a-b>0$.

Let $\rho:=\mu_{x,x'}$, $\eta:=\nu_{y,y'}$, and define
\(
h(u):=|u_1-u_2|, u=(u_1,u_2)\in\mathbb R^2.
\)
The function $h$ is $\sqrt{2}$-Lipschitz with respect to
the Euclidean norm because 
\[
|h(u)-h(v)|^2 = ||u_1 - u_2| - |v_1 - v_2||^2 \le \left(|u_1 - v_1| + |u_2 - v_2|\right)^2 \le 2 \|u - v\|_2^2
\]
for all $u = (u_1,u_2), v = (v_1,v_2) \in \mathbb R^2$.
Moreover, the reverse triangle inequality gives
$h(v)\le b$ for $\eta$-almost every $v$.
Hence, for any $\lambda\in\Pi(\rho,\eta)$,
\(
\|u-v\|_2^2
\ge
\frac12\bigl(h(u)-b\bigr)_+^2
\)
for $\lambda$-almost every $(u,v)$, where
$t_+:=\max\{t,0\}$.
Integrating this inequality and taking the infimum over $\lambda$ yield
\begin{equation}
    \Wass_2^2(\rho,\eta)
    \ge
    \frac12\int
    \bigl(h(u)-b\bigr)_+^2\,\dd\rho(u)=
    \int_0^\infty
    t\,\rho\bigl(\{u:h(u)>b+t\}\bigr)\,\dd t,
    \label{eq:profile-tail-lower-bound}
\end{equation}
where the equality follows from the layer-cake representation: for any nonnegative measurable function $f$ and measure $\rho$,
\begin{equation*}
    \int f^2(u) \, \dd \rho(u) = \int_0^\infty 2 t \rho(\{u : f(u) > t\}) \, \dd t,
\end{equation*}
which we apply to $f(u) = (h(u) - b)_+$. For $0<t<\delta$, set $r=(\delta-t)/2$ and define
\(
\Phi(z):=
\bigl(d_{\mathcal X}(x,z),d_{\mathcal X}(x',z)\bigr).
\)
If $z\in \mathbb B_{\mathcal X}(x,r)$, then
\[
h(\Phi(z))
\ge
d_{\mathcal X}(x',z)-d_{\mathcal X}(x,z)
\ge
a-2d_{\mathcal X}(x,z)
>
a-2r=b+t.
\]
The same conclusion holds for
$z\in \mathbb B_{\mathcal X}(x',r)$ by interchanging $x$ and $x'$.
These two balls are disjoint because $2r<\delta\le a$.
Since $\rho=\Phi_\#\mu$, this means $\mathbb B_{\mathcal X}(x,r)\cup\mathbb B_{\mathcal X}(x',r) \subset \Phi^{-1}(\{u:h(u)>b+t\})$. Hence, together with \eqref{eq:extended-lower-mass-bound} and $r<D/2$, we have
\[
\rho\bigl(\{u:h(u)>b+t\}\bigr)
\ge
\mu\bigl(\mathbb B_{\mathcal X}(x,r)\bigr)
+
\mu\bigl(\mathbb B_{\mathcal X}(x',r)\bigr)
\ge
2c_0\left(\frac{\delta-t}{2}\right)^s.
\]
Substituting this estimate into
\eqref{eq:profile-tail-lower-bound}, we obtain
\[
\Wass_2^2(\rho,\eta)
\ge
2^{1-s}c_0
\int_0^\delta t(\delta-t)^s\,\dd t
=
\frac{2^{1-s}c_0}{(s+1)(s+2)}
\delta^{s+2}.
\]
This proves \eqref{eq:pair-profile-quantitative-separation}.

Now fix $\gamma\in\Pi(\mu,\nu)$ and write
\(
\Delta(x,y,x',y')
:=
\left|
d_{\mathcal X}(x,x')-d_{\mathcal Y}(y,y')
\right|.
\)
Integrating \eqref{eq:pair-profile-quantitative-separation}
against $\gamma^{\otimes2}$ and applying Jensen's inequality give
\begin{align*}
    \frac12
    \int
    \Wass_2^2(\mu_{x,x'},\nu_{y,y'})
    \,\dd\gamma^{\otimes2}
    &\ge
    \frac{c_0}{2^s(s+1)(s+2)}
    \int \Delta^{s+2}\,\dd\gamma^{\otimes2}
    \\
    &\ge
    \frac{c_0}{2^s(s+1)(s+2)}
    \left(
    \int \Delta^2\,\dd\gamma^{\otimes2}
    \right)^{(s+2)/2}.
\end{align*}
Taking the infimum over $\gamma$ and using the definitions of
${\rm DPD}^{(2)}_2$ and $\GW_2$, we obtain
\[
\bigl({\rm DPD}^{(2)}_2(\mu,\nu)\bigr)^2
\ge
\frac{c_0}{2^s(s+1)(s+2)}
\bigl(\GW_2(\mu,\nu)\bigr)^{s+2}.
\]
Together with
\(
{\rm DPD}^{(2)}_2(\mu,\nu)
\le
{\rm DPD}^{(k)}_2(\mu,\nu), k\ge2,
\)
from \Cref{thm:higher-order-limit}, this proves
\eqref{eq:dpd-gw-holder-comparison}.

Finally, in the finite-support setting, every ball centered at
a support point contains an atom of mass at least $m_*$.
Thus \eqref{eq:uniform-lower-mass-bound} holds with
$s=0$ and $c=m_*$, for any $r_0>0$.
In this case $c_0=m_*$ and $C_0=\sqrt{2/m_*}$, which yields
\eqref{eq:dpd-gw-finite-comparison}.
\end{proof}

\subsection{Kernel Profile Extension}
\label{subsec:kernel-profile-extension}
The idea of aligning pairwise distances through GW can be generalized to any suitable pairwise quantities. For instance, \citet{peyre2016gromov} observed that the GW objective remains informative when its inputs are not distance matrices, in particular when they are kernel
matrices. \citet{chowdhury2019network} subsequently placed this observation in the framework of measure networks, where general square-matrix representations induce a GW-type pseudometric. This flexibility underlies GW learning for graph matching and partitioning with adjacency matrices \citep{xu2019gromov} and with heat-kernel matrices \citep{chowdhury2021generalized}. Likewise, the DPD can be extended to general profiles of pairwise quantities. 

To be concrete, given compact metric spaces $\mathcal X$ and $\mathcal Y$ equipped with
Borel probability measures $\mu$ and $\nu$, respectively, let
\[
S_{\mathcal X}:\mathcal X\times\mathcal X\to\mathbb R,
\qquad
S_{\mathcal Y}:\mathcal Y\times\mathcal Y\to\mathbb R
\]
be continuous functions, which we will simply call kernels.\footnote{Although the term \emph{kernel} often refers to a symmetric positive semidefinite function, we do not impose these restrictions here.} The generalized GW discrepancy associated with the two kernels is
\begin{equation}
\GW_2^S(\mu,\nu)
:=
\left(
\inf_{\gamma\in\Pi(\mu,\nu)}
\int_{\mathcal X\times\mathcal Y}
\int_{\mathcal X\times\mathcal Y}
\left|
S_{\mathcal X}(x,x')-S_{\mathcal Y}(y,y')
\right|^2
\,\mathrm d\gamma(x,y)\,\mathrm d\gamma(x',y')
\right)^{1/2},
\label{eq:kernel-gw}
\end{equation}
and its bilinear relaxation is
\begin{equation}
{\rm Bi}\GW_2^S(\mu,\nu)
:=
\left(
\inf_{\gamma,\lambda\in\Pi(\mu,\nu)}
\int_{\mathcal X\times\mathcal Y}
\int_{\mathcal X\times\mathcal Y}
\left|
S_{\mathcal X}(x,x')-S_{\mathcal Y}(y,y')
\right|^2
\,\mathrm d\gamma(x,y)\,\mathrm d\lambda(x',y')
\right)^{1/2}.
\label{eq:kernel-bigw}
\end{equation}

In the same way, we define kernel profiles. For $\mathbf x=(x_1,\ldots,x_k)\in\mathcal X^k$, define the order-$k$ kernel-evaluation map
\[
\Phi_{\mathbf x}^{S_{\mathcal X}}(z)
:=
\bigl(
S_{\mathcal X}(x_1,z),\ldots,S_{\mathcal X}(x_k,z)
\bigr),
\qquad
z\in\mathcal X,
\]
and the corresponding order-$k$ kernel profile by
\begin{equation}
\mu_{\mathbf x}^{S_{\mathcal X},(k)}
:=
\bigl(\Phi_{\mathbf x}^{S_{\mathcal X}}\bigr)_\#\mu
\in\mathcal P_2(\mathbb R^k).
\label{eq:def-order-k-kernel-profile}
\end{equation}
Analogously, for $\mathbf y=(y_1,\ldots,y_k)\in\mathcal Y^k$, define
\(
\nu_{\mathbf y}^{S_{\mathcal Y},(k)}
:=
\bigl(
S_{\mathcal Y}(y_1,\cdot),\ldots,S_{\mathcal Y}(y_k,\cdot)
\bigr)_\#\nu
\in\mathcal P_2(\mathbb R^k).
\)
We then define the higher-order kernel-profile discrepancy as the average discrepancy between the kernel profiles.

\begin{definition}[Higher-order kernel-profile discrepancy]
\label{def:ho-kpd}
Let $S=(S_{\mathcal X},S_{\mathcal Y})$. For every integer $k\ge1$, define
\[
{\rm KPD}^{S,(k)}_2(\mu,\nu)
:=
\frac1{\sqrt{k}}
\left(
\inf_{\gamma\in\Pi(\mu,\nu)}
\int_{(\mathcal X\times\mathcal Y)^k}
\Wass_2^2
\bigl(\mu_{(x_1, \ldots, x_k)}^{S_{\mathcal X}, (k)},\nu_{(y_1, \ldots, y_k)}^{S_{\mathcal Y}, (k)}\bigr)
\,\mathrm d\gamma^{\otimes k}((x_1, y_1), \ldots, (x_k, y_k))
\right)^{1/2}.
\]
\end{definition}
Analogous to \Cref{thm:higher-order-limit}, we have the following hierarchy of kernel-profile discrepancies.

\begin{theorem}[Higher-order kernel-profile hierarchy]
\label{thm:higher-order-kernel-limit}
Let $\mathcal X$ and $\mathcal Y$ be compact metric spaces equipped with Borel probability measures $\mu$ and $\nu$, respectively, and let
\(
S_{\mathcal X}:\mathcal X\times\mathcal X\to\mathbb R,
S_{\mathcal Y}:\mathcal Y\times\mathcal Y\to\mathbb R
\)
be continuous functions, which we also call kernels. Set $S=(S_{\mathcal X},S_{\mathcal Y})$. Then, for any $k\ge1$, we have
\[
{\rm KPD}^{S,(k)}_2(\mu,\nu)
\le
{\rm KPD}^{S,(k+1)}_2(\mu,\nu),
\qquad
{\rm KPD}^{S,(k)}_2(\mu,\nu)
\le
{\rm Bi}\GW_2^S(\mu,\nu).
\]
Moreover, we have
\[
\lim_{k\to\infty}
{\rm KPD}^{S,(k)}_2(\mu,\nu)
=
{\rm Bi}\GW_2^S(\mu,\nu).
\]
\end{theorem}

\begin{proof}
For $\lambda\in\Pi(\mu,\nu)$, define
\(
f_\lambda^S(x,y)
:=
\int_{\mathcal X\times\mathcal Y}
\left|
S_{\mathcal X}(x,z)-S_{\mathcal Y}(y,w)
\right|^2
\,\mathrm d\lambda(z,w).
\)
The inequalities follow from the same argument as in the proof of \Cref{thm:higher-order-limit}. The same is true for the limit, provided that the class
\(\mathcal F
:=
\{f_\lambda^S:\lambda\in\Pi(\mu,\nu)\}
\)
is totally bounded in the sup norm (see Appendix \ref{sec:empirical_process_detail} for details). By the Arzel\`a--Ascoli theorem, this is equivalent to uniform equicontinuity plus uniform boundedness of $\mathcal F$. Uniform boundedness follows from the fact that the continuous functions $S_{\mathcal X}$ and $S_{\mathcal Y}$ on compact spaces are bounded. Next, for uniform equicontinuity, observe that for $(x, y), (x', y') \in \mathcal X \times \mathcal Y$, we have
\begin{equation*}
    \begin{split}
        |f_\lambda^S(x,y) - f_\lambda^S(x',y')| 
        & \leq \int_{\mathcal X\times\mathcal Y} \left||S_{\mathcal X}(x,z) - S_{\mathcal Y}(y,w)|^2 - |S_{\mathcal X}(x',z) - S_{\mathcal Y}(y',w)|^2 \right| \,\mathrm d\lambda(z,w) \\
        & \leq M \int_{\mathcal X\times\mathcal Y} \left(|S_{\mathcal X}(x,z) - S_{\mathcal X}(x',z)| + |S_{\mathcal Y}(y,w) - S_{\mathcal Y}(y',w)|\right) \,\mathrm d\lambda(z,w),
    \end{split}
\end{equation*}
where $M = 2(\sup_{x, z \in \mathcal X} |S_{\mathcal X}(x,z)| + \sup_{y, w \in \mathcal Y} |S_{\mathcal Y}(y,w)|)$. As $\lambda \in \Pi(\mu,\nu)$, we conclude 
\begin{equation*}
    \begin{split}
        |f_\lambda^S(x,y) - f_\lambda^S(x',y')| 
        & \leq M \left(\int_{\mathcal X} |S_{\mathcal X}(x,z) - S_{\mathcal X}(x',z)| \, \mathrm d\mu(z) + \int_{\mathcal Y} |S_{\mathcal Y}(y,w) - S_{\mathcal Y}(y',w)| \, \mathrm d\nu(w)\right) \\
        & \leq M \left(\sup_{z \in \mathcal X} |S_{\mathcal X}(x,z) - S_{\mathcal X}(x',z)| + \sup_{w \in \mathcal Y} |S_{\mathcal Y}(y,w) - S_{\mathcal Y}(y',w)|\right).
    \end{split}
\end{equation*}
Fix $\epsilon > 0$. Since $S_{\mathcal X}$ and $S_{\mathcal Y}$ are continuous on compact spaces, they are uniformly continuous. Thus, we can find $\delta > 0$ such that $d_{\mathcal X}(x,x'), d_{\mathcal Y}(y,y') < \delta$ implies $|S_{\mathcal X}(x,z) - S_{\mathcal X}(x',z)| < \frac{\epsilon}{2 M}$ for all $z \in \mathcal X$ and $|S_{\mathcal Y}(y,w) - S_{\mathcal Y}(y',w)| < \frac{\epsilon}{2 M}$ for all $w \in \mathcal Y$. From the above inequality, this means that $|f_\lambda^S(x,y) - f_\lambda^S(x',y')| < \epsilon$ for all $\lambda \in \Pi(\mu,\nu)$, which shows that $\mathcal F$ is uniformly equicontinuous. Hence, $\mathcal F$ is totally bounded in the sup norm by the Arzel\`a--Ascoli theorem. The rest of the proof follows that of \Cref{thm:higher-order-limit}.
\end{proof}

Again, by \citet[Theorem~3]{sejourne2021unbalanced} and \citet[Proposition~4.3]{beier2023multimarginal}, we have ${\rm Bi}\GW_2^S = \GW_2^S$ when the similarity kernels $S_{\mathcal X}$ and $S_{\mathcal Y}$ are both CPD or both CND. Hence, we conclude that the order-$k$ kernel-profile discrepancy converges to the corresponding GW discrepancy.

\begin{corollary}[Tightness under conditional definiteness]
\label{cor:higher-order-kernel-gw-limit}
Under the assumptions in \Cref{thm:higher-order-kernel-limit}, suppose, in addition, that $S_{\mathcal X}$ and $S_{\mathcal Y}$ are
symmetric, and both are CND (or CPD). Then
\(
{\rm Bi}\GW_2^S(\mu,\nu)
=
\GW_2^S(\mu,\nu),
\)
and thus
\[
{\rm KPD}^{S,(k)}_2(\mu,\nu)
\longrightarrow
\GW_2^S(\mu,\nu).
\]
\end{corollary}

\begin{remark}
Every positive semidefinite kernel is CPD, so
\Cref{cor:higher-order-kernel-gw-limit} applies in particular to
positive semidefinite similarity kernels. For a finite undirected graph with a symmetric positive-semidefinite
Laplacian $L
=
U\operatorname{diag}(\lambda_1,\ldots,\lambda_n)U^\top,
\lambda_i\ge0$,
the heat-kernel matrix satisfies
\[
K_t
=
\exp(-tL)
=
U\operatorname{diag}
\bigl(e^{-t\lambda_1},\ldots,e^{-t\lambda_n}\bigr)U^\top
\succeq0,
\qquad
t>0.
\]
Consequently, the higher-order heat-kernel profile hierarchy converges to the
corresponding heat-kernel GW discrepancy. This provides a theoretical connection between the higher-order
kernel-profile hierarchy and heat-kernel-based GW
graph matching.
\end{remark}

\section{Optimization Landscape Comparison between ${\rm DPD}^{(2)}_2$ and $\GW_2$}
\label{sec:landscape}
The results above suggest that the order-2 DPD, namely, ${\rm DPD}^{(2)}_2$ is another metric on the space of compact metric measure spaces that characterizes measure-preserving isometry. As with $\GW_2$, computing ${\rm DPD}^{(2)}_2$ entails solving a
nonconvex quadratic optimization problem. Then, a natural question arises: what benefit can the new metric ${\rm DPD}^{(2)}_2$ bring?

We answer this question from a computational perspective by analyzing the landscapes of $\GW_2$ and ${\rm DPD}^{(2)}_2$, the two nonconvex quadratic optimization problems. In practice, both problems can be
tackled by iterative algorithms such as the Frank--Wolfe (FW) method
\citep{flamary2021pot,vincent2022semi}, whose
behavior is governed by the linearizations of the two objectives. We therefore
compare these linearizations, as well as the stationary points and local minimizers of the
two objectives. 

Throughout this section, we work in the discrete setting of
\Cref{eg:discrete-empical} and write
$A_{ij}=d_{\mathcal X}(x_i,x_j)$ and $B_{k\ell}=d_{\mathcal Y}(y_k,y_\ell)$. The discrete counterpart of the function $f_\lambda$ in the proof of
\Cref{thm:higher-order-limit} is defined, for every $\lambda\in\Pi(a,b)$, by
\(
f_\lambda(i,k)
:=
\sum_{j=1}^n\sum_{\ell=1}^m
(A_{ij}-B_{k\ell})^2\,\lambda_{j\ell},\ i\in[n],\ k\in[m],
\)
and, by \eqref{eq:discrete-gw2},
$\GW_2^2(\widehat\mu,\widehat\nu)=\min_{\Gamma\in\Pi(a,b)}F_{\rm GW}(\Gamma)$
with
\[
F_{\rm GW}(\Gamma)
:=
\langle f_\Gamma,\Gamma\rangle
=
\sum_{i,j=1}^n\sum_{k,\ell=1}^m(A_{ij}-B_{k\ell})^2\,\Gamma_{ik}\Gamma_{j\ell}.
\]
For $i,j\in[n]$ and $k,\ell\in[m]$, we write the empirical pairwise distance
profiles of \Cref{eg:pairdp} as
\(
\widehat\mu_{ij}
:=
\sum_{t=1}^n a_t\delta_{(A_{it},A_{jt})},
\widehat\nu_{k\ell}
:=
\sum_{s=1}^m b_s\delta_{(B_{ks},B_{\ell s})}.
\)
Similarly, by \Cref{eg:pairdp}, the functional $F_2$ in
\eqref{eq:dpd_Fk} becomes
\[
F_2(\Gamma)
=
\frac12\sum_{i,j=1}^n\sum_{k,\ell=1}^mV_{ik,j\ell}\,\Gamma_{ik}\Gamma_{j\ell},
\qquad
V_{ik,j\ell}
:=
\Wass_2^2\bigl(\widehat\mu_{ij},\widehat\nu_{k\ell}\bigr),
\]
so that
$\bigl({\rm DPD}^{(2)}_2(\widehat\mu,\widehat\nu)\bigr)^2=\min_{\Gamma\in\Pi(a,b)}F_2(\Gamma)$.

Since $F_{\rm GW}$ is a quadratic form whose coefficients are symmetric under
exchanging $(i,k)$ and $(j,\ell)$, we have
$\nabla F_{\rm GW}(\Gamma)=2f_\Gamma$ for every $\Gamma\in\Pi(a,b)$, namely, 
\[
\bigl(\nabla F_{\rm GW}(\Gamma)\bigr)_{ik}=2 f_{\Gamma}(i, k) = 2
\sum_{j,\ell} (A_{ij}-B_{k\ell})^2\,\Gamma_{j\ell}.
\]
Meanwhile, we have
\begin{equation}
\bigl(\nabla F_2(\Gamma)\bigr)_{ik}=\sum_{j,\ell}V_{ik,j\ell}\Gamma_{j\ell},
\qquad V_{ik,j\ell}=\min_{\lambda\in\Pi(a,b)}\bigl\{f_\lambda(i,k)+f_\lambda(j,\ell)\bigr\}.
\label{eq:f2-gradient}
\end{equation}
To see this, recall from the proof of Theorem \ref{thm:higher-order-limit} that $V_{ik,j\ell}=\min_{\lambda\in\Pi(a,b)}\{f_\lambda(i,k)+f_\lambda(j,\ell)\}$, which was based on \Cref{lem:profile-coupling-lifting} applied to the pairwise
distance profiles. Since $V_{ik,j\ell}=V_{j\ell,ik}$, differentiating $F_2$ gives the first
identity in \eqref{eq:f2-gradient}.


Now, we are ready to compare the linearizations. Given the current iterate $\Gamma$, we solve the following to obtain the next iterate:
\begin{equation*}
    \argmin_{S\in\Pi(a,b)}\langle\nabla F_{\rm GW}(\Gamma),S\rangle,
    \qquad
    \argmin_{S\in\Pi(a,b)}\langle\nabla F_2(\Gamma),S\rangle.
\end{equation*}
Hence, we mainly compare the gradients $\nabla F_{\rm GW}(\Gamma)$ and $\nabla F_2(\Gamma)$. We first note from $\nabla F_{\rm GW}(\Gamma)=2f_\Gamma$ and \eqref{eq:f2-gradient} that
\begin{align}
    \tfrac12\bigl(\nabla F_{\rm GW}(\Gamma)\bigr)_{ik}+F_{\rm GW}(\Gamma)
    &=\sum_{j,\ell}\Gamma_{j\ell}\bigl[f_\Gamma(i,k)+f_\Gamma(j,\ell)\bigr],
    \label{eq:gw-linearization-avg}\\
    \bigl(\nabla F_2(\Gamma)\bigr)_{ik}
    &=\sum_{j,\ell}\Gamma_{j\ell}\min_{\lambda\in\Pi(a,b)}\bigl[f_\lambda(i,k)+f_\lambda(j,\ell)\bigr].
    \label{eq:f2-linearization-avg}
\end{align}
Here, \eqref{eq:gw-linearization-avg} multiplies a constant to $\nabla F_{\rm GW}(\Gamma)$ and adds a constant $F_{\rm GW}(\Gamma)$, which does not change the update step. Hence, by comparing the right-hand sides of \eqref{eq:gw-linearization-avg} and \eqref{eq:f2-linearization-avg}, we can compare the update steps of $\GW_2$ and ${\rm DPD}^{(2)}_2$. While both linearizations average over reference pairs $(x_j,y_\ell)$ with weights
$\Gamma_{j\ell}$, a closer inspection reveals a fundamental difference in how they compare the pairwise profiles
$\widehat\mu_{ij}$ and $\widehat\nu_{k\ell}$. Specifically, the GW linearization evaluates
\(
f_\Gamma(i,k)+f_\Gamma(j,\ell)
=\sum_{t,s}\Gamma_{ts}\bigl\|(A_{it},A_{jt})-(B_{ks},B_{\ell s})\bigr\|_2^2,
\)
which is the transport cost between $\widehat\mu_{ij}$ and $\widehat\nu_{k\ell}$
under the particular coupling induced by $\Gamma$, whereas the order-2 DPD evaluates the
optimal transport cost $V_{ik,j\ell}=\Wass_2^2(\widehat\mu_{ij},\widehat\nu_{k\ell})$.
Put differently, GW relies on the current iterate $\Gamma$ twice---both as averaging weights and as the profile coupling---while the order-2 DPD uses it only as weights.
Consequently, the GW linearization is potentially more sensitive to an inaccurate iterate than its order-2 DPD counterpart.

Using this argument, we concretely characterize the linearizations of the two objectives for the first FW step from the independent coupling $\Gamma^{\rm U}$, which reveals a new connection to the eccentricities \citep{memoli2011gromov}, which are the means of the (order-1) distance profiles $\widehat\mu_i$ and $\widehat\nu_k$:
\[
s_{\mathcal X}(i):=\sum_{j=1}^na_jA_{ij},
\qquad s_{\mathcal Y}(k):=\sum_{\ell=1}^mb_\ell B_{k\ell}.
\]
To formally state the result, let $\Gamma^{\rm U}:=ab^\top$ denote the independent coupling, and, for a probability measure $\eta$ on $\R^d$ with finite second moment and mean
$m_\eta$, let $\eta^\circ:=(\mathrm{id}-m_\eta)_\#\eta$ denote its centered
version and $\operatorname{Var}(\eta):=\int\|u-m_\eta\|_2^2\,\mathrm d\eta(u)$. 

\begin{theorem}[Linearizations of the GW and order-2 DPD objectives from initialization]
\label{lem:linearization}
The following statements hold.
\begin{itemize}
\item[(i)] \emph{First FW step from $\Gamma^{\rm U}$.} The linear
minimization problems solved by FW at $\Gamma^{\rm U}$ for the two
objectives are
\begin{equation}
    \begin{aligned}
    \argmin_{S\in\Pi(a,b)}\langle\nabla F_2(\Gamma^{\rm U}),S\rangle
    &=
    \argmin_{S\in\Pi(a,b)}\sum_{i,k}S_{ik}\sum_{j,\ell}a_jb_\ell\,\Wass_2^2\bigl(\widehat\mu_{ij},\widehat\nu_{k\ell}\bigr),
    \\
    \argmin_{S\in\Pi(a,b)}\langle\nabla F_{\rm GW}(\Gamma^{\rm U}),S\rangle
    &=
    \argmin_{S\in\Pi(a,b)}\sum_{i,k}S_{ik}\sum_{j,\ell}a_jb_\ell
    \int\!\!\int\|u-v\|_2^2
    \,\mathrm d\widehat\mu_{ij}(u)\,\mathrm d\widehat\nu_{k\ell}(v).
    \end{aligned}
    \label{eq:first-step}
\end{equation}
\item[(ii)] \emph{Gradient of GW and eccentricities.} For all
$i\in[n]$ and $k\in[m]$,
\begin{equation}
    \tfrac12\bigl(\nabla F_{\rm GW}(\Gamma^{\rm U})\bigr)_{ik}
    =
    \bigl(s_{\mathcal X}(i)-s_{\mathcal Y}(k)\bigr)^2
    +\operatorname{Var}(\widehat\mu_i)+\operatorname{Var}(\widehat\nu_k).
    \label{eq:first-step-gw-exact}
\end{equation}
\item[(iii)]  \emph{Centered-profile term of the order-2 DPD.} For all
$i\in[n]$ and $k\in[m]$,
\begin{equation}
    \bigl(\nabla F_2(\Gamma^{\rm U})\bigr)_{ik}
    =
    \bigl(s_{\mathcal X}(i)-s_{\mathcal Y}(k)\bigr)^2
    +T_{ik}+\kappa_0,
    \qquad
    T_{ik}
    :=
    \sum_{j,\ell}a_jb_\ell\,
    \Wass_2^2\Bigl(\widehat\mu_{ij}^\circ,
    \widehat\nu_{k\ell}^\circ\Bigr),
    \label{eq:first-step-f2-exact}
\end{equation}
where
$\kappa_0:=\sum_{j,\ell}a_jb_\ell(s_{\mathcal X}(j)-s_{\mathcal Y}(\ell))^2$
does not depend on $(i,k)$. Moreover,
\begin{equation}
    \Wass_2^2\bigl(\widehat\mu_i^\circ,\widehat\nu_k^\circ\bigr)+\kappa_1
    \;\le\;
    T_{ik}
    \;\le\;
    \operatorname{Var}(\widehat\mu_i)+\operatorname{Var}(\widehat\nu_k)+\kappa_2,
    \label{eq:shape-term-sandwich}
\end{equation}
where
$\kappa_1:=\sum_{j,\ell}a_jb_\ell\Wass_2^2(\widehat\mu_j^\circ,\widehat\nu_\ell^\circ)$
and
$\kappa_2:=\sum_ja_j\operatorname{Var}(\widehat\mu_j)
+\sum_\ell b_\ell\operatorname{Var}(\widehat\nu_\ell)$.
\end{itemize}
\end{theorem}

\begin{proof}

(i) The first identity in \eqref{eq:first-step} is
\eqref{eq:f2-gradient} with $\Gamma=\Gamma^{\rm U}=ab^\top$. For the second
one, note that, for all $i,j\in[n]$ and $k,\ell\in[m]$,
\[
f_{\Gamma^{\rm U}}(i,k)+f_{\Gamma^{\rm U}}(j,\ell)
=
\sum_{t,s}a_tb_s\Bigl[(A_{it}-B_{ks})^2+(A_{jt}-B_{\ell s})^2\Bigr]
=
\int\!\!\int\|u-v\|_2^2
\,\mathrm d\widehat\mu_{ij}(u)\,\mathrm d\widehat\nu_{k\ell}(v).\]
Multiplying by $a_jb_\ell$, summing over $(j,\ell)$, and using $\langle f_{\Gamma^{\rm U}},\Gamma^{\rm U}\rangle=F_{\rm GW}(\Gamma^{\rm U})$ and $\nabla F_{\rm GW}(\Gamma)=2f_\Gamma$, we obtain
\[
\tfrac12\bigl(\nabla F_{\rm GW}(\Gamma^{\rm U})\bigr)_{ik}+F_{\rm GW}(\Gamma^{\rm U})
=
\sum_{j,\ell}a_jb_\ell
\int\!\!\int\|u-v\|_2^2
\,\mathrm d\widehat\mu_{ij}(u)\,\mathrm d\widehat\nu_{k\ell}(v).\] This proves the second identity
in \eqref{eq:first-step}. 

(ii) Expanding $(A_{it}-B_{ks})^2$ and using $\Gamma^{\rm U}_{ts}=a_tb_s$ gives
\[
f_{\Gamma^{\rm U}}(i,k)
=\sum_ta_tA_{it}^2+\sum_sb_sB_{ks}^2-2s_{\mathcal X}(i)s_{\mathcal Y}(k)
=\bigl(s_{\mathcal X}(i)-s_{\mathcal Y}(k)\bigr)^2
+\operatorname{Var}(\widehat\mu_i)+\operatorname{Var}(\widehat\nu_k),
\]
where the second equality uses
$\sum_ta_tA_{it}^2=s_{\mathcal X}(i)^2+\operatorname{Var}(\widehat\mu_i)$ and
$\sum_sb_sB_{ks}^2=s_{\mathcal Y}(k)^2+\operatorname{Var}(\widehat\nu_k)$.
Together with $\nabla F_{\rm GW}(\Gamma^{\rm U})=2f_{\Gamma^{\rm U}}$, this is
\eqref{eq:first-step-gw-exact}. 

(iii) For $\eta,\zeta\in\mathcal P_2(\R^d)$ and $\lambda\in\Pi(\eta,\zeta)$,
expanding $\|u-v\|_2^2$ around the means gives
$\int\|u-v\|_2^2\,\mathrm d\lambda
=\|m_\eta-m_\zeta\|_2^2+\int\|(u-m_\eta)-(v-m_\zeta)\|_2^2\,\mathrm d\lambda$. As translation maps $\Pi(\eta,\zeta)$
bijectively onto $\Pi(\eta^\circ,\zeta^\circ)$,
\(
\Wass_2^2(\eta,\zeta)=\|m_\eta-m_\zeta\|_2^2+\Wass_2^2(\eta^\circ,\zeta^\circ).
\)
The mean of $\widehat\mu_{ij}$ is
$\sum_ta_t(A_{it},A_{jt})=(s_{\mathcal X}(i),s_{\mathcal X}(j))$;
similarly, $\widehat\nu_{k\ell}$ has mean $(s_{\mathcal Y}(k),s_{\mathcal Y}(\ell))$.
Applying the identity above to $\eta=\widehat\mu_{ij}$ and
$\zeta=\widehat\nu_{k\ell}$ gives
\[
V_{ik,j\ell}
=\bigl(s_{\mathcal X}(i)-s_{\mathcal Y}(k)\bigr)^2
+\bigl(s_{\mathcal X}(j)-s_{\mathcal Y}(\ell)\bigr)^2
+\Wass_2^2\bigl(\widehat\mu_{ij}^\circ,\widehat\nu_{k\ell}^\circ\bigr).
\]
By \eqref{eq:f2-gradient} with $\Gamma=\Gamma^{\rm U}=ab^\top$,
$\bigl(\nabla F_2(\Gamma^{\rm U})\bigr)_{ik}=\sum_{j,\ell}a_jb_\ell V_{ik,j\ell}$.
Multiplying the display by $a_jb_\ell$ and summing over $(j,\ell)$, the first
term becomes $(s_{\mathcal X}(i)-s_{\mathcal Y}(k))^2$ since
$\sum_{j,\ell}a_jb_\ell=1$, the second becomes $\kappa_0$, and the third
becomes $T_{ik}$. This proves \eqref{eq:first-step-f2-exact}.

For \eqref{eq:shape-term-sandwich}, note that $\widehat\mu_{ij}^\circ$ has
coordinate marginals $\widehat\mu_i^\circ,\widehat\mu_j^\circ$, and
$\widehat\nu_{k\ell}^\circ$ has coordinate marginals $\widehat\nu_k^\circ,\widehat\nu_\ell^\circ$.
\emph{Lower bound:} for any coupling of $\widehat\mu_{ij}^\circ$ and
$\widehat\nu_{k\ell}^\circ$, the cost splits into the two coordinate costs,
and each coordinate pair is a coupling of the corresponding marginals; hence
$\Wass_2^2(\widehat\mu_{ij}^\circ,\widehat\nu_{k\ell}^\circ)
\ge\Wass_2^2(\widehat\mu_i^\circ,\widehat\nu_k^\circ)
+\Wass_2^2(\widehat\mu_j^\circ,\widehat\nu_\ell^\circ)$.
\emph{Upper bound:} since both measures are centered, their independent
coupling has cost
$\operatorname{Var}(\widehat\mu_{ij})+\operatorname{Var}(\widehat\nu_{k\ell})
=\operatorname{Var}(\widehat\mu_i)+\operatorname{Var}(\widehat\mu_j)
+\operatorname{Var}(\widehat\nu_k)+\operatorname{Var}(\widehat\nu_\ell)$.
Averaging both bounds over $(j,\ell)$ with weights $a_jb_\ell$ proves
\eqref{eq:shape-term-sandwich}.
\end{proof}

Let us now discuss the implications of \Cref{lem:linearization}. First, by \eqref{eq:first-step}, the first FW step from $\Gamma^{\rm U}$ amounts to solving an optimal transport problem for both objectives, but with different cost matrices. Adding to a cost matrix a term that
depends only on $i$ or only on $k$ changes its inner product with every
$S\in\Pi(a,b)$ by the same amount, and hence does not change the minimizers;
we ignore such terms below. By \eqref{eq:first-step-gw-exact}, the GW cost then
reduces to the eccentricity term $(s_{\mathcal X}(i)-s_{\mathcal Y}(k))^2$, so
the first GW step solves the eccentricity transport problem:
\begin{equation}
    \argmin_{S\in\Pi(a,b)}\langle\nabla F_{\rm GW}(\Gamma^{\rm U}),S\rangle
    =
    \argmin_{S\in\Pi(a,b)}
    \sum_{i,k}\bigl(s_{\mathcal X}(i)-s_{\mathcal Y}(k)\bigr)^2S_{ik},
    \label{eq:eccentricity-ot}
\end{equation}
which is essentially the first lower bound
of \citet{memoli2011gromov}. Compared to the (order-1) distance profile distance, this first lower bound is much less informative because it relies on the mean comparison of the distance profiles. From this, we deduce that the first FW step of GW is already directed towards collapsed information. On the other hand, by
\eqref{eq:first-step-f2-exact}, the first FW step of the order-2 DPD is an optimal transport problem with the cost $(s_{\mathcal X}(i)-s_{\mathcal Y}(k))^2+T_{ik}$, where $T_{ik}$ couples the
centered pairwise distance profiles optimally. The term $T_{ik}$ prevents the first FW step from collapsing to the eccentricity matching problem like GW. Moreover,
by the lower bound in \eqref{eq:shape-term-sandwich} and
$\Wass_2^2(\widehat\mu_i,\widehat\nu_k)
=(s_{\mathcal X}(i)-s_{\mathcal Y}(k))^2
+\Wass_2^2(\widehat\mu_i^\circ,\widehat\nu_k^\circ)$, this cost is bounded
below by $\Wass_2^2(\widehat\mu_i,\widehat\nu_k)$, which is the cost of DP matching with
$\Wass_2^2$ in place of $\Wass_1$.

We next compare the first-order stationary points and the local minimizers of
the two objectives. For a differentiable function $F$ on $\R^{n\times m}$ and
$\Gamma\in\Pi(a,b)$, define the FW gap
\[
g_F(\Gamma)
:=
\max_{S\in\Pi(a,b)}\langle\nabla F(\Gamma),\Gamma-S\rangle\ge0,
\]
cf. \cite[Section 3]{journee2010generalized}. Note that $\Gamma$ is first-order stationary for $F$ over $\Pi(a,b)$ if and only
if $g_F(\Gamma)=0$. Let $\operatorname{ext}\Pi(a,b)$ denote the set of
vertices of the polytope $\Pi(a,b)$. For a vertex
$P\in\operatorname{ext}\Pi(a,b)$, define the \emph{FW margin}
\[
m_F(P):=
\min_{S\in\operatorname{ext}\Pi(a,b)\setminus\{P\}}
\langle\nabla F(P),S-P\rangle .
\]
That is, $m_F(P)$ is the smallest increase in the linearized objective
$\langle\nabla F(P),\cdot\rangle$ when $P$ is replaced by another vertex. Since a linear function attains its maximum over $\Pi(a,b)$ at a vertex,
$g_F(P)=\max\{0,-m_F(P)\}$. Thus, $m_F(P)\ge0$ if and only if $P$ is
first-order stationary for $F$, and $m_F(P)>0$ if and only if $P$ is the unique
solution of the linear minimization problem
$\min_{S\in\Pi(a,b)}\langle\nabla F(P),S\rangle$. We write
$g_{\rm GW}:=g_{F_{\rm GW}}$ and $m_{\rm GW}:=m_{F_{\rm GW}}$. Finally, we define
\begin{equation}
v(\Gamma)
:=
\max_{S\in\Pi(a,b)}
\Bigl\langle \tfrac12\nabla F_{\rm GW}(\Gamma)-\nabla F_2(\Gamma),\,\Gamma-S\Bigr\rangle
\ge0.
\label{eq:gain-violation}
\end{equation}

The following theorem relates the stationary points and strict local minimizers of $F_2$ to those of $F_{\rm GW}$.

\begin{theorem}[Stationarity and local optimality]
\label{thm:certificate}
Let $\Gamma\in\Pi(a,b)$ and $P\in\operatorname{ext}\Pi(a,b)$.
\begin{itemize}
\item[(i)] We have
\begin{equation}
    \tfrac12\,g_{\rm GW}(\Gamma)
    \;\le\;
    g_{F_2}(\Gamma)+v(\Gamma).
    \label{eq:gain-transfer}
\end{equation}
In particular, every first-order stationary point $\Gamma$ of $F_2$ with
$v(\Gamma)=0$ is first-order stationary for $F_{\rm GW}$.
\item[(ii)] Let $F$ be either $F_2$ or $F_{\rm GW}$. If
$m_F(P)>0$, then $P$ is a strict local minimizer of $F$ over $\Pi(a,b)$.
Moreover, let
\[
m^-_{F_2}(P)
:=
\min\Bigl\{\langle\nabla F_2(P),S-P\rangle:\
S\in\operatorname{ext}\Pi(a,b),\
\bigl\langle\tfrac12\nabla F_{\rm GW}(P)-\nabla F_2(P),P-S\bigr\rangle>0\Bigr\},
\]
with the convention $\min\emptyset=+\infty$, so that
$m^-_{F_2}(P)\ge m_{F_2}(P)$. Then
\begin{equation}
    \tfrac12\,m_{\rm GW}(P)
    \;\ge\;
    \min\bigl\{m_{F_2}(P),\,m^-_{F_2}(P)-v(P)\bigr\}
    \;\ge\;
    m_{F_2}(P)-v(P).
    \label{eq:margin-transfer}
\end{equation}
Consequently, if $m_{F_2}(P)>0$, so that $P$ is a strict local minimizer
of $F_2$, and $m^-_{F_2}(P)>v(P)$, then $P$ is also a strict local
minimizer of $F_{\rm GW}$. In particular, this holds whenever
$m_{F_2}(P)>v(P)$.
\end{itemize}
\end{theorem}

\begin{proof}
(i) Let $S\in\Pi(a,b)$. Then
\[
\tfrac12\langle\nabla F_{\rm GW}(\Gamma),\Gamma-S\rangle
=
\langle\nabla F_2(\Gamma),\Gamma-S\rangle
+\bigl\langle\tfrac12\nabla F_{\rm GW}(\Gamma)-\nabla F_2(\Gamma),\Gamma-S\bigr\rangle
\le
g_{F_2}(\Gamma)+v(\Gamma),
\]
and maximizing over $S\in\Pi(a,b)$ proves \eqref{eq:gain-transfer}. If
$\Gamma$ is first-order stationary for $F_2$ and $v(\Gamma)=0$, then
$g_{F_2}(\Gamma)=0$, so \eqref{eq:gain-transfer} gives
$g_{\rm GW}(\Gamma)\le0$. Since $g_{\rm GW}(\Gamma)\ge0$, we conclude that
$g_{\rm GW}(\Gamma)=0$, i.e., $\Gamma$ is first-order stationary for
$F_{\rm GW}$.

(ii) Let $\|\cdot\|_{\mathrm F}$ denote the Frobenius norm, and suppose that $m_F(P)>0$.
Every $\Gamma'\in\Pi(a,b)$ is a convex combination of vertices, i.e., $\Gamma'=\sum_{S\in\operatorname{ext}\Pi(a,b)}\theta_SS$. With
$t:=\sum_{S\neq P}\theta_S$ and
$\rho:=\max_{S\in\operatorname{ext}\Pi(a,b)}\|S-P\|_{\mathrm F}$, we have
$\Gamma'-P=\sum_{S\neq P}\theta_S(S-P)$, and hence
\[
\langle\nabla F(P),\Gamma'-P\rangle\ge m_F(P)\,t,
\qquad
\|\Gamma'-P\|_{\mathrm F}\le\rho\,t .
\]
Since $F$ is a quadratic form, we have
$F(\Gamma')=F(P)+\langle\nabla F(P),\Gamma'-P\rangle+F(\Gamma'-P)$ and
$|F(\Delta)|\le L\|\Delta\|_{\mathrm F}^2$ for all $\Delta\in\R^{n\times m}$ and some
constant $L>0$. Therefore,
\[
F(\Gamma')-F(P)
\ge
\frac{m_F(P)}{\rho}\,\|\Gamma'-P\|_{\mathrm F}-L\|\Gamma'-P\|_{\mathrm F}^2
>0
\qquad\text{whenever }0<\|\Gamma'-P\|_{\mathrm F}<\frac{m_F(P)}{\rho L},
\]
so that $P$ is a strict local minimizer of $F$ over $\Pi(a,b)$. To prove \eqref{eq:margin-transfer}, let
$S\in\operatorname{ext}\Pi(a,b)\setminus\{P\}$ and
$r(S):=\langle\tfrac12\nabla F_{\rm GW}(P)-\nabla F_2(P),P-S\rangle$. Then
\[
\tfrac12\langle\nabla F_{\rm GW}(P),S-P\rangle
=
\langle\nabla F_2(P),S-P\rangle-r(S).
\]
If $r(S)\le0$, the right-hand side is at least $m_{F_2}(P)$. Otherwise,
$\langle\nabla F_2(P),S-P\rangle\ge m^-_{F_2}(P)$ by definition and
$r(S)\le v(P)$ by \eqref{eq:gain-violation}, so that the right-hand side is
at least $m^-_{F_2}(P)-v(P)$. Minimizing over $S$ gives the first
inequality in \eqref{eq:margin-transfer}, and the second one follows from
$m^-_{F_2}(P)\ge m_{F_2}(P)$. If $m_{F_2}(P)>0$ and $m^-_{F_2}(P)>v(P)$,
then $m_{\rm GW}(P)>0$, and the first part of (ii) applied to $F_{\rm GW}$
shows that $P$ is a strict local minimizer of $F_{\rm GW}$.
\end{proof}

Let us elaborate on the conditions in \Cref{thm:certificate}(ii). Recall that
$m_F(P)$ is the smallest increase $\langle\nabla F(P),S-P\rangle$ of the
linearized objective when the vertex $P$ is replaced by another vertex $S$.
Given that all such increases are positive for $F_2$,
\Cref{thm:certificate}(ii) asks when the same holds for $F_{\rm GW}$.
As shown in \eqref{eq:gw-linearization-avg}--\eqref{eq:f2-linearization-avg},
both linearizations average over reference pairs $(j,\ell)$ with weights
$P_{j\ell}$, except that $F_{\rm GW}$ evaluates the pairwise profile transport
cost $f_P(i,k)+f_P(j,\ell)$ along $P$ itself whereas $F_2$ uses the optimal
transport cost $V_{ik,j\ell}$. Since $f_P(i,k)+f_P(j,\ell)\ge V_{ik,j\ell}$ by
\eqref{eq:f2-gradient}, we define the matrix $E(P)\in\R_+^{n\times m}$
entrywise by \(E_{ik}(P):=\sum_{j,\ell}P_{j\ell}
\bigl[f_P(i,k)+f_P(j,\ell)-V_{ik,j\ell}\bigr]\ge0 \), so that $E_{ik}(P)$ measures the average extra transport cost incurred for
$(i,k)$ by coupling the pairwise profiles via $P$ rather than optimally.
Subtracting \eqref{eq:f2-linearization-avg} from
\eqref{eq:gw-linearization-avg} gives
$\tfrac12\nabla F_{\rm GW}(P)-\nabla F_2(P)=E(P)-F_{\rm GW}(P)\,1_n1_m^\top$.
For every $S\in\Pi(a,b)$, we have $\langle 1_n1_m^\top, S-P\rangle=0$, and
consequently
\begin{equation}
\tfrac12\langle\nabla F_{\rm GW}(P),S-P\rangle
=
\langle\nabla F_2(P),S-P\rangle
-
\langle E(P),P-S\rangle .
\label{eq:slope-decomposition}
\end{equation}
In particular, the inner product
$\langle\tfrac12\nabla F_{\rm GW}(P)-\nabla F_2(P),P-S\rangle$ appearing in
\eqref{eq:gain-violation} and in the definition of $m^-_{F_2}(P)$ equals
$\langle E(P),P-S\rangle=\langle E(P),P\rangle-\langle E(P),S\rangle$.
This quantity is the decrease in the average of the fixed matrix $E(P)$ when
$P$ is replaced by $S$, and
$v(P)=\max_{S\in\Pi(a,b)}\langle E(P),P-S\rangle$ is the largest such
decrease.
Hence, the conditions in \Cref{thm:certificate}(ii) have a simple
interpretation: by \eqref{eq:slope-decomposition}, the linearized increase of
$\tfrac12 F_{\rm GW}$ from $P$ to another vertex $S$ can be strictly smaller
than that of $F_2$ only toward vertices $S$ satisfying
$\langle E(P),S\rangle<\langle E(P),P\rangle$, and $m^-_{F_2}(P)>v(P)$ requires
the margin of $F_2$ over precisely these vertices to exceed $v(P)$.

\section{Pairwise Distance Profile Matching}
\label{subsec:entropic-sparse-lifted-lp}
In \Cref{sec:landscape}, we compared the optimization landscapes of ${\rm DPD}^{(2)}_2$ and $\GW_2$. However, optimizing ${\rm DPD}^{(2)}_2$ directly requires the cost tensor $V$, whose construction involves $O(n^2m^2)$ optimal transport (OT) problems. To exploit pairwise DP information at scale, we develop a convex relaxation together with efficient iterative solvers. We first formulate a matching objective that combines pointwise
and pairwise distance profile costs under a common coupling.
We then introduce a lifted LP formulation, a distance-profile-based
sparsification procedure, and numerical algorithms for the
entropically regularized LP relaxation problem.

\subsection{Pairwise DP Matching Formulation}

We again work in the discrete setting of \Cref{eg:discrete-empical}. Recall from \Cref{sec:landscape} that, for \(i,j\in[n]\), the empirical pairwise distance profile is
$\widehat\mu_{ij}=
\sum_{t=1}^n
a_t\delta_{(d_\cX(x_i,x_t),d_\cX(x_j,x_t))}$ and
$\widehat\nu_{k\ell}=
\sum_{s=1}^m
b_s\delta_{(d_\cY(y_k,y_s),d_\cY(y_\ell,y_s))}$ for \(k,\ell\in[m]\).
Using the empirical distance profiles $\widehat\mu_i$ and
$\widehat\nu_k$ in \Cref{eg:dp}, define the pointwise and pairwise costs by
\[
W_{ik}=\Wass_1(\widehat\mu_i,\widehat\nu_k),
\qquad
V_{ik,j\ell}=\Wass_2^2(\widehat\mu_{ij},\widehat\nu_{k\ell}).
\]

To incorporate pointwise distance profile information, we combine the DP matching cost, weighted by \(\alpha\ge0\), with the pairwise DP cost, leading to the following PairDP matching problem:
\begin{equation}
\min_{\Gamma\in\Pi(a,b)}
\left\{\alpha\sum_{i,k}
W_{ik}\Gamma_{ik}+\frac{1}{2}
\sum_{i,j,k, \ell}
V_{ik,j\ell}\Gamma_{ik}\Gamma_{j\ell}
\right\}.
\label{eq:discrete-pair-coupling}
\end{equation}
Unlike the cost term $\left|d_\cX(x_i,x_j)-d_\cY(y_k,y_\ell)\right|^p$ in GW, which compares only the
two scalar distances $d_{\mathcal X}(x_i,x_j)$ and
$d_{\mathcal Y}(y_k,y_\ell)$, the cost term $V_{ik,j\ell}$ in PairDP matching compares the two-dimensional
distance distributions associated with the pairs $(x_i,x_j)$ and
$(y_k,y_\ell)$. It therefore retains additional joint structural information associated with each pair
\citep{widdowson2022resolving,widdowson2023recognizing,widdowson2026pointwise}.

\subsection{LP Relaxation and Sparsification}
Although \eqref{eq:discrete-pair-coupling} involves only $nm$ variables, its objective is nonconvex and, as noted at the beginning of this section, relies on the full cost tensor $V$. Since $V$ has $n^2m^2$ entries (already $6.25\times10^6$ when $n=m=50$), even storing it can be prohibitive.

We first consider a lifted LP relaxation of the PairDP matching problem \eqref{eq:discrete-pair-coupling}
\citep{adams1994improved,kushinsky2019sinkhorn}. We introduce variables $Q_{ik,j\ell}$ to replace the products
$\Gamma_{ik}\Gamma_{j\ell}$ and impose marginal consistency
between $Q$ and $\Gamma$. This yields the following LP:
\begin{equation}
\begin{aligned}
    \min_{\Gamma,Q}\quad
    &
    \alpha
    \sum_{i,k}
    W_{ik}\Gamma_{ik}
    +
    \frac{1}{2}\sum_{i,j,k,\ell}
    V_{ik,j\ell}Q_{ik,j\ell}
    \\
    \mathrm{s.t.}\quad
    &
    \Gamma\in\Pi(a,b),
    \quad
    Q_{ik,j\ell}\ge0,
    \\
    &
    \sum_{j,\ell}
    Q_{ik,j\ell}
    =
    \Gamma_{ik},\;
    i\in[n],\ k\in[m],\quad 
    \sum_{i,k}
    Q_{ik,j\ell}
    =
    \Gamma_{j\ell},\;
    j\in[n],\ \ell\in[m].\label{eq:LPrelax}
\end{aligned}
\end{equation}
The relaxation has \(O(n^2m^2)\) variables. To reduce the number of variables in the above LP relaxation, we leverage the solution to entropic DP matching to prune most of the variables
$Q_{ik,j\ell}$. We define
the node set as
$\cV=[n]\times[m]$.
The node variables
\(q=\{q_{ik}\}_{i\in[n],k\in[m]}\) satisfy the coupling constraints $q \in \Pi(a,b)$.
Given the entropic OT
initialization \(\Gamma^{(0)}\), i.e.,
\begin{equation}
\Gamma^{(0)}
\in
\argmin_{\Gamma\in\Pi(a,b)}
\{
\langle W,\Gamma\rangle
+
\eps_0
\sum_{i,k}\Gamma_{ik}(\log\Gamma_{ik}-1)
\},
\label{eq:discrete-first-entropic}
\end{equation}
we then sparsify the variables $Q$ based on
\(\Gamma^{(0)}\). Define $Q^{(0)}_{ik,j\ell}=
\Gamma^{(0)}_{ik}\Gamma^{(0)}_{j\ell}$.
For a threshold \(\tau_Q>0\), define the undirected edge set
\begin{equation}
\cE
:=
\left\{
\{(i,k),(j,\ell)\}:
(i,k),(j,\ell)\in[n]\times[m],
\;
(i,k)\neq (j,\ell),
\;
Q^{(0)}_{ik,j\ell}\ge \tau_Q
\right\}.
\label{eq:q-threshold-sparsification-undirected}
\end{equation}
For each edge
\(e=\{(i,k),(j,\ell)\}\in\cE\), introduce an edge variable
\(Q_e\ge0\). When the endpoints of \(e\) are written explicitly, we use
$Q_e=Q_{ik,j\ell}=Q_{j\ell,ik}$. Since there can be isolated nodes in the graph $\mathcal{G} = (\mathcal{V},\mathcal{E})$, we denote by $\mathcal{V}_{\mathcal{E}} \subseteq \mathcal{V}$ the set of nodes that are incident to at least one edge.
For each node \((i,k)\in\mathcal{V}_{\mathcal{E}}\), define its neighborhood
\(
\mathcal N(i,k)
=
\left\{
(j,\ell)\in[n]\times[m]:
\{(i,k),(j,\ell)\}\in\cE
\right\}.
\)
The corresponding sparse LP relaxation is
\begin{equation}
\begin{aligned}
    \min_{q,Q}\quad
    &
    \alpha
    \sum_{i=1}^n\sum_{k=1}^m
    W_{ik}q_{ik}
    +
    \sum_{\{(i,k),(j,\ell)\}\in\cE}
    V_{ik,j\ell}Q_{ik,j\ell}
    \\
    \mathrm{s.t.}\quad
    &
    \sum_{k=1}^m q_{ik}=a_i,\, i\in[n],
    \quad
    \sum_{i=1}^n q_{ik}=b_k,\, k\in[m],\quad
    q_{ik}\ge0,\, i\in[n],\ k\in[m],\\
    &
    Q_{ik,j\ell}\ge0,\,
    \{(i,k),(j,\ell)\}\in\cE, \quad
    \sum_{(j,\ell)\in\mathcal N(i,k)}
    Q_{ik,j\ell}
    =
    q_{ik},
    \, (i,k)\in \mathcal{V}_{\mathcal{E}}.
\end{aligned}
\label{eq:method-ii-undirected-local-lp}
\end{equation}
\begin{remark}
The sparse LP relaxation \eqref{eq:method-ii-undirected-local-lp} has $nm+|\mathcal E|$ variables. Suppose $n=m$ and each row of $\Gamma^{(0)}$ contains only $O(1)$ entries $(i,k)\in\mathcal V_{\mathcal E}$. Then $|\mathcal V_{\mathcal E}|=O(n)$ and $|\mathcal E|=O(n^2)$, so the sparse LP has $O(n^2)$ variables, compared with $O(n^4)$ for the LP \eqref{eq:LPrelax}. This is of the same order as the OT problem defining ${\rm DPD}_2(\widehat\mu,\widehat\nu)$, which has $n^2$ variables. Moreover, only the entries $V_e$ with $e\in\mathcal E$ need to be computed.
\end{remark}

\subsection{Entropy Regularization and Iterative Algorithms}
We next consider an entropically regularized version of the sparse LP.
For each node \((i,k)\in\mathcal{V}_{\mathcal{E}}\), recall that its edge
neighborhood is
$\mathcal N(i,k)=\left\{
(j,\ell)\in[n]\times[m]:
\{(i,k),(j,\ell)\}\in\cE
\right\}$.
We write the edge-node marginal constraint as
\[
\mathcal B(Q)=\tilde{q} \in \mathbb{R}^{|\mathcal{V}_{\mathcal{E}}|},
\qquad
(\mathcal B(Q))_{ik}
=
\sum_{(j,\ell)\in \mathcal N(i,k)}
Q_{ik,j\ell},
\qquad (i,k)\in \mathcal{V}_{\mathcal{E}}.
\]
As before, the edge-node consistency constraints are imposed only on non-isolated nodes $(i,k)\in\mathcal{V}_{\mathcal{E}}$. Consider the entropically regularized problem
\begin{equation*}
\begin{aligned}
    \min_{q,Q}\quad
    &
    \alpha
    \sum_{i=1}^n\sum_{k=1}^m
    W_{ik}q_{ik}
    +
    \sum_{e\in\cE} V_e Q_e
    +
    \varepsilon_q
    \sum_{i=1}^n\sum_{k=1}^m
    q_{ik}(\log q_{ik}-1)
    +
    \varepsilon_Q
    \sum_{e\in\cE} Q_e(\log Q_e-1)
    \\
    \mathrm{s.t.}\quad
    &
    q\in\Pi(a,b),
    \qquad
    Q\ge 0,
    \qquad
    \mathcal B(Q)=\tilde{q},
\end{aligned}
\end{equation*}
where \(\varepsilon_q,\varepsilon_Q>0\). This problem differs from the
standard entropic OT problem because of the additional edge-node marginal
constraint \(\mathcal B(Q)=\tilde{q}\).

Let \(r\in\mathbb R^n\), \(s\in\mathbb R^m\), and
\(\tilde{\theta}\in\mathbb R^{|\mathcal{V}_{\mathcal{E}}|}\) be the Lagrange multipliers associated
with the two marginal constraints and the edge-node marginal constraint
\(\mathcal B(Q)=\tilde{q} \in \mathbb{R}^{|\mathcal{V}_{\mathcal{E}}|} \), respectively. We use the Lagrangian
\begin{align*}
\mathcal L(q,Q;r,s,\tilde \theta)
=&\;
\alpha\sum_{i=1}^n\sum_{k=1}^m W_{ik}q_{ik}
+
\sum_{e\in\cE}V_eQ_e
+
\varepsilon_q\sum_{i=1}^n\sum_{k=1}^m q_{ik}(\log q_{ik}-1)
+
\varepsilon_Q\sum_{e\in\cE}Q_e(\log Q_e-1)
\nonumber\\
&+
\sum_{i=1}^n r_i
\left(\sum_{k=1}^m q_{ik}-a_i\right)
+
\sum_{k=1}^m s_k
\left(\sum_{i=1}^n q_{ik}-b_k\right)
+
\langle \tilde{\theta},\mathcal B(Q)-\tilde{q}\rangle .
\end{align*}
Rearranging terms gives
\begin{align*}
\mathcal L(q,Q;r,s,\tilde{\theta})
=&
-\langle a,r\rangle-\langle b,s\rangle+
\sum_{i=1}^n\sum_{k=1}^m
\left[
\varepsilon_q q_{ik}(\log q_{ik}-1)
+
\left(\alpha W_{ik}+r_i+s_k-\theta_{ik}\right)q_{ik}
\right]
\nonumber\\
&+
\sum_{e\in\cE}
\left[
\varepsilon_Q Q_e(\log Q_e-1)
+
\left(V_e+(\mathcal B^\ast \tilde{\theta})_e\right)Q_e
\right],
\end{align*}
where we define $\theta \in \mathbb{R}^{mn}$ by $\theta_{ik}=\tilde{\theta}_{ik}$ if the node $(i,k)\in \mathcal V_{\mathcal{E}}$ and $\theta_{ik}=0$ otherwise. Using $\inf_{x\ge0} \left\{\varepsilon x(\log x-1)+cx\right\}=
-\varepsilon\exp\left(-{c}/{\varepsilon}\right),
\;\varepsilon>0$,
we obtain the dual function
\begin{align*}
\Phi(r,s,\tilde{\theta})
=&
-\langle a,r\rangle-\langle b,s\rangle
-\varepsilon_q
\sum_{i=1}^n\sum_{k=1}^m
\exp\left(
\frac{\theta_{ik}-\alpha W_{ik}-r_i-s_k}{\varepsilon_q}
\right)-\varepsilon_Q
\sum_{e\in\cE}
\exp\left(
-\frac{V_e+(\mathcal B^\ast \tilde{\theta})_e}{\varepsilon_Q}
\right).
\end{align*}
Therefore, the dual problem is an unconstrained problem: \begin{align}\label{eq:dualpro}
\max_{r\in\mathbb R^n,\ s\in\mathbb R^m,\ \tilde{\theta}\in\mathbb R^{|\mathcal{V}_{\mathcal{E}}|}}
\Phi(r,s,\tilde{\theta}).    
\end{align}
For an undirected edge \(e=\{(i,k),(j,\ell)\}\in\cE\), we have $(\mathcal B^\ast \tilde{\theta})_e= \theta_{ik}+\theta_{j\ell}$. Indeed, we may write \(\mathcal{B}(Q)=B\,{\rm vec}(Q)\) and $\mathcal{B}^* \tilde{\theta} = B^\top \tilde{\theta}$, where \(B \in \mathbb{R}^{|\mathcal{V}_{\mathcal{E}}| \times |\mathcal{E}|} \). The entries in the \((i,k)\)-th row of \(B\) indicate
whether the node pair \((i,k)\) is incident to a given edge. More precisely,
for each edge \(e\in\mathcal{E}\), the corresponding column of \(B\) has
exactly two nonzero entries, which appear in the rows associated with the two
endpoints of \(e\).
The corresponding primal variables recovered from the dual variables are
\begin{align*}
q_{ik}(r,s,\theta)
&=
\exp\left(
\frac{\theta_{ik}-\alpha W_{ik}-r_i-s_k}{\varepsilon_q}
\right),
\; i\in[n],\ k\in[m],
\\
\tilde{q}_{ik}(r,s,\theta)
&=
\exp\left(
\frac{\theta_{ik}-\alpha W_{ik}-r_i-s_k}{\varepsilon_q}
\right),
\; (i,k) \in \mathcal{V}_{\mathcal{E}},\quad
Q_e(\tilde \theta)=
\exp\left(
-\frac{V_e+(\mathcal B^\ast \tilde{\theta})_e}{\varepsilon_Q}
\right),
\; e\in\cE.
\end{align*}

Since \(\Phi\) is smooth and concave, \eqref{eq:dualpro} is amenable to a two-phase solver: we first run inexpensive block-coordinate updates to generate a warm start, and then switch to an inexact damped Newton method to accelerate local convergence and achieve high accuracy.
\paragraph{Block-coordinate updates for the dual problem.} We alternate exact maximization of $\Phi$ over $r$ and $s$ with a gradient ascent step in $\tilde\theta$:
\begin{empheq}[left=\empheqlbrace]{align*}
r_i
&\leftarrow
\varepsilon_q
\log\left(\frac{\sum_{k=1}^m\exp\left(
    \frac{\theta_{ik}-\alpha W_{ik}-s_k}{\varepsilon_q}
    \right)}{a_i}
\right),
\qquad i\in[n],
\\
s_k
&\leftarrow
\varepsilon_q
\log\left(\frac{
    \sum_{i=1}^n
    \exp\left(
    \frac{\theta_{ik}-\alpha W_{ik}-r_i}{\varepsilon_q}
    \right)}{b_k}
\right),
\qquad k\in[m],
\\
\tilde{\theta}
&\leftarrow
\tilde{\theta}
+
\eta \cdot \nabla_{\tilde{\theta}} \Phi(r,s,\tilde{\theta}),
\end{empheq}
where $\nabla_{\tilde{\theta}} \Phi(r,s,\tilde{\theta}) =
\mathcal B(Q(\tilde \theta))-\tilde{q}(r,s,\theta)$. Denote $u_i = \exp (-r_i/\varepsilon_q), v_k = \exp(-s_k/\varepsilon_q)$, and $K_q(\theta)_{ik} = \exp(\frac{\theta_{ik} - \alpha W_{ik}}{\varepsilon_q})$. Then the block-coordinate updates become
\begin{align*}
{u \leftarrow  \frac{a}{K_q(\theta)v},\quad v \leftarrow  \frac{b}{K_q(\theta)^\top u}, \quad \tilde{\theta}\leftarrow
    \tilde{\theta} +\eta \cdot \nabla_{\tilde{\theta}} \Phi(r,s,\tilde{\theta}).}
\end{align*}

\paragraph{Newton's method for the dual problem.}
Let \(z=(r,s,\tilde\theta)\). Recall that
\[
q_{ik}
=
\exp\left(
\frac{\theta_{ik}-\alpha W_{ik}-r_i-s_k}{\varepsilon_q}
\right),
\, i\in[n],\ k\in[m], \quad
Q_e
=
\exp\left(
-\frac{V_e+(B^\top\tilde\theta)_e}{\varepsilon_Q}
\right),
\, e\in\mathcal E,
\]
where \(\mathcal B(Q)=B\operatorname{vec}(Q)\). For an edge
\(e=\{(i,k),(j,\ell)\}\), one has $(B^\top\tilde\theta)_e=
\theta_{ik}+\theta_{j\ell}$. The gradient of the dual objective is
\[
\nabla_r\Phi
=
q 1_m-a,
\quad
\nabla_s\Phi
=
q^\top 1_n-b, \quad
\nabla_{\tilde\theta}\Phi
=
B\operatorname{vec}(Q)-\tilde q,
\]
where \(\tilde q=(q_u)_{u\in\mathcal V_{\mathcal E}}\). Define the positive semidefinite matrix $
M(z):=-\nabla^2\Phi(z)$.
We write \(M(z)\) in the block form
\[
M(z)
=
\begin{bmatrix}
M_{rr} & M_{rs} & M_{r\theta}\\
M_{sr} & M_{ss} & M_{s\theta}\\
M_{\theta r} & M_{\theta s} & M_{\theta\theta}
\end{bmatrix},
\]
where the first two block rows correspond to \(r\) and \(s\), and the last
block row corresponds to \(\tilde\theta\). The diagonal blocks for \(r\) and \(s\), and the \(r\)-\(s\) cross block are
\[
M_{rr}
=
\frac{1}{\varepsilon_q}
\operatorname{diag}(q 1_m),
\qquad
M_{ss}=
\frac{1}{\varepsilon_q}
\operatorname{diag}(q^\top 1_n),
\]
and $M_{rs} =
\frac{1}{\varepsilon_q}q,\;
M_{sr}=M_{rs}^\top$. The cross blocks involving \(\tilde\theta\) are defined entrywise as follows.
For \(u=(i_u,k_u)\in\mathcal V_{\mathcal E}\),
\[
(M_{r\theta})_{i,u}
=
\begin{cases}
\displaystyle
-\frac{q_u}{\varepsilon_q},
& i=i_u,\\[1mm]
0,
& i\ne i_u,
\end{cases}\qquad 
(M_{s\theta})_{k,u}
=
\begin{cases}
\displaystyle
-\frac{q_u}{\varepsilon_q},
& k=k_u,\\[1mm]
0,
& k\ne k_u.
\end{cases}
\]
By symmetry, $M_{\theta r}=M_{r\theta}^\top,
M_{\theta s}=M_{s\theta}^\top$.
Finally, the \(\tilde\theta\)-\(\tilde\theta\) block is
$M_{\theta\theta}
=
\frac{1}{\varepsilon_q}
\operatorname{diag}(\tilde q)
+
\frac{1}{\varepsilon_Q}
B\operatorname{diag}(\operatorname{vec}(Q))B^\top$.
Equivalently, for \(u,v\in\mathcal V_{\mathcal E}\),
\[
(M_{\theta\theta})_{u,v}
=
\begin{cases}
\displaystyle
\frac{q_u}{\varepsilon_q}
+
\frac{1}{\varepsilon_Q}\sum_{e\in \delta(u)}Q_e,
& u=v,\\[3mm]
\displaystyle
{Q_{\{u,v\}}}/{\varepsilon_Q},
& \{u,v\}\in\mathcal E,\\[2mm]
0,
& \text{otherwise},
\end{cases}
\]
where $\delta(u)$
denotes the set of edges incident to node \(u\). We compute an approximate damped Newton direction $d=(\Delta r,\Delta s,\Delta\tilde\theta)$ by solving the regularized linear system $\left( M(z)+\lambda_{\mathrm{reg}} I\right)d = \nabla\Phi(z)$ ($\lambda_{\mathrm{reg}}>0$) inexactly via the conjugate gradient method. Finally, we choose a stepsize \(t\in(0,1]\) using backtracking line search. More
specifically, starting from \(t=1\), we decrease \(t\leftarrow \beta t\), with
\(\beta\in(0,1)\), until
\(\Phi(z+td)
\ge
\Phi(z)+
c\cdot t\,\langle \nabla\Phi(z),d\rangle\)
holds for some \(c\in(0,1)\). Then we update $z^+=z+td$.

Since $\Phi$ is smooth and concave, the regularized system $(M(z)+\lambda_{\mathrm{reg}} I)d=\nabla\Phi(z)$ yields an ascent direction, and the damped Newton iteration with backtracking line search converges to a dual maximizer.
\begin{remark}
The optimization framework developed above uses the profiles only through the
cost matrices $W$ and $V$. Hence, it can be applied to the kernel profiles
introduced in \Cref{subsec:kernel-profile-extension} by replacing $d_\cX$ and
$d_\cY$ with $S_\cX$ and $S_\cY$ in the definitions of $W$ and $V$, while the
sparsification and the dual algorithms remain unchanged. We use this variant
for graph matching in \Cref{exp:graphmatching}.
\end{remark}

\section{Numerical Experiments}
\label{sec:experiments}
In this section, we report our numerical results. We first compare the order-2 DPD and GW objectives directly (\Cref{sec:fw-comparison}) and then evaluate PairDP matching on shape correspondence, cryo-EM alignment, and graph matching problems (\Cref{sec:pairdp-performance}).

\subsection{Comparison between Nonconvex Order-2 DPD and GW}
\label{sec:fw-comparison}
We compare the empirical performance of the order-2 DPD and GW formulations using the FW method, as implemented in POT \citep{flamary2021pot}.

\subsubsection{Noisy Point Matching for Gaussian Clouds}
\label{sec:fw-concentric-gaussian}

We first consider a synthetic point matching problem with a planted
correspondence. The source cloud consists of $n=32$ points
$x_1,\ldots,x_n\in\R^3$ drawn i.i.d.\ from $\mathcal N(0,I_3)$, and the
target cloud is a noisy, rotated, and relabeled version of the source:
\[
y_{\pi_\star(i)}=R(x_i+\sigma\xi_i),
\qquad
\xi_i\overset{\mathrm{iid}}{\sim}\mathcal N(0,I_3),
\qquad
i\in[n],
\]
where $\sigma\in\{0,0.07,0.14,0.20\}$ is the noise level,
$R\in\R^{3\times3}$ is a random orthogonal matrix, and $\pi_\star$
is a random permutation of $[n]$. We run eight
independent trials. Both clouds carry uniform point
weights and are represented by their Euclidean
distance matrices.

Both FW solvers are initialized at the same coupling, which is either
the independent coupling $\Gamma^{\rm U}=1_n1_n^\top/n^2$ or the
coupling $\Gamma^{\rm D}$ induced by DP matching, i.e., by the
permutation solving the linear assignment problem with costs
$W_{ik}=\Wass_1(\widehat\mu_i,\widehat\nu_k)$ in \Cref{eg:dp}.
We measure the quality of a returned coupling by its matching
accuracy, namely the fraction of indices $i\in[n]$ with
$\widehat\pi(i)=\pi_\star(i)$, where $\widehat\pi$ is extracted
from the coupling by maximum-weight linear assignment.

\begin{table}[ht]
    \centering
    \captionsetup{font=small}
    \caption{Matching accuracy (\%; mean $\pm$ sample standard deviation
        over eight trials) on the Gaussian example. The DP column reports the
        accuracy of DP matching, which also defines the initialization
        $\Gamma^{\rm D}$. In a
        cross warm start $A\to B$, solver $A$ is run from the indicated
        initialization and its returned coupling is used to initialize
        solver $B$.}
    \label{tab:fw-concentric-gaussian}
    \small
    \setlength{\tabcolsep}{5pt}
    \begin{tabular}{@{}cclcccc@{}}
        \toprule
        $\sigma$ & DP & Init. & $\GW_2$ & $\DPD^{(2)}_2$
        & $\GW_2\!\to\!\DPD^{(2)}_2$
        & $\DPD^{(2)}_2\!\to\!\GW_2$ \\
        \midrule
        $0.00$ & $100.0\pm0.0$ & $\Gamma^{\rm U}$ & $100.0\pm0.0$ & $100.0\pm0.0$ & $100.0\pm0.0$ & $100.0\pm0.0$ \\
        &  & $\Gamma^{\rm D}$ & $100.0\pm0.0$ & $100.0\pm0.0$ & $100.0\pm0.0$ & $100.0\pm0.0$ \\
        \addlinespace
        $0.07$ & $99.2\pm2.2$ & $\Gamma^{\rm U}$ & $89.8\pm26.3$ & $100.0\pm0.0$ & $95.3\pm13.3$ & $100.0\pm0.0$ \\
        &  & $\Gamma^{\rm D}$ & $100.0\pm0.0$ & $100.0\pm0.0$ & $100.0\pm0.0$ & $100.0\pm0.0$ \\
        \addlinespace
        $0.14$ & $85.5\pm9.9$ & $\Gamma^{\rm U}$ & $56.6\pm37.7$ & $95.3\pm5.5$ & $82.0\pm28.0$ & $95.3\pm5.5$ \\
        &  & $\Gamma^{\rm D}$ & $96.1\pm4.7$ & $95.3\pm5.5$ & $95.3\pm5.5$ & $95.3\pm5.5$ \\
        \addlinespace
        $0.20$ & $57.8\pm7.1$ & $\Gamma^{\rm U}$ & $43.8\pm32.9$ & $87.9\pm6.8$ & $76.6\pm20.8$ & $87.9\pm6.8$ \\
        &  & $\Gamma^{\rm D}$ & $88.7\pm7.1$ & $87.9\pm6.8$ & $87.9\pm6.8$ & $87.9\pm6.8$ \\
        \bottomrule
    \end{tabular}
\end{table}

\Cref{tab:fw-concentric-gaussian} reports the results. In the
noiseless case, both solvers recover the planted correspondence in
every trial, regardless of the initialization. From $\Gamma^{\rm U}$,
$\DPD^{(2)}_2$ attains higher mean accuracy and a smaller sample
standard deviation at all three positive noise levels. This is consistent with \Cref{lem:linearization}: from $\Gamma^{\rm U}$, the first FW step of $\GW_2$ matches points only through their eccentricities, see \eqref{eq:eccentricity-ot}, whereas the first FW step of $\DPD^{(2)}_2$ also compares the centered pairwise distance profiles through $T_{ik}$ and thus uses more information, see \eqref{eq:first-step-f2-exact}. At
$\sigma=0.20$, the accuracies from $\Gamma^{\rm D}$
are $88.7\pm7.1\%$ for $\GW_2$ and $87.9\pm6.8\%$ for
$\DPD^{(2)}_2$, both above the DP accuracy
of $57.8\pm7.1\%$.

The last two columns of \Cref{tab:fw-concentric-gaussian} report
cross warm starts, in which the coupling returned by one solver is
passed without rounding to the other. With a $\GW_2$ warm start,
$\DPD^{(2)}_2$ takes further FW steps in 15 of the 64 runs.
When initialized at a direct $\DPD^{(2)}_2$ solution, the $\GW_2$ solver takes no further step in any of the 64 runs, so the $\DPD^{(2)}_2$ and $\DPD^{(2)}_2\!\to\!\GW_2$ columns in \Cref{tab:fw-concentric-gaussian} are identical. In fact, all 64 direct $\DPD^{(2)}_2$ solutions are vertices $P$ of
$\Pi(a,b)$ satisfying $m_{F_2}(P) > v(P) \ge 0$; thus, by
\Cref{thm:certificate}(ii), all 64 solutions are certified as strict
local minimizers of both objectives. Conversely, the 15 $\GW_2$
solutions from which $\DPD^{(2)}_2$ takes further steps are not
first-order stationary points of the $\DPD^{(2)}_2$ objective.

\subsubsection{Hierarchical Gaussian Mixtures}
We next replace the standard Gaussian source by a hierarchical
Gaussian mixture with two parent clusters and two Gaussian
components within each parent. Let $e_1,e_2,e_3$ denote the standard
basis vectors of $\R^3$, and set
\(
c_1=-1.4e_1, c_2=1.4e_1,
u_1=e_2, u_2=\frac{e_2+e_3}{\sqrt{2}}.
\)
For each parent $j\in\{1,2\}$, we independently draw nine points from
$\mathcal N(c_j-0.7u_j,0.16I_3)$ and seven from
$\mathcal N(c_j+0.8u_j,0.16I_3)$, giving $n=32$ points in total.
We use the same target construction, noise levels, initializations,
and FW solvers as in the Gaussian clouds above.

\begin{table}[ht]
    \centering
    \captionsetup{font=small}
    \caption{Matching accuracy (\%; mean $\pm$ sample standard deviation
        over eight trials) on the hierarchical Gaussian mixture.
        The DP column reports the accuracy of the DP matching.
        Initializations and cross warm starts are defined as in
        \Cref{tab:fw-concentric-gaussian}.}
    \label{tab:fw-hierarchical-gaussian}
    \small
    \setlength{\tabcolsep}{5pt}
    \begin{tabular}{@{}cclcccc@{}}
        \toprule
        $\sigma$ & DP & Init. & $\GW_2$ & $\DPD^{(2)}_2$
        & $\GW_2\!\to\!\DPD^{(2)}_2$
        & $\DPD^{(2)}_2\!\to\!\GW_2$ \\
        \midrule
        $0.00$ & $100.0\pm0.0$ & $\Gamma^{\rm U}$ & $100.0\pm0.0$ & $100.0\pm0.0$ & $100.0\pm0.0$ & $100.0\pm0.0$ \\
        &  & $\Gamma^{\rm D}$ & $100.0\pm0.0$ & $100.0\pm0.0$ & $100.0\pm0.0$ & $100.0\pm0.0$ \\
        \addlinespace
        $0.07$ & $97.7\pm4.7$ & $\Gamma^{\rm U}$ & $84.8\pm34.7$ & $98.0\pm5.5$ & $85.5\pm35.0$ & $98.0\pm5.5$ \\
        &  & $\Gamma^{\rm D}$ & $98.4\pm4.4$ & $99.2\pm2.2$ & $99.2\pm2.2$ & $99.2\pm2.2$ \\
        \addlinespace
        $0.14$ & $76.6\pm9.0$ & $\Gamma^{\rm U}$ & $61.3\pm38.7$ & $90.6\pm9.0$ & $70.3\pm43.9$ & $90.6\pm9.0$ \\
        &  & $\Gamma^{\rm D}$ & $88.7\pm8.7$ & $90.6\pm9.0$ & $90.6\pm9.0$ & $90.6\pm9.0$ \\
        \addlinespace
        $0.20$ & $53.9\pm11.3$ & $\Gamma^{\rm U}$ & $30.5\pm25.6$ & $74.6\pm8.1$ & $40.2\pm36.1$ & $74.6\pm8.1$ \\
        &  & $\Gamma^{\rm D}$ & $76.6\pm8.8$ & $75.4\pm6.6$ & $76.6\pm6.2$ & $75.4\pm6.6$ \\
        \bottomrule
    \end{tabular}
\end{table}

\Cref{tab:fw-hierarchical-gaussian} shows the same dependence on initialization as in the Gaussian case. Both solvers recover the planted correspondence in
every noiseless trial. From $\Gamma^{\rm U}$, $\DPD^{(2)}_2$ attains
higher mean accuracy and a smaller sample standard deviation at all
three positive noise levels. From $\Gamma^{\rm D}$, the two objectives attain close mean accuracies, and both improve on the DP initializer. With a $\GW_2$ warm start, $\DPD^{(2)}_2$ takes
further FW steps in 27 of the 64 runs. With a $\DPD^{(2)}_2$ warm start, $\GW_2$ takes no further step in any of the 64 runs, so the $\DPD^{(2)}_2$ and $\DPD^{(2)}_2\!\to\!\GW_2$ columns in \Cref{tab:fw-hierarchical-gaussian} coincide. Again, all 64 direct $\DPD^{(2)}_2$ solutions are vertices $P$ of
$\Pi(a,b)$ satisfying $m_{F_2}(P) > v(P) \ge 0$, so
\Cref{thm:certificate}(ii) again certifies strict local minimality for
both objectives in all 64 runs. Conversely, the 27 $\GW_2$ solutions
from which $\DPD^{(2)}_2$ takes further steps are not first-order
stationary points of the $\DPD^{(2)}_2$ objective.

\subsection{Performance of PairDP Matching}
\label{sec:pairdp-performance}
We compare three methods: (i) \textbf{DP matching} \citep{hur2025robust};
(ii) \textbf{PairDP matching}, solved via the entropically regularized sparse
LP of \Cref{subsec:entropic-sparse-lifted-lp}; and (iii) \textbf{GW matching}, computed by the FW method in POT
\citep{flamary2021pot}. For PairDP and GW, a permutation is extracted from
the output coupling by maximum-weight linear assignment.

\subsubsection{Shape Correspondence}

\begin{figure}[htp]
\centering
\subfloat[Source object]{\includegraphics[trim=9cm 11cm 9cm 14cm, clip=true, width=0.3\textwidth]{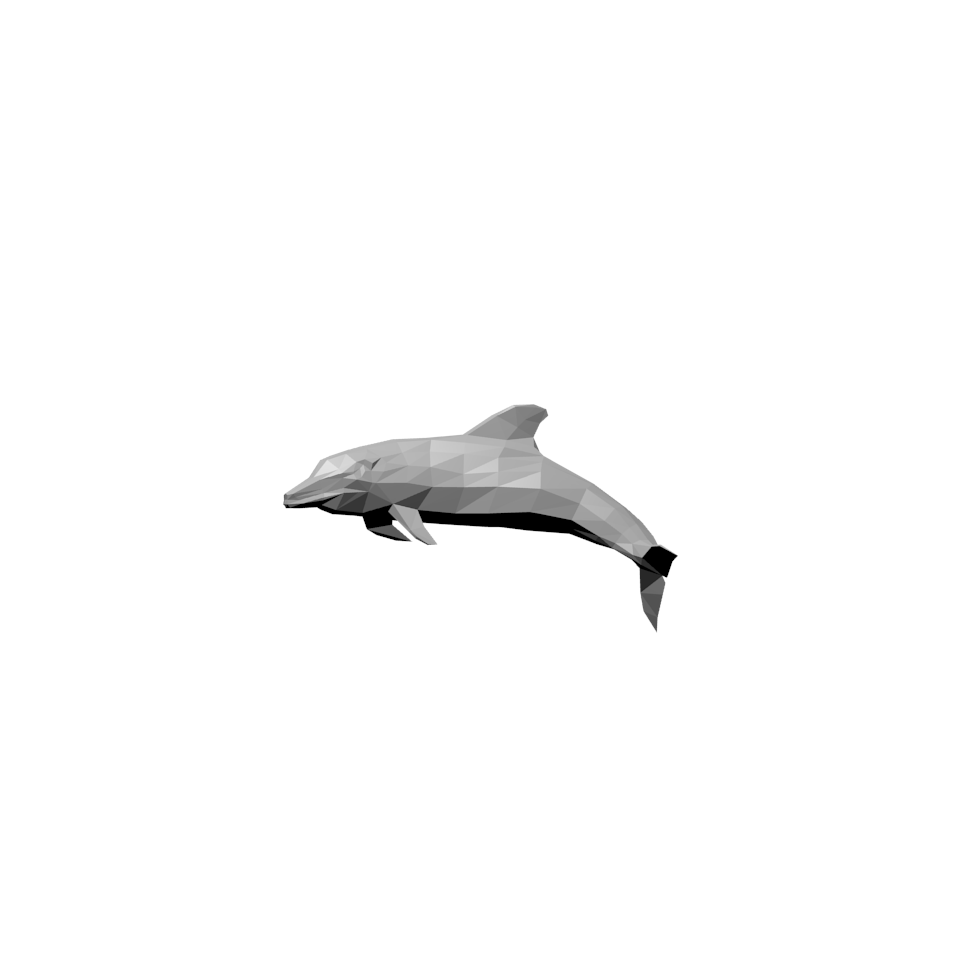}}
\subfloat[DP matching]{\includegraphics[trim=1.0cm 3.8cm .5cm 3.0cm, clip=true, width=0.3\textwidth]{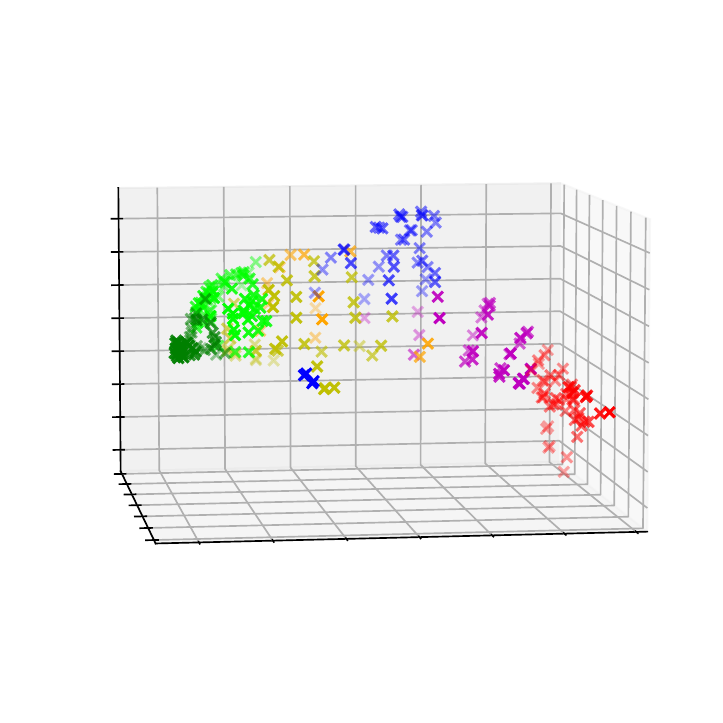}}
\subfloat[PairDP matching]{\includegraphics[trim=1.0cm 3.8cm .5cm 3.0cm, clip=true, width=0.3\textwidth]{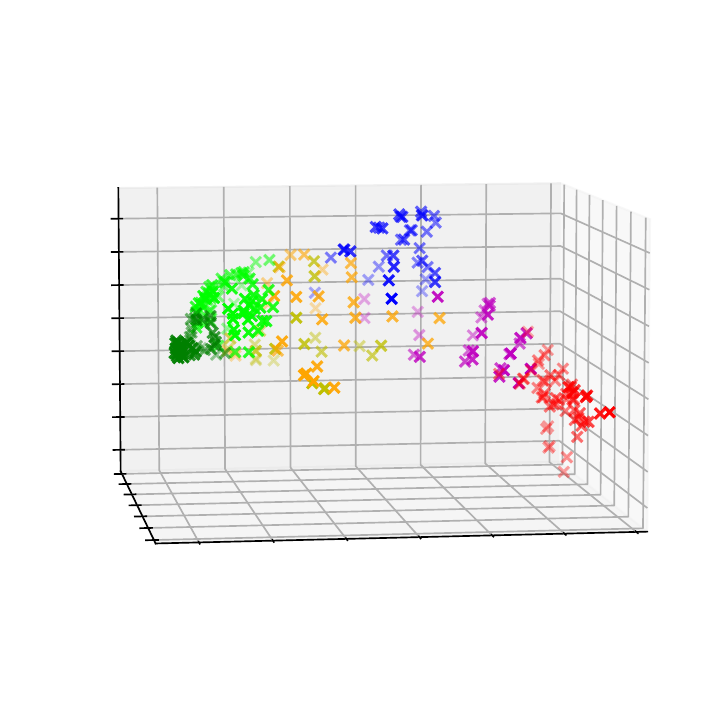}}
\\[0mm]
\subfloat[Target object]{\includegraphics[trim=9cm 12cm 8cm 14cm, clip=true, width=0.3\textwidth]{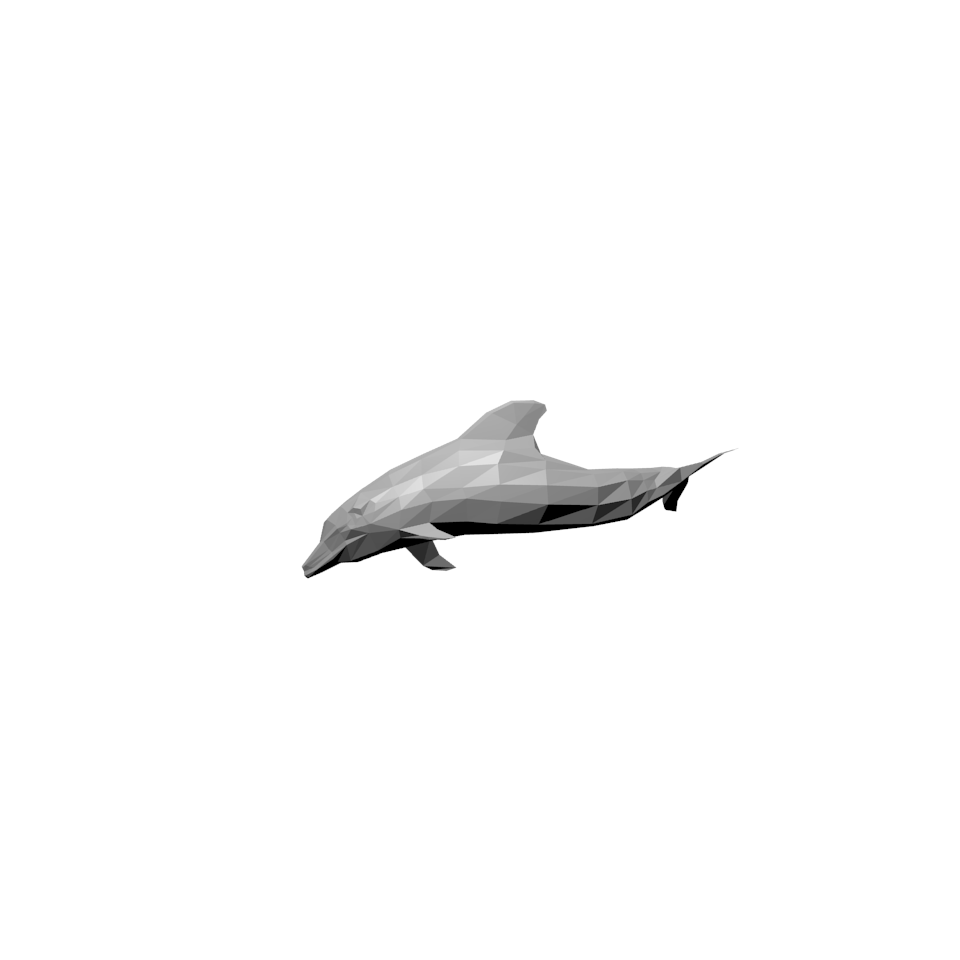}}
\subfloat[Target points (color = $s(j)$)]{\includegraphics[trim=.3cm 3.5cm 1.5cm 4.0cm, clip=true, width=0.3\textwidth]{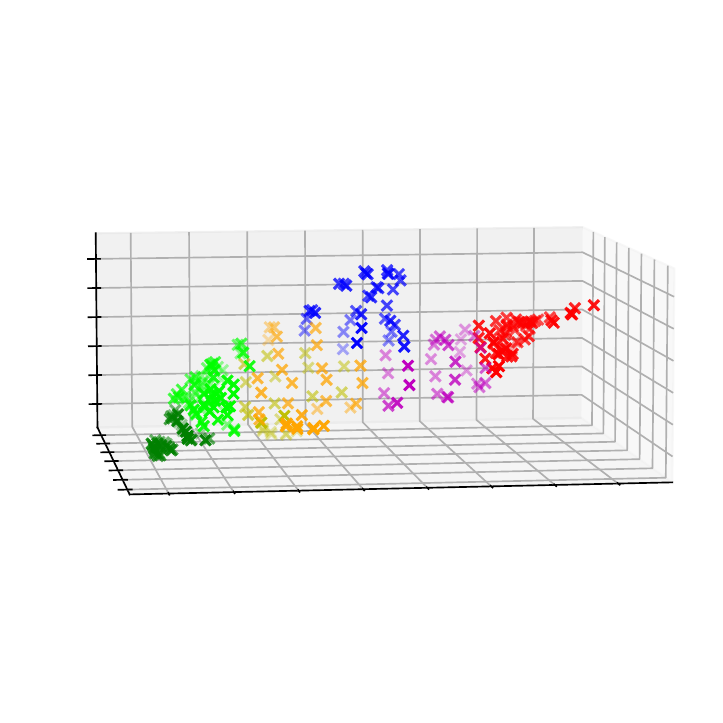}}
\subfloat[GW matching]{\includegraphics[trim=1.0cm 3.8cm .5cm 3cm, clip=true, width=0.3\textwidth]{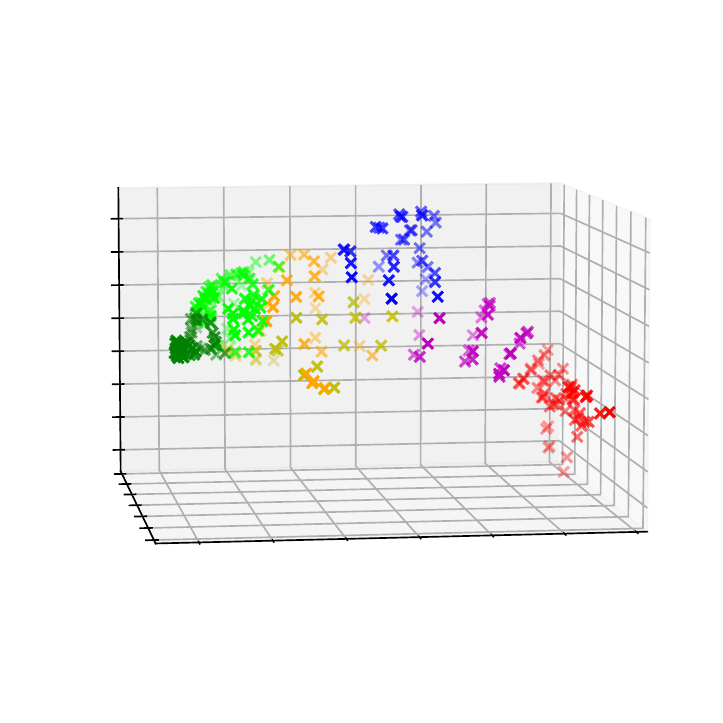}}
\caption{Dolphin correspondence with $n=285$ vertices per shape and $K=7$ clusters. Panels (a) and (d) display the input meshes. Panel (e) gives the target partition, with color $s(j)\in\{1,\ldots,7\}$ at $y_j$. Panels (b), (c), and (f) transfer these colors to the source using DP, PairDP, and GW matching, respectively.}
\label{fig:dolphin_matching}
\end{figure}

\begin{figure}[htp]
\centering
\subfloat[Source object]{\includegraphics[trim=6cm 10cm 7cm 8cm, clip=true, width=0.3\textwidth]{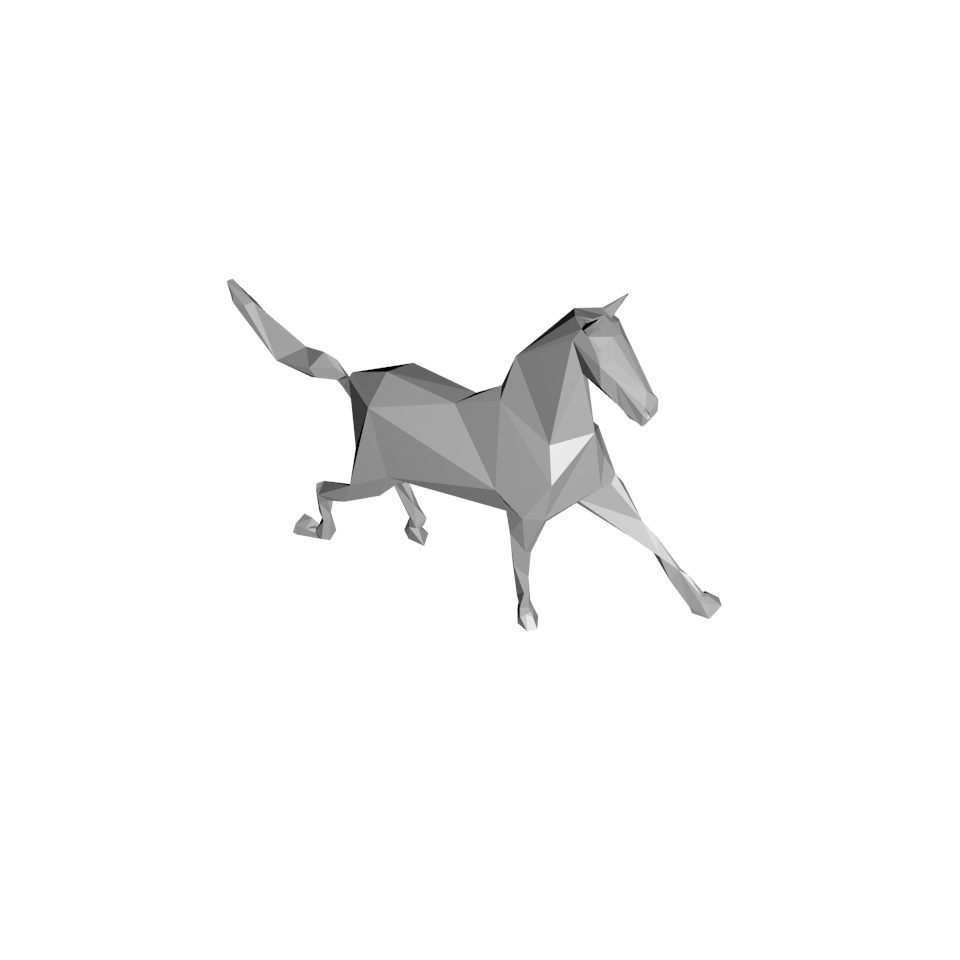}}
\subfloat[DP matching]{\includegraphics[trim=1.0cm 2.7cm .5cm 2.0cm, clip=true, width=0.3\textwidth]{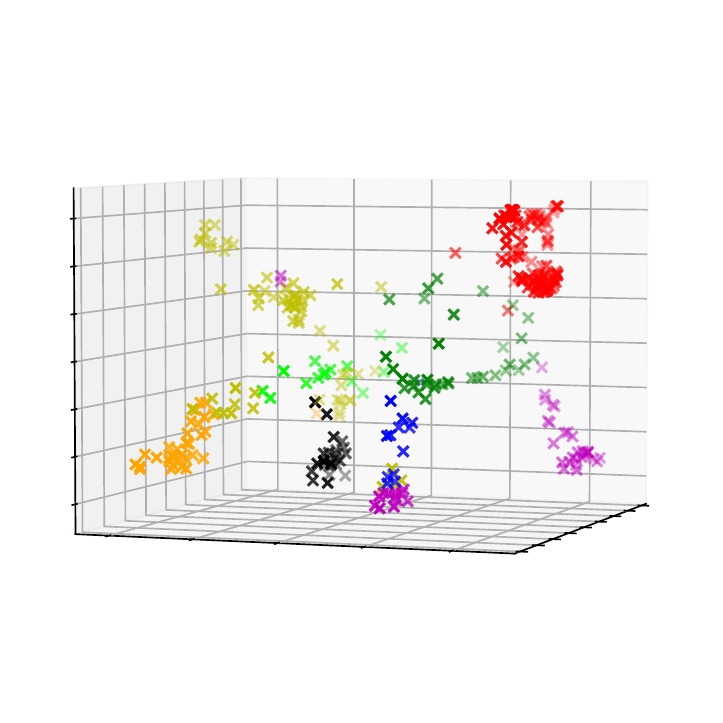}}
\subfloat[PairDP matching]{\includegraphics[trim=1.0cm 2.7cm .5cm 2.0cm, clip=true, width=0.3\textwidth]{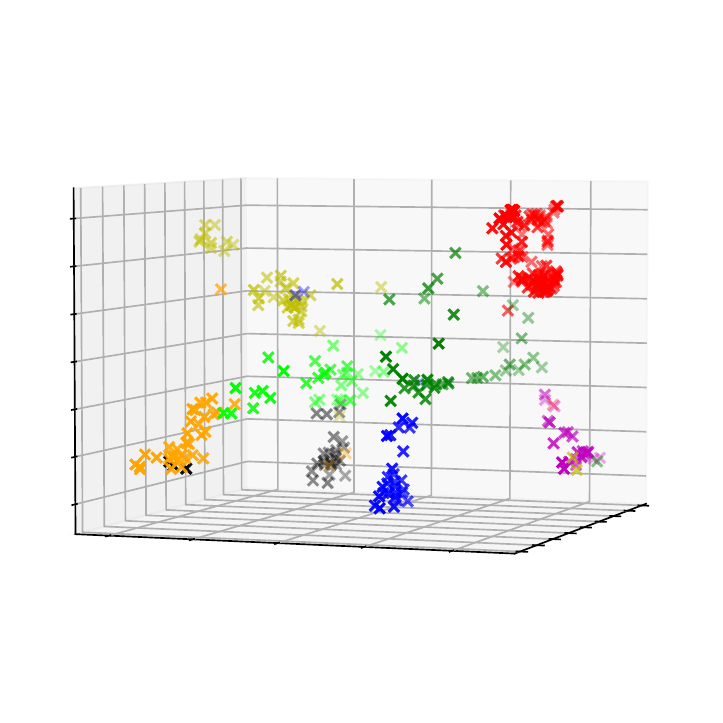}}
\\[0mm]
\subfloat[Target object]{\includegraphics[trim=6cm 10cm 7cm 13cm, clip=true, width=0.3\textwidth]{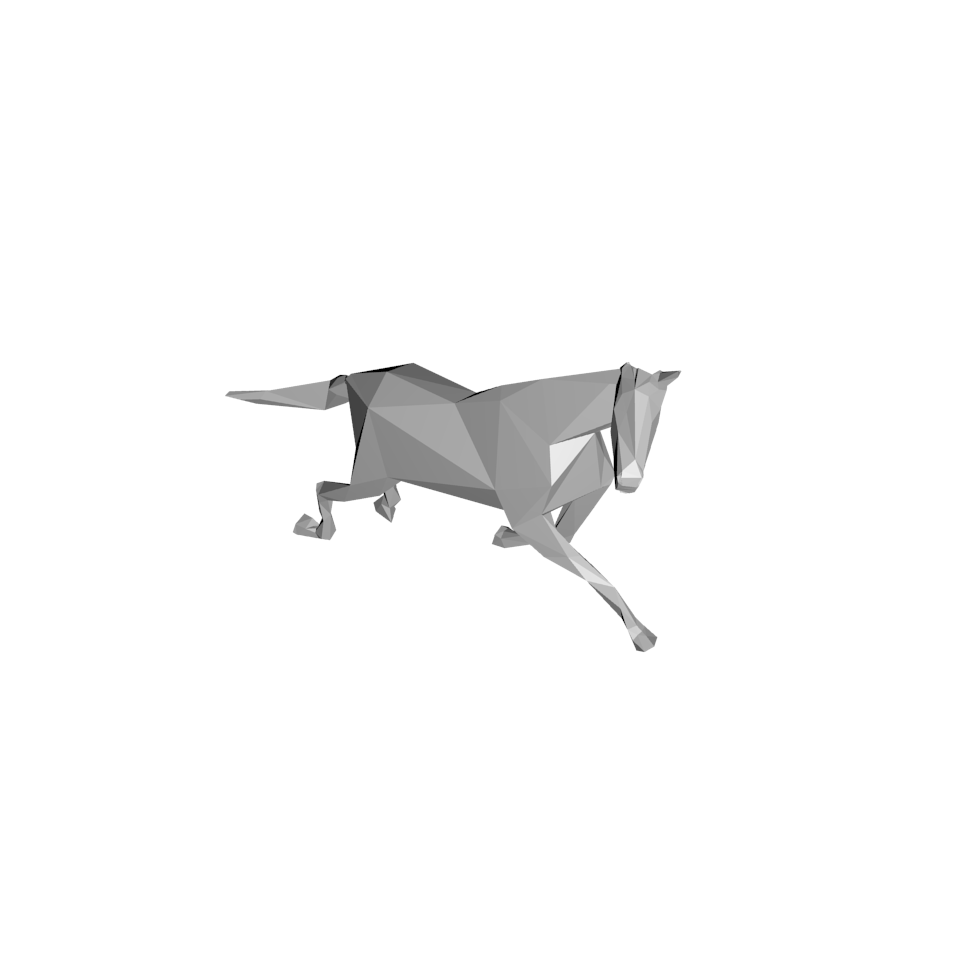}}
\subfloat[Target points (color = $s(j)$)]{\includegraphics[trim=1.0cm 2.7cm .5cm 2.3cm, clip=true, width=0.3\textwidth]{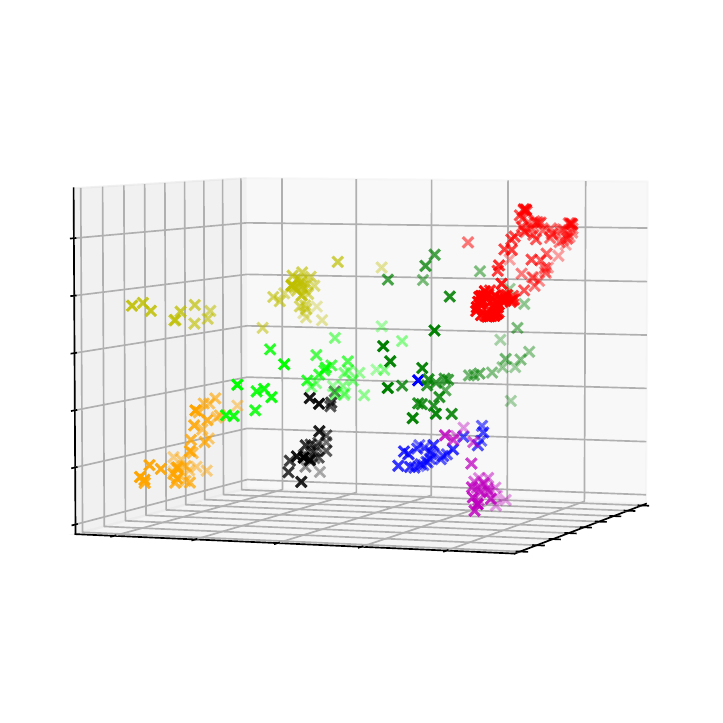}}
\subfloat[GW matching]{\includegraphics[trim=1.0cm 2.7cm .5cm 2.3cm, clip=true, width=0.3\textwidth]{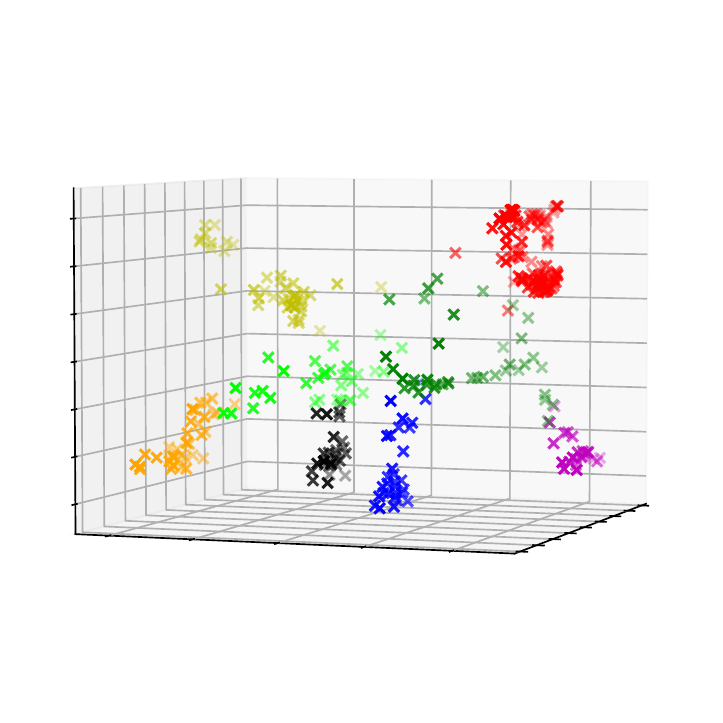}}
\caption{Horse correspondence with $n=346$ vertices per shape and $K=8$ clusters. The input meshes appear in (a) and (d), and the target partition in (e). DP, PairDP, and GW matchings transfer the target labels $s(j)\in\{1,\ldots,8\}$ to the source in (b), (c), and (f), respectively.}
\label{fig:horse_matching}    
\end{figure}

We evaluate DP matching, PairDP matching, and GW matching on shape
correspondence applications
\citep[Section~4.2.1]{hur2025robust}. We use two pairs of shapes from the CAPOD data set \citep{papadakis2014canonically} and represent each mesh by
the coordinates of all its vertices. For each shape, we compute the Euclidean
distance matrix. 
DP matching assigns each source point to a minimum-cost target point. In PairDP matching, we first compute an
entropically regularized DP coupling with $\varepsilon_0=0.02$ and use it to sparsify the variables of the LP relaxation at threshold $\tau_Q$. Both shape examples use $\alpha=0.2$, $\varepsilon_q=0.02$, and $\varepsilon_Q=0.03$, with $\tau_Q=0.009/(285^2)$ for the dolphin example and $\tau_Q=0.01/(346^2)$ for the horse example.
For GW matching, we use the same Euclidean distance matrices and uniform
point weights.
We apply $K$-means to the target point clouds. In \Cref{fig:dolphin_matching,fig:horse_matching}, the target points are colored by their target-cluster labels
$s(j)$. For a matching $\pi$, each source point $x_i$ is assigned the color
$s(\pi(i))$ of its estimated target match. Thus, agreement between the colored
source and target body parts provides a qualitative assessment of the
correspondence.

In \Cref{fig:dolphin_matching}, all three methods preserve the main color regions of the dolphin, with slight differences concentrated near the fins. In \Cref{fig:horse_matching}, PairDP and GW matchings produce more consistent colors along some of the legs than DP matching. \Cref{tab:shape-cryo-runtime} reports the computational time and the sparse problem sizes; sparsification keeps only a small fraction of the $O(n^4)$ candidate edges.
\begin{table}[]
\centering
\caption{Matching time (in seconds) and problem sizes of sparse LPs.
    For the PairDP matching, $|\mathcal{E}|$ counts retained edges and
    $|\mathcal{V}_{\mathcal{E}}|$ counts non-isolated candidate matching nodes.}
\label{tab:shape-cryo-runtime}
\begin{tabular}{lrrrrrr}
    \toprule
    Example & $n$ & DP & PairDP & GW
    & $|\mathcal E|$ & $|\mathcal{V}_{\mathcal{E}}|$ \\
    \midrule
    Dolphin  & 285 & 0.02 & {5.00} & {0.11} & 1226 & 309 \\
    Horse    & 346 & 0.03 & {0.86} & {0.13} & 48 & 19 \\
    EMD-3061 & 200 & 0.01 & {{2.59}} & {0.02}
    & {{15411}} & {{607}} \\
    EMD-9515 & 200 & 0.01 & {6.78} &{0.07}
    &{168235} & {645} \\
    \bottomrule
\end{tabular}
\end{table}
\subsubsection{Alignment for Cryo-EM}
\label{sec:cryo-em}
\begin{figure}[!t]
\centering
\subfloat[3D model]{\includegraphics[width=0.30\textwidth]{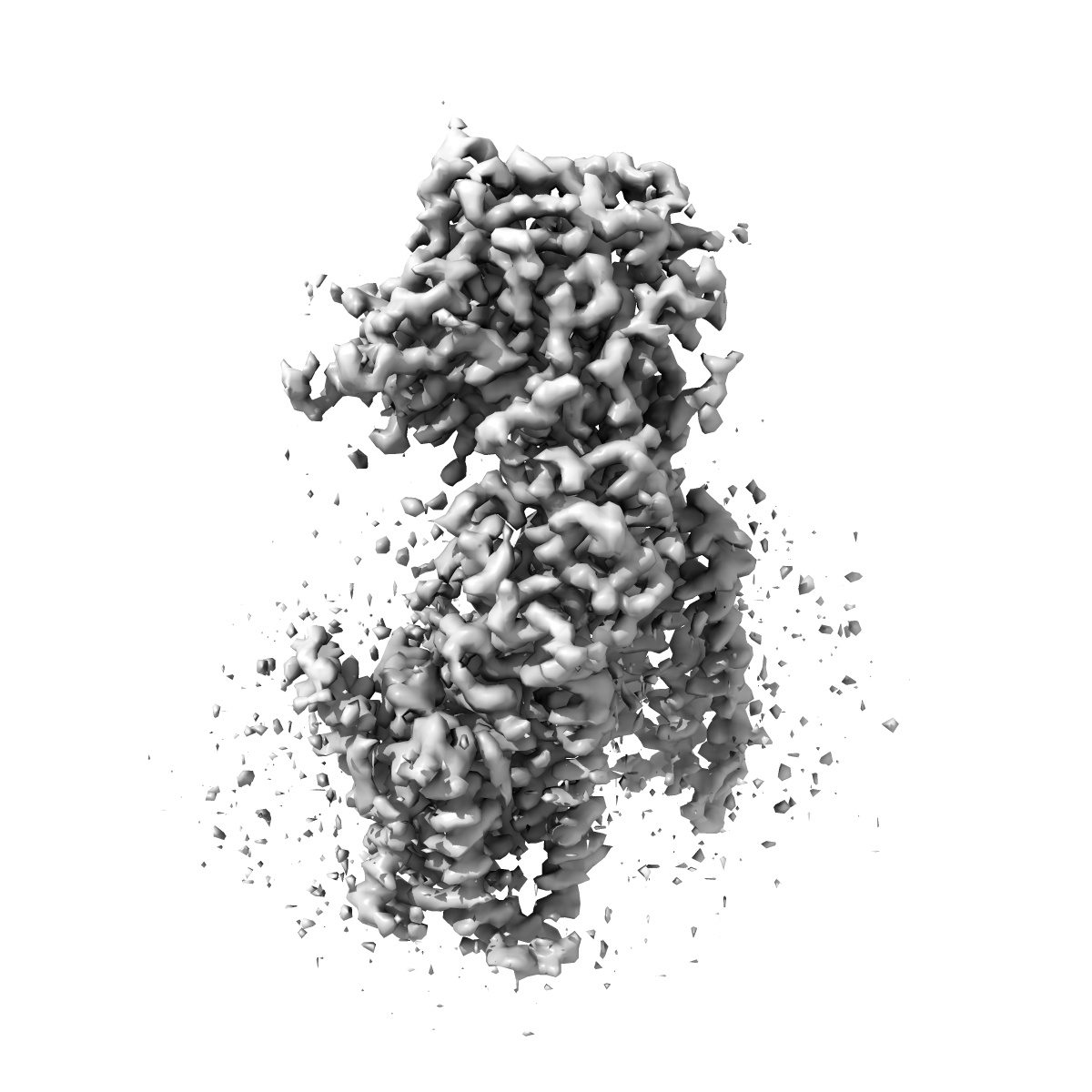}}
\subfloat[Point clouds]{\includegraphics[trim=1cm 2cm 1cm 3cm, clip=true, width=0.33\textwidth]{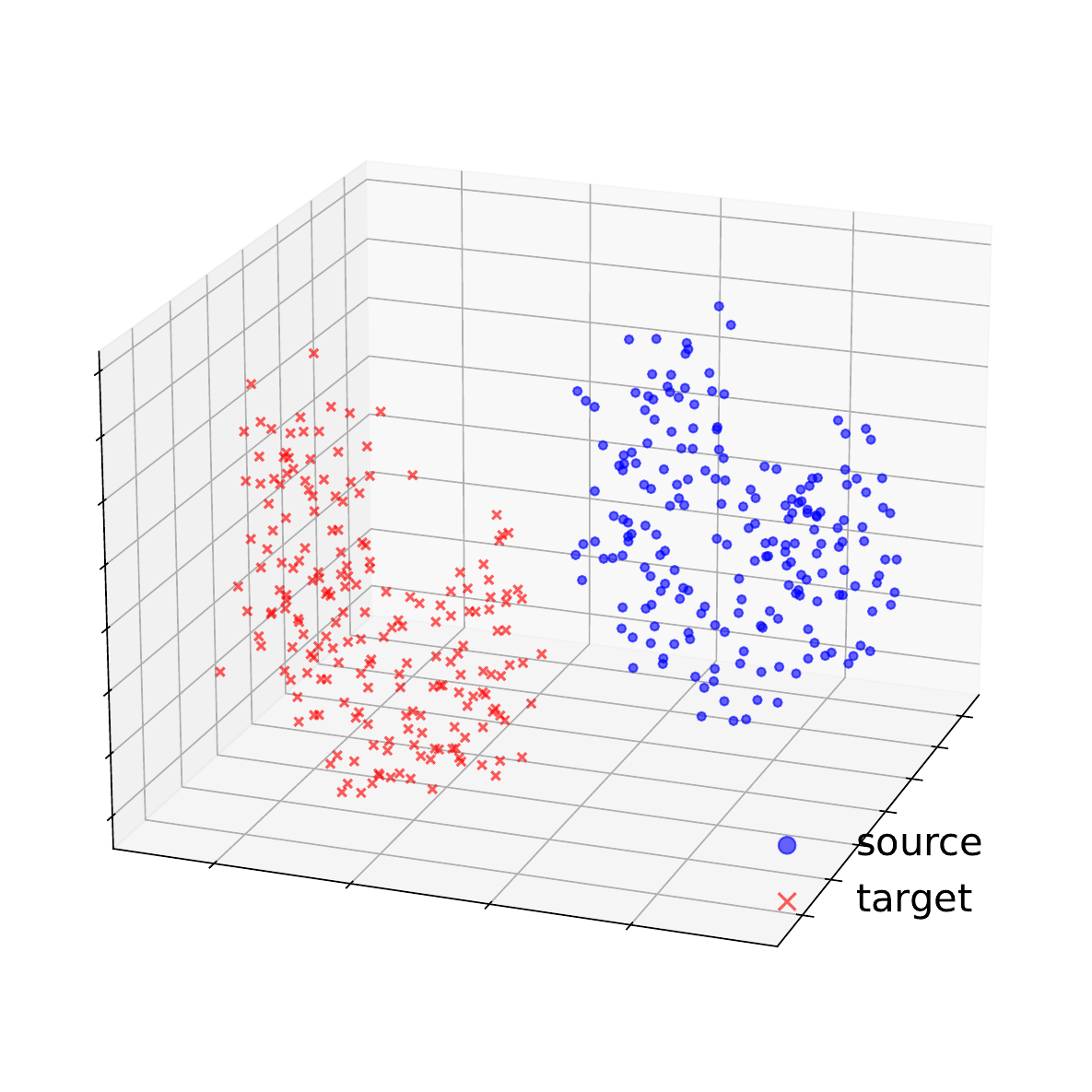}}
\\[-1mm]
\subfloat[DP matching]{\includegraphics[trim=1cm 2cm 1cm 3cm, clip=true, width=0.33\textwidth]{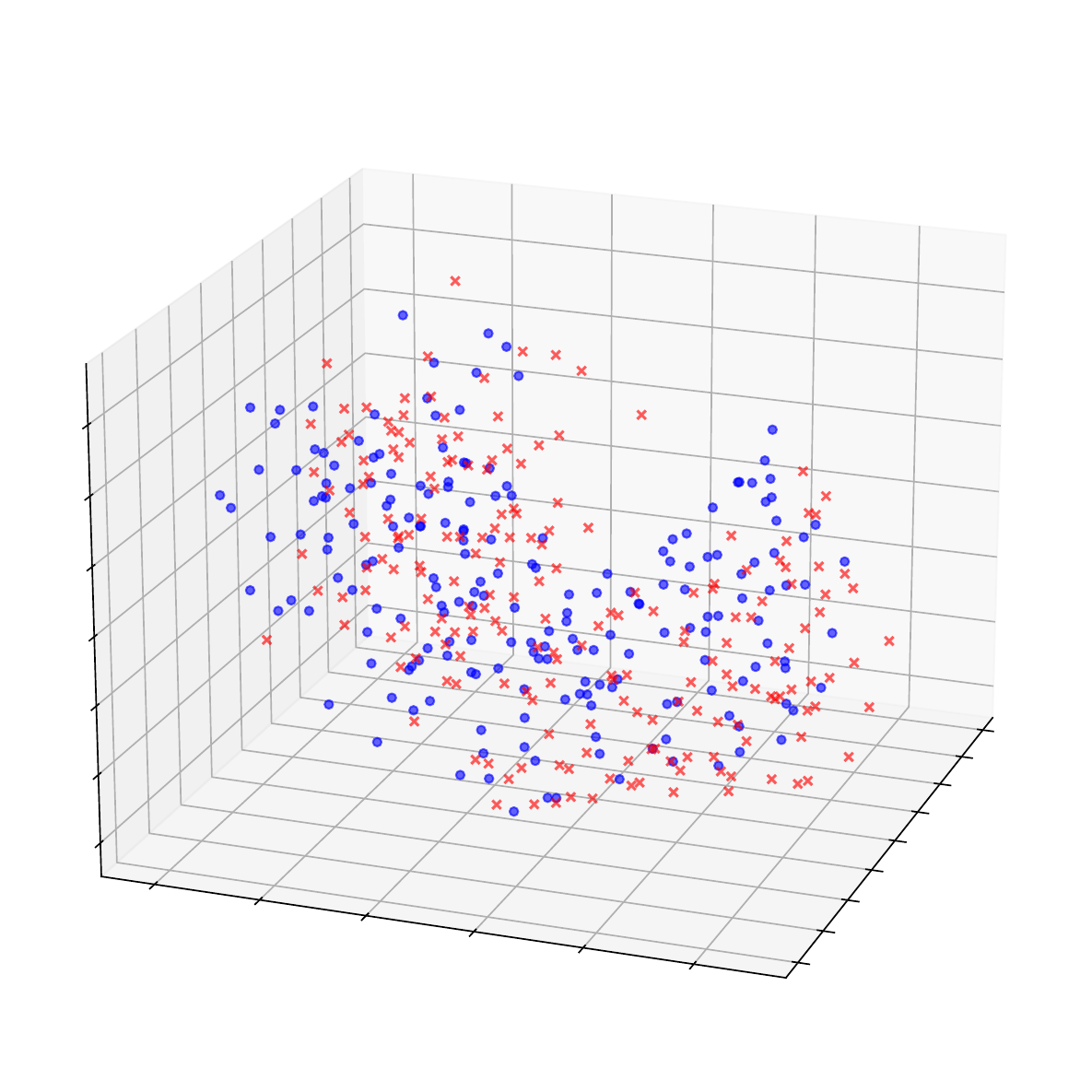}}\hfill%
\subfloat[PairDP matching]{\includegraphics[trim=1cm 2cm 1cm 3cm, clip=true, width=0.33\textwidth]{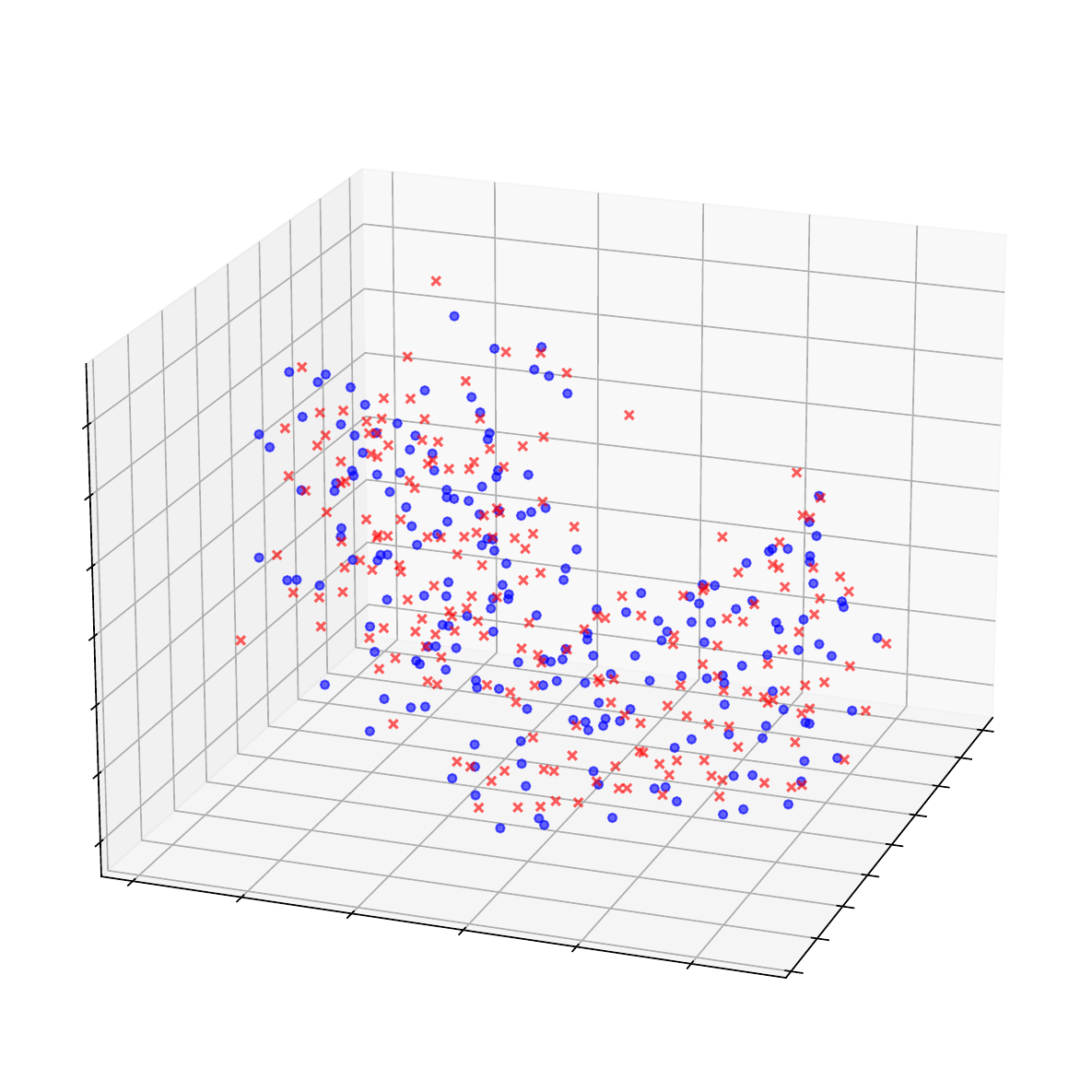}}\hfill%
\subfloat[GW matching]{\includegraphics[trim=1cm 2cm 1cm 3cm, clip=true, width=0.33\textwidth]{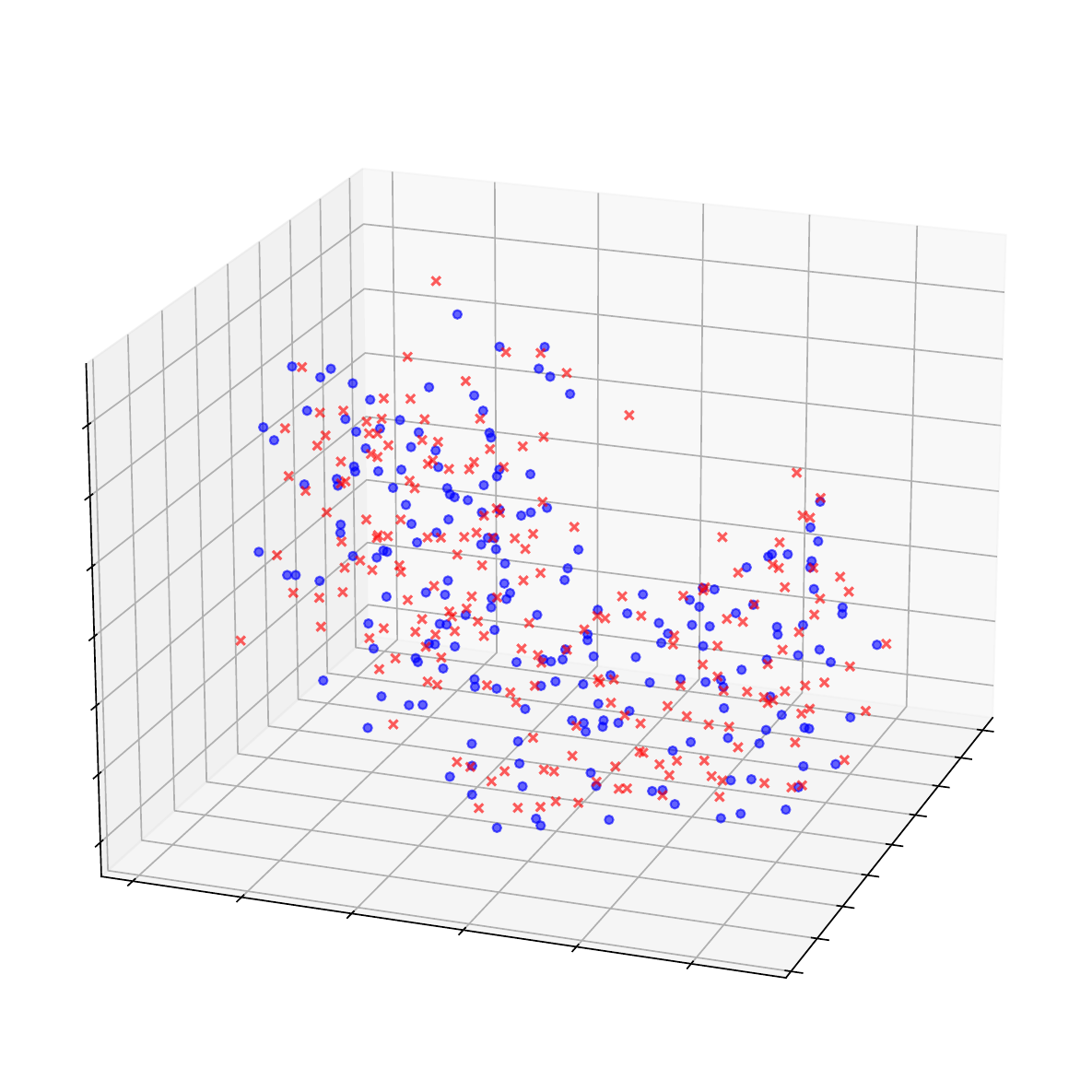}}
\caption{EMD-3061 registration with $n=200$ points per cloud. The molecular model of human $\gamma$-secretase and the unaligned input clouds appear in (a) and (b). Panels (c), (d), and (e) compare the alignments fitted from DP, PairDP, and GW correspondences, respectively. Each fit uses all correspondences and the same orthogonal Procrustes procedure.}
\label{fig:cryo-em}
\end{figure}
We compare DP, PairDP, and GW matchings on point-cloud alignment
problems constructed from cryogenic electron microscopy (cryo-EM)
density maps. Cryo-EM alignment methods may operate directly on
density maps \citep{singer2024alignment} or first convert them into
point-cloud representations \citep{riahi2023alignot}. We follow the
latter approach to illustrate how the estimated correspondences can
be used for rigid alignment.

We first consider the cryo-EM density map of human
$\gamma$-secretase (EMD-3061).\footnote{
The corresponding structure is listed as 5A63 in the Protein Data
Bank (PDB), \url{https://www.rcsb.org/structure/5A63}, and the density
map as EMD-3061 in the Electron Microscopy Data Bank (EMDB),
\url{https://www.ebi.ac.uk/emdb/EMD-3061}.}
\Cref{fig:cryo-em}(a) displays its three-dimensional model.
The density map is represented by voxel intensities on a
three-dimensional grid. We sample two point clouds with $n=200$
points each, one from the original density map and the other from
the density map after applying a rigid transformation, as shown in
\Cref{fig:cryo-em}(b). Given only these unlabeled point clouds,
the task is to estimate a transformation that aligns the source
with the target.

PairDP matching is computed using the entropically regularized
sparse LP formulation described in
\Cref{subsec:entropic-sparse-lifted-lp}.
Both cryo-EM examples use uniform point weights.
For EMD-3061, we set $\alpha=2$, $\varepsilon_0=0.25$,
$\varepsilon_q=0.15$, $\varepsilon_Q=0.02$, and
$\tau_Q=0.09/200^2$. For EMD-9515, we use $\alpha=0.75$, $\varepsilon_0=0.014$,
$\varepsilon_q=0.135$, $\varepsilon_Q=0.03$, and
$\tau_Q=(2.66\times10^{-5})/200^2$.
For GW matching, we use the Euclidean distance matrices of the two point
clouds. For each method, we estimate the alignment from its
correspondences using the same orthogonal Procrustes procedure:
we center the matched source and target point clouds, estimate the
orthogonal transformation, and recover the translation from their
centroids.
\begin{figure}[!t]
\centering
\subfloat[3D model]{%
    \includegraphics[width=0.30\textwidth]
    {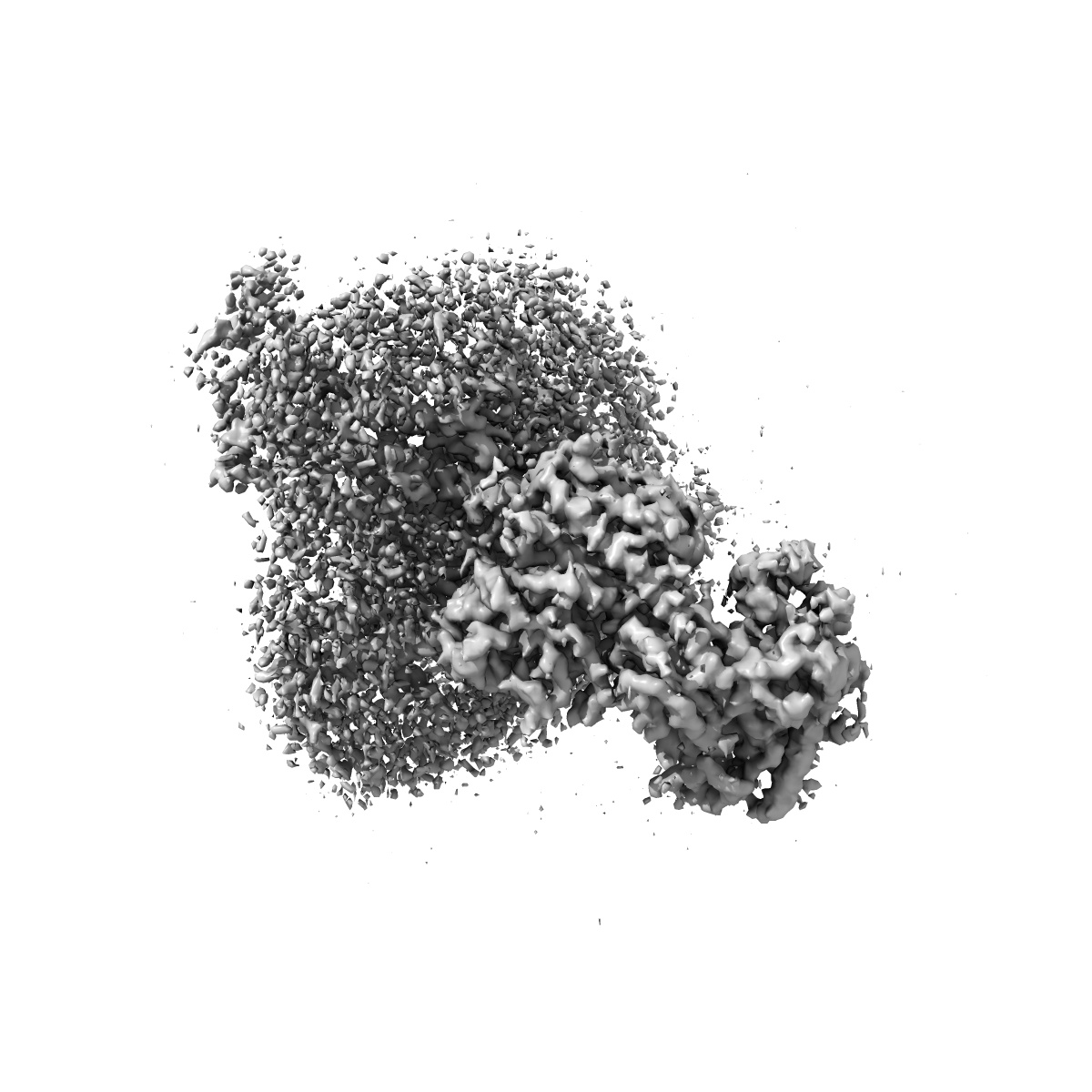}}
\subfloat[Point clouds]{%
    \includegraphics[
    trim=1cm 2cm 1cm 3cm,
    clip=true,
    width=0.33\textwidth]
    {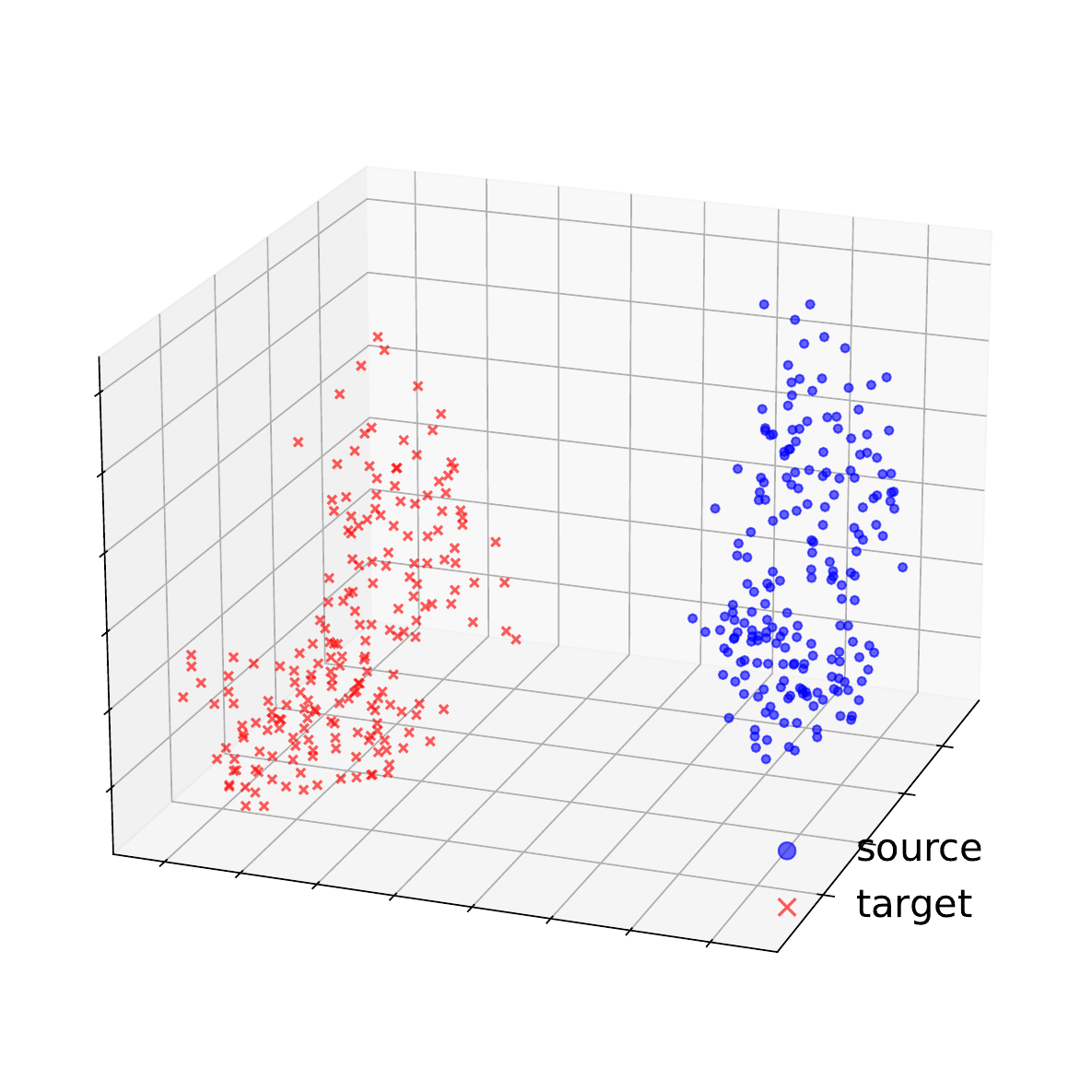}}
\\[-1mm]
\subfloat[DP matching]{%
    \includegraphics[
    trim=1cm 2cm 1cm 3cm,
    clip=true,
    width=0.33\textwidth]
    {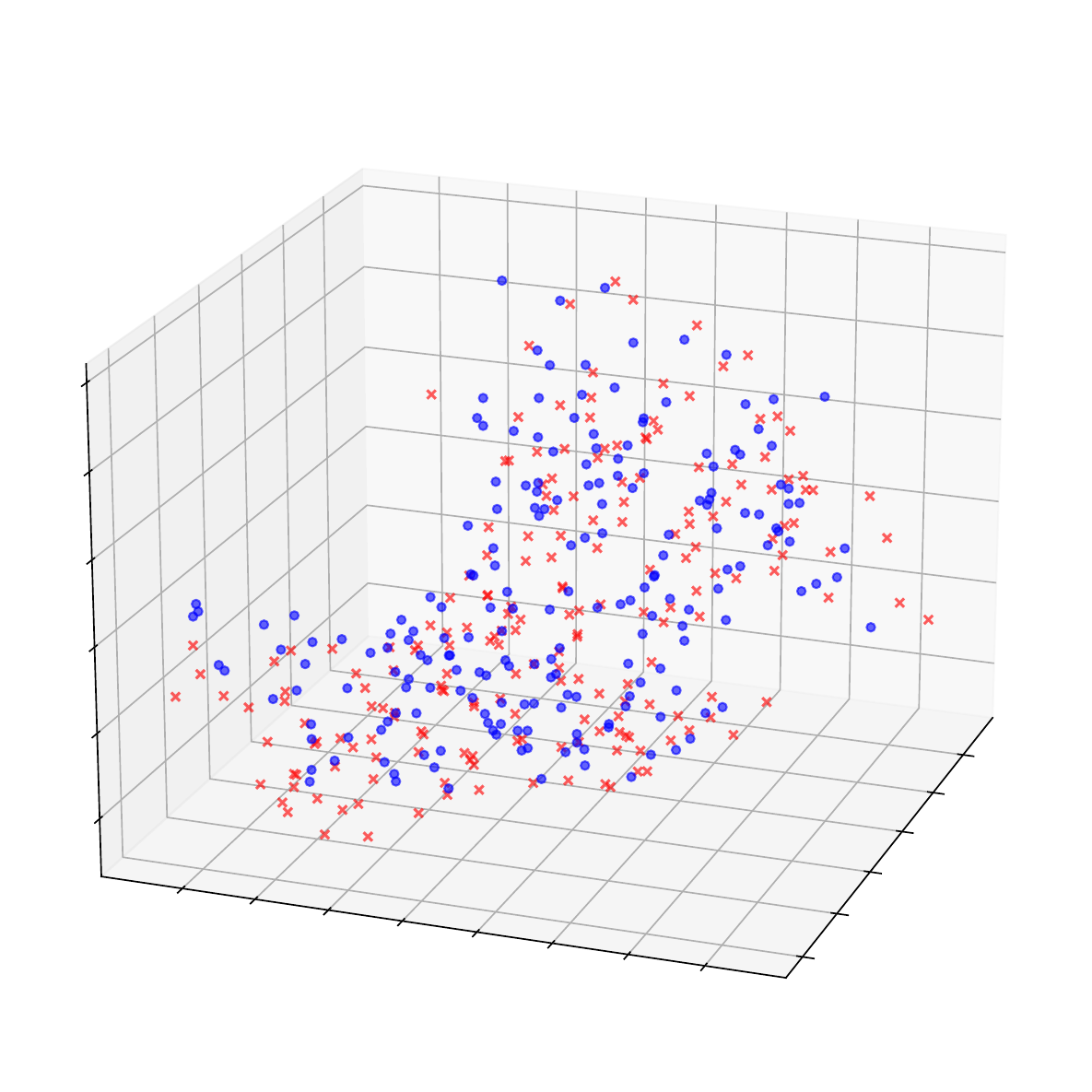}}\hfill%
\subfloat[PairDP matching]{%
    \includegraphics[
    trim=1cm 2cm 1cm 3cm,
    clip=true,
    width=0.33\textwidth]
    {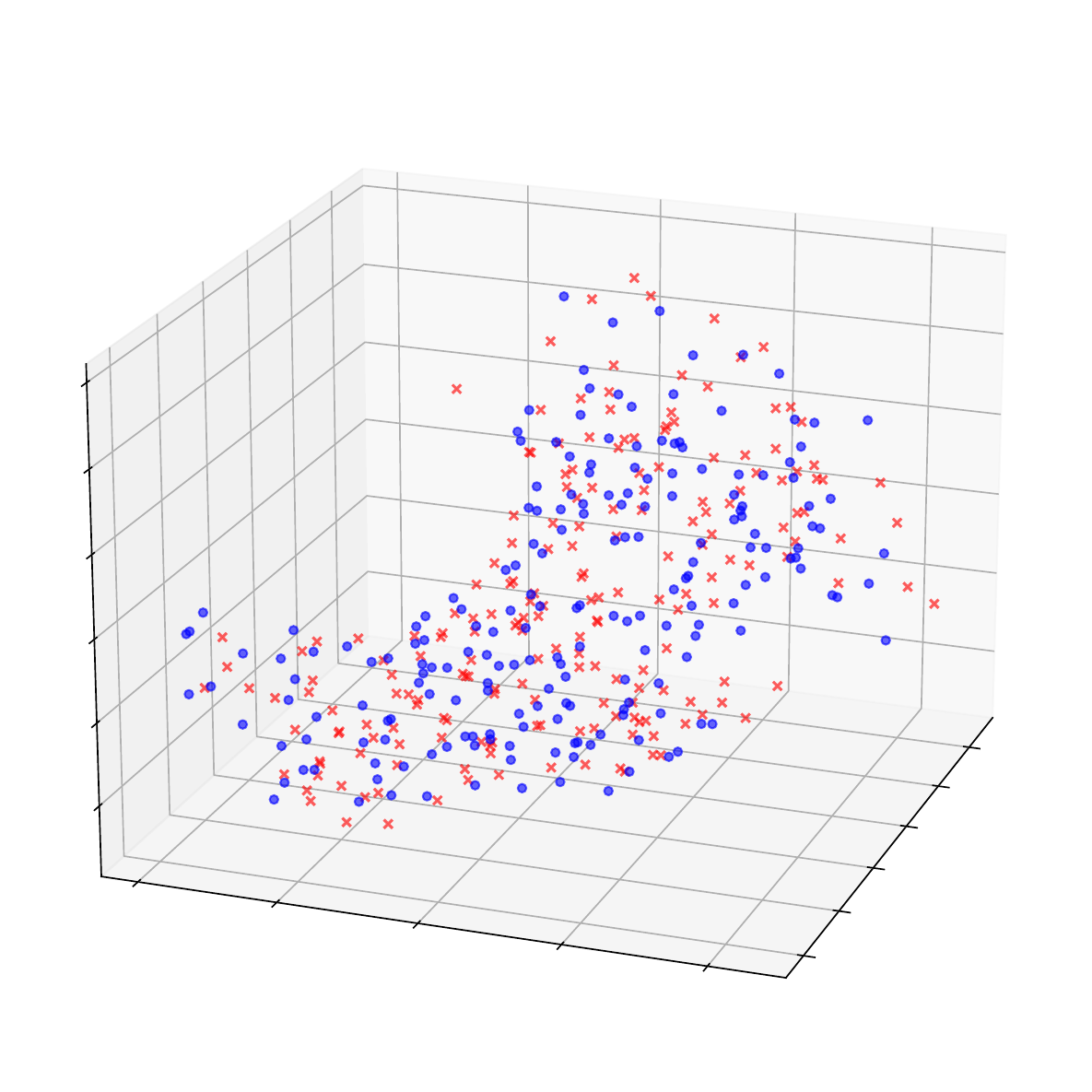}}\hfill%
\subfloat[GW matching]{%
    \includegraphics[
    trim=1cm 2cm 1cm 3cm,
    clip=true,
    width=0.33\textwidth]
    {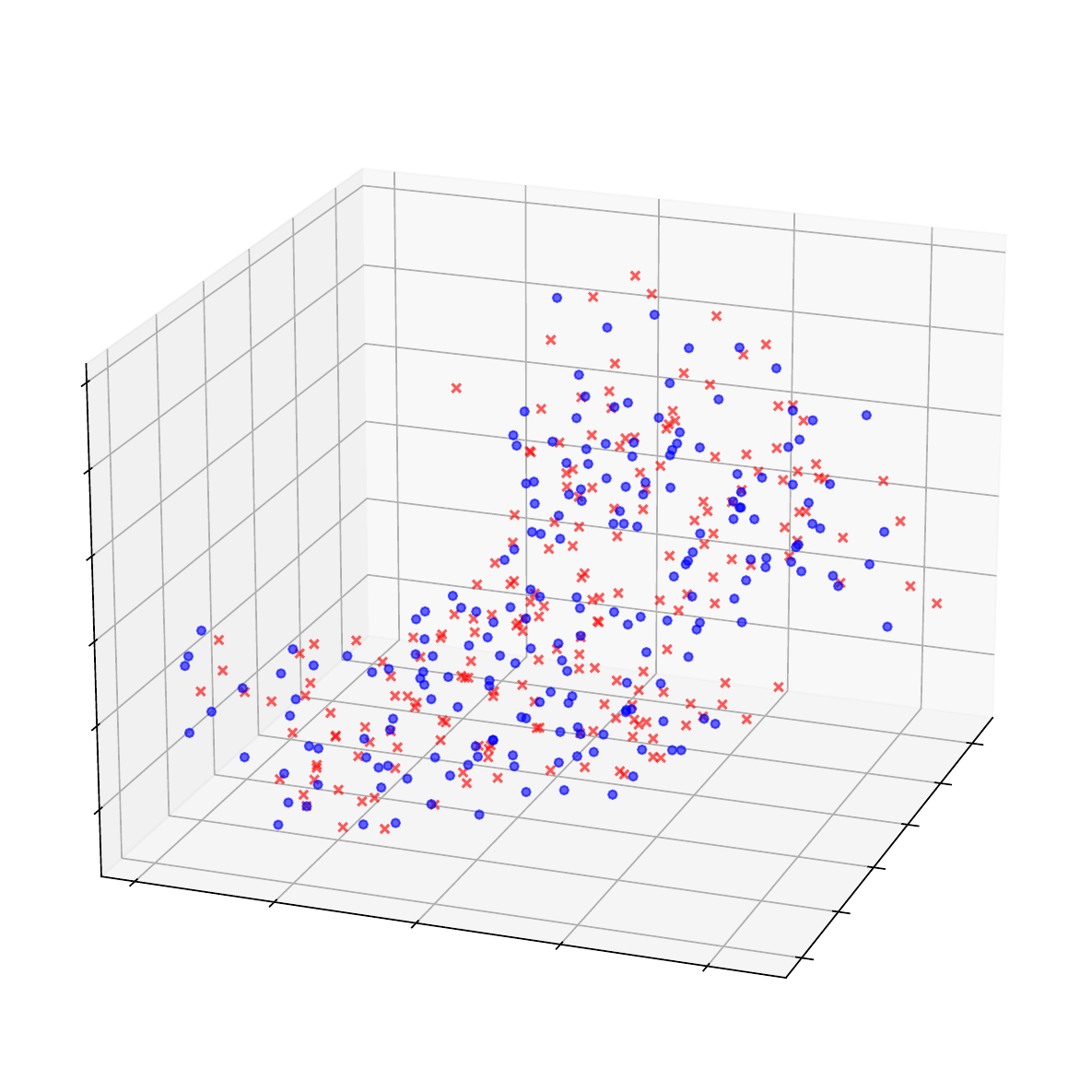}}
\caption{
    EMD-9515 alignment with $n=200$ points per cloud.
    Panel (a) shows the three-dimensional model of the rabbit
    voltage-gated calcium channel $\mathrm{Ca}_v1.1$.
    Panels (b)--(e) follow the plotting and alignment
    conventions of \Cref{fig:cryo-em}.
}
\label{fig:cryo-em-9515}
\end{figure}

\Cref{fig:cryo-em}(c)--(e) shows the resulting alignments.
For a quantitative comparison, we compute the 1-Wasserstein and
2-Wasserstein distances between the empirical measures of the
aligned source cloud and the target cloud, using the ambient
Euclidean distance. The resulting $(\Wass_1,\Wass_2)$ values are
$(10.68,11.68)$ for DP matching, $(6.66,7.48)$ for PairDP matching, and
$(6.67,7.51)$ for GW matching.
Both PairDP and GW matching reduce the alignment discrepancy
relative to DP matching, and their discrepancies are close in this example.

We next consider the cryo-EM density map of the rabbit
voltage-gated calcium channel $\mathrm{Ca}_v1.1$
(EMD-9515) \citep{wu2016structure}.
We use the same sampling, matching, and alignment procedure with
$n=200$ points per cloud; the results are shown in
\Cref{fig:cryo-em-9515}.
The $(\Wass_1,\Wass_2)$ values are $(11.10,12.58)$ for DP matching, $(7.89,8.87)$ for PairDP matching, and $(7.36,8.36)$ for GW matching. Similar to the results for EMD-3061, both PairDP and GW matching reduce the alignment discrepancy
relative to DP matching, and their discrepancies are close.

As shown in \Cref{tab:shape-cryo-runtime}, sparsification substantially reduces the number of optimization variables (i.e., $|\mathcal{E}|$ and $|\mathcal{V}_{\mathcal{E}}|$). Overall, incorporating pairwise distance profiles improves alignment quality
over DP matching.

\subsubsection{Graph Matching}\label{exp:graphmatching}
For the graph matching tasks, instead of using the distance matrices, one can use the adjacency or heat-kernel matrices, as in adjacency-based GW learning \citep{xu2019gromov} and spectral
GW learning \citep{chowdhury2021generalized}.
We compare DP matching, PairDP matching, and GW matching with the kernel-profile extension introduced in
\Cref{subsec:kernel-profile-extension} on nine IMDB-BINARY\footnote{\url{https://chrsmrrs.github.io/datasets/docs/datasets/}}
actor-collaboration graphs \citep{yanardag2015deep}.

\begin{figure}[!t]
\centering
\includegraphics[width=0.95\textwidth]{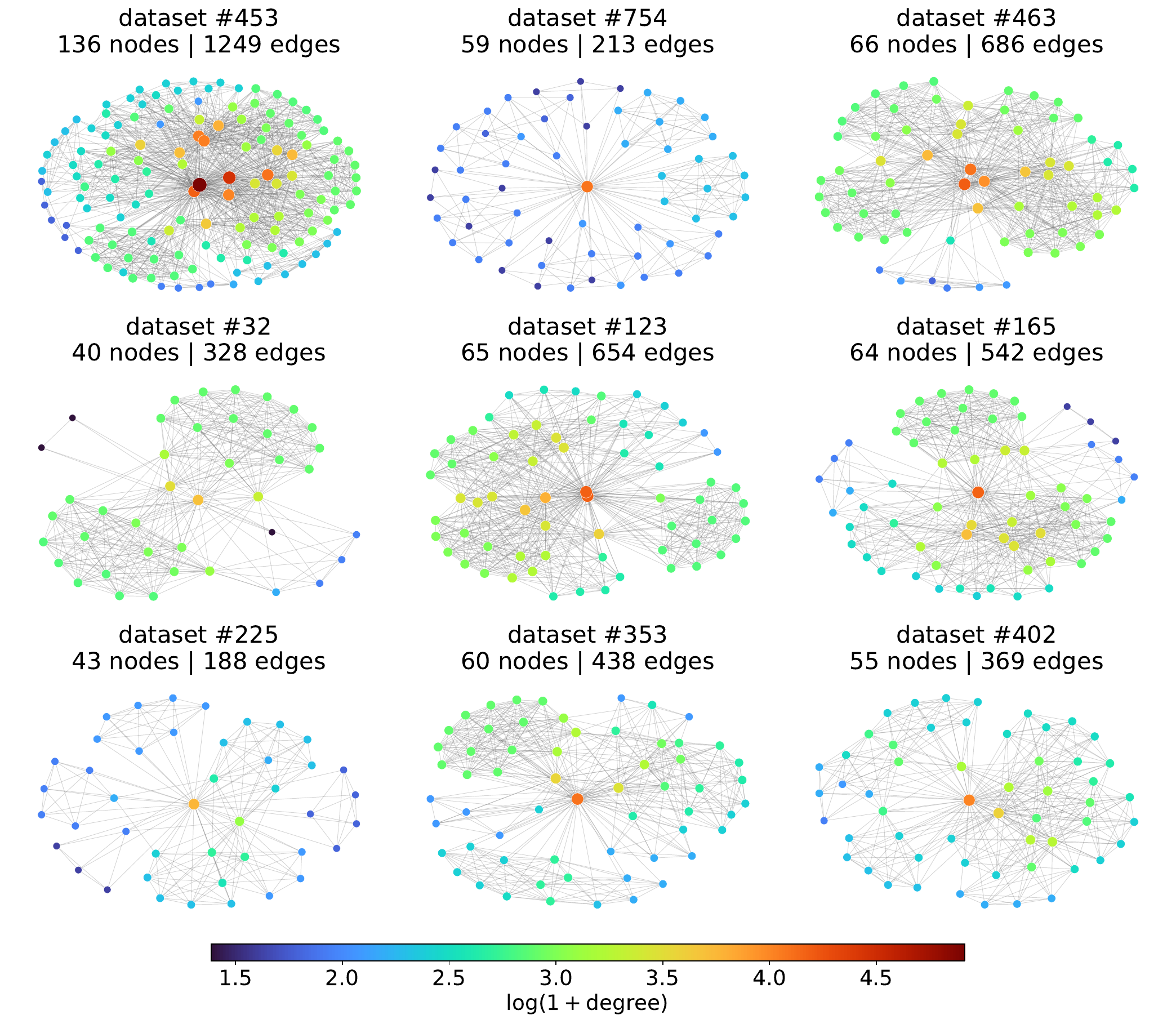}
\caption{The nine IMDB-BINARY graphs used for matching. Node size indicates degree; node color uses the shared $\log(1+\mathrm{degree})$ scale.}
\label{fig:imdb-binary-nine-graphs}
\end{figure}

\Cref{fig:imdb-binary-nine-graphs} displays the graphs using the Kamada--Kawai layout \citep{kamada1989algorithm}, a graph layout that arranges nodes according to their shortest-path distances in the graph. The graphs have 40--136 nodes and densities between 0.12 and 0.42. Each graph contains a universal node, i.e., one adjacent to every other node, and therefore has diameter two. Despite these shared global properties, the graphs differ substantially, e.g., in their cluster structures.

For each source graph with adjacency matrix $A_X$, we construct a target
graph with adjacency matrix $A_Y$ by applying a random permutation
$\pi_\star$ to its node labels. We use uniform node weights. Each graph is represented by the heat kernel
at diffusion time $10$,
\[
K_{10}=\exp(-10L),\qquad
L=I-D^{-1/2}AD^{-1/2},
\]
where $A$ is the adjacency matrix of the graph and $D$ is its diagonal
degree matrix. Thus, $L$ is the symmetric normalized graph Laplacian.
For DP matching, $W_{ik}$ is the 1-Wasserstein distance between the
empirical distributions of row $i$ of the source heat kernel and row $k$
of the target heat kernel. For PairDP matching, we define $V_{ik,j\ell}$ as the squared 2-Wasserstein distance between the corresponding source and target pairwise kernel profiles.

We compute PairDP matching using the entropically regularized sparse LP
formulation. The entropic DP coupling
$\Gamma^{(0)}$ used for sparsification in \eqref{eq:discrete-first-entropic}
is computed with $\varepsilon_0=0.03$.
We set $\alpha=10$ for graphs 453, 754, 165, and 402,
$\alpha=1$ for graph 32,
$\alpha=0.1$ for graphs 463 and 353,
$\alpha=0$ for graph 123, and
$\alpha=0.03$ for graph 225.
We use $\varepsilon_q=0.03$ for graphs 453, 754, 32, 165, and 353,
and $\varepsilon_q=0.015$ for the remaining graphs.
We set $\varepsilon_Q=0.03$ for all graphs except graph 32, for which
$\varepsilon_Q=0.015$. For GW matching, we use the same heat-kernel matrices.
For each graph, the sparsification threshold $\tau_Q$ is tuned to obtain
the best matching performance.

We evaluate the matching quantitatively using the adjacency disagreement count,
\[
\Delta_A(\widehat\pi)=\sum_{i<j}
\mathds{1}_{(A_X)_{ij}\ne(A_Y)_{\widehat\pi(i),\widehat\pi(j)}},
\]
which measures the quality of structural recovery.
Thus, $\Delta_A(\widehat\pi)=0$ indicates that the recovered permutation
preserves every edge and non-edge.

\begin{table}[t]
\centering
\small
\setlength{\tabcolsep}{5pt}
\caption{IMDB-BINARY graph matching results.
        Here, $n$ and $|E|$ denote the numbers of nodes and edges in the original
        graph, $\Delta_A$ is the adjacency disagreement count, and $t$ is the matching time in seconds.}
\begin{tabular}{rrrrrrrrr}
    \toprule
    Graph & $n$ & $|E|$ & \multicolumn{2}{c}{DP matching} & \multicolumn{2}{c}{PairDP matching} & \multicolumn{2}{c}{GW matching} \\
    \cmidrule(lr){4-5}\cmidrule(lr){6-7}\cmidrule(lr){8-9}
    & & & $\Delta_A$ & $t$ & $\Delta_A$ & $t$ & $\Delta_A$ & $t$ \\
    \midrule
    453 & 136 & 1249 & 4 & {0.004} & \textbf{0} & 0.377 & \textbf{0} & 0.003 \\
    754 & 59 & 213 & 12 & 0.001 & \textbf{0} & 0.170 & 28 & 0.001 \\
    463 & 66 & 686 & \textbf{0} & 0.001 & \textbf{0} & 0.054 & \textbf{0} & 0.001 \\
    32 & 40 & 328 & \textbf{0} & $<0.001$ & \textbf{0} & 0.029 & \textbf{0} & 0.001 \\
    123 & 65 & 654 & \textbf{0} & 0.001 & \textbf{0} & 0.036 & \textbf{0} & 0.001 \\
    165 & 64 & 542 & \textbf{0} & 0.001 & \textbf{0} & 0.030 & \textbf{0} & 0.001 \\
    225 & 43 & 188 & \textbf{0} & $<0.001$ & \textbf{0} & 0.024 & \textbf{0} & 0.001 \\
    353 & 60 & 438 & \textbf{0} & 0.001 & \textbf{0} & 0.042 & \textbf{0} & 0.001 \\
    402 & 55 & 369 & \textbf{0} & 0.001 & \textbf{0} & 0.027 & \textbf{0} & 0.001 \\
    \midrule
    Average & -- & -- & 1.78 & 0.001 & \textbf{0.00} & 0.088 & {3.11} & {0.001} \\
    \bottomrule
\end{tabular}
\label{tab:imdb-heat-kernel-matching}
\end{table}

\Cref{tab:imdb-heat-kernel-matching} reports the results.
PairDP achieves zero adjacency disagreement on all nine graph pairs,
compared with seven for DP and eight for GW. On graph~453, PairDP and GW
preserve all adjacencies, whereas DP incurs four disagreements. On
graph~754, PairDP achieves zero disagreement, whereas DP and GW incur
twelve and twenty-eight, respectively.
Thus, PairDP achieves the best structural recovery on these instances, illustrating the benefit of incorporating pairwise kernel profiles for graph matching.

\section{Conclusion}
\label{sec:conclusion}
Using certain summary profiles has long been a useful practice to approximate a difficult Gromov--Wasserstein (GW) distance, but exact theory showing how simple profiles are connected to GW was lacking in the literature. This paper closes this gap by showing a monotone hierarchy of higher-order distance profile distances that
interpolates between the distance profile distance and the bilinear relaxation
of GW, which coincides with GW in the limit for conditionally negative definite metrics. We also show that the (second-order) pairwise DPD is a
metric modulo measure-preserving isometry and admits a H\"older-type upper
bound on GW under a mass growth condition. The same theory carries over to general
kernel profiles. Then, by comparing the optimization landscapes of the pairwise DPD and GW, we show how their Frank--Wolfe linearizations differ and establish conditions under which first-order stationary points and strict local minimizers of the pairwise DPD are inherited by GW. This motivates using the pairwise DPD as an alternative matching procedure to GW, which we call PairDP matching. We introduce a linear program relaxation of PairDP matching and further develop a sparsification procedure that substantially reduces the number of variables for large-scale applications, and empirically validate the performance across shape
correspondence, cryo-EM alignment, and graph matching. 

An interesting future direction is to extend our framework to general quadratic optimization over probability measures. In addition, since the pairwise DPD is a weaker metric than GW, we believe this can be better when used for generative models across incomparable spaces, which we leave as future work.

\section{Acknowledgments}
JW was partially funded by the University of Chicago AI Initiative and BSF 2024266. YK was partially funded by DMS-2339439 and the Sloan Foundation.
\bibliographystyle{abbrvnat}

\bibliography{references}

\appendix
\section{Technical Details}
\subsection{Auxiliary Lemma}
The following lemma provides a useful characterization of the Wasserstein distance between higher-order distance profiles.
\begin{lemma}[Lifting couplings of distance profiles]
\label{lem:profile-coupling-lifting}
Let $(\mathcal X,d_{\mathcal X},\mu)$ and
$(\mathcal Y,d_{\mathcal Y},\nu)$ be compact metric measure spaces.
Fix an integer $k\ge1$, and let
$T:\mathcal X\to\mathbb R^k$ and
$U:\mathcal Y\to\mathbb R^k$ be Borel maps such that
\(
T_\#\mu, U_\#\nu\in\mathcal P_2(\mathbb R^k).
\)
Then
\begin{equation}
    \Wass_2^2(T_\#\mu,U_\#\nu)
    =
    \inf_{\lambda\in\Pi(\mu,\nu)}
    \int_{\mathcal X\times\mathcal Y}
    \|T(z)-U(w)\|_2^2
    \,\mathrm d\lambda(z,w).
    \label{eq:profile-ot-lifting}
\end{equation}
In particular, for fixed reference tuples
$\mathbf x=(x_1,\ldots,x_k)\in\mathcal X^k$ and
$\mathbf y=(y_1,\ldots,y_k)\in\mathcal Y^k$,
\[
\Wass_2^2
\bigl(\mu_{\mathbf x}^{(k)},\nu_{\mathbf y}^{(k)}\bigr)
=
\inf_{\lambda\in\Pi(\mu,\nu)}
\int_{\mathcal X\times\mathcal Y}
\sum_{a=1}^k
\left|
d_{\mathcal X}(x_a,z)-d_{\mathcal Y}(y_a,w)
\right|^2
\,\mathrm d\lambda(z,w).
\]
\end{lemma}

\begin{proof}
Write $(T,U)(z,w):=(T(z),U(w))$. By \citet[Lemma 3.12]{ambrosio_gigli_2013} (or \citet[Lemma~51]{bauer2025z}),
\[
\left\{
(T,U)_\#\lambda:\lambda\in\Pi(\mu,\nu)
\right\}
=
\Pi(T_\#\mu,U_\#\nu).
\]
This further gives
\begin{align*}
    \Wass_2^2(T_\#\mu,U_\#\nu)
    &=
    \inf_{\eta\in\Pi(T_\#\mu,U_\#\nu)}
    \int_{\mathbb R^k\times\mathbb R^k}
    \|r-s\|_2^2\,\mathrm d\eta(r,s)
    \\
    &=
    \inf_{\lambda\in\Pi(\mu,\nu)}
    \int_{\mathcal X\times\mathcal Y}
    \|T(z)-U(w)\|_2^2\,\mathrm d\lambda(z,w).
\end{align*}
For the second assertion, take
\(
T(z)
=
\bigl(d_{\mathcal X}(x_1,z),\ldots,d_{\mathcal X}(x_k,z)\bigr),\,
U(w)
=
\bigl(d_{\mathcal Y}(y_1,w),\ldots,d_{\mathcal Y}(y_k,w)\bigr).
\)
These maps are continuous and bounded, and their pushforwards are
$\mu_{\mathbf x}^{(k)}$ and $\nu_{\mathbf y}^{(k)}$, respectively.
Substituting them into \eqref{eq:profile-ot-lifting} proves the result.
\end{proof}

\subsection{Empirical Process Theory in the Proofs of \Cref{thm:higher-order-limit,thm:higher-order-kernel-limit}}
\label{sec:empirical_process_detail}
In the proofs of \Cref{thm:higher-order-limit,thm:higher-order-kernel-limit}, we have used the fact that if \(\mathcal F\) is totally bounded in the sup norm, then by classical empirical process theory \citep{vanderVaartWellner1996}, we have
\[
\varepsilon_k := \sup_{\gamma\in\Pi(\mu,\nu)} \mathbb{E}_{\gamma^{\otimes k}} \left[\sup_{f \in \mathcal{F}} (\gamma - \widehat\gamma_k) f\right]  \to 0.
\]
For completeness, we provide a self-contained proof of this fact.

As $\mathcal F$ is totally bounded in the sup norm
\(
\|f-g\|_\infty
:=
\sup_{s\in\mathcal S}|f(s)-g(s)|,
\) 
for every $\eta>0$, choose an $\eta$-net
$f_1,\ldots,f_{N_\eta}\in\mathcal F$ so that for every $f\in\mathcal F$, we can choose $j$ such that $\|f-f_j\|_\infty\le\eta$. Then
\begin{equation*}
(\gamma - \widehat\gamma_k) f 
=
\gamma (f - f_j)
+
(\gamma - \widehat\gamma_k)f_j
+
\widehat\gamma_k (f_j - f)
\le
\left|
(\widehat\gamma_k-\gamma)f_j
\right|+2\eta.
\end{equation*}
Therefore,
\begin{equation*}
\sup_{f \in \mathcal{F}}
(\gamma - \widehat\gamma_k)f
\le
2\eta
+
\max_{1\le j\le N_\eta}
\left|
(\widehat\gamma_k-\gamma)f_j
\right|,
\end{equation*}
which yields
\begin{equation*}
\mathbb{E}_{\gamma^{\otimes k}} \left[\sup_{f \in \mathcal{F}} (\gamma - \widehat\gamma_k) f\right] \le 2\eta + \mathbb{E}_{\gamma^{\otimes k}} \left[\max_{1\le j\le N_\eta} \left| (\widehat\gamma_k-\gamma)f_j \right|\right].
\end{equation*}

For each fixed $j$, observe that $(\widehat\gamma_k-\gamma)f_j$ is a sub-Gaussian random variable with variance proxy $\frac{M^2}{4 k}$. Hence, by the maximal inequality for sub-Gaussian random variables, we have
\begin{equation*}
\mathbb{E}_{\gamma^{\otimes k}} \left[\max_{1\le j\le N_\eta} \left| (\widehat\gamma_k-\gamma)f_j \right|\right] \le \sqrt{\frac{M^2 \log(2 N_\eta)}{2 k}},
\end{equation*}
where the right-hand side is independent of $\gamma$. Hence,
\(
\varepsilon_k
\le
2 \eta
+
M\sqrt{\frac{\log(2N_\eta)}{2 k}}.
\)
For fixed $\eta$, we have $N_\eta<\infty$ and thus
$\limsup_{k\to\infty}\varepsilon_k\le2\eta$. Letting $\eta\downarrow0$
gives $\varepsilon_k\to0$ (together with nonnegativity of $\varepsilon_k$).

\end{document}